\documentclass[11pt]{article}

\usepackage{amsfonts}
\usepackage{graphics}
\usepackage{indentfirst}
\usepackage{color}
\usepackage{cite}
\usepackage{float}
\usepackage{caption}
\usepackage{latexsym}
\usepackage[paper=a4paper, left=1.6cm, right=1.6cm, top=1.8cm, bottom=1.6cm, headheight=5.5pt, footskip=0.8cm, footnotesep=0.8cm, centering, includefoot]{geometry}
\usepackage{amsmath}
\allowdisplaybreaks
\usepackage{amssymb}
\usepackage[colorlinks, linkcolor=red]{hyperref}
\hypersetup{urlcolor=red, citecolor=red}
\usepackage[dvips]{epsfig}
\usepackage{amscd}
\usepackage{amsthm}
\usepackage{mathrsfs}
\usepackage{verbatim}

\newtheorem{theorem}{Theorem}[section]
\newtheorem{remark}{Remark}[section]
\newtheorem{definition}{Definition}[section]
\newtheorem{lemma}{Lemma}[section]
\newtheorem{corollary}{Corollary}[section]
\newtheorem{proposition}{Proposition}[section]

\catcode`@=11 \@addtoreset{equation}{section} \catcode`@=12

\newcommand{\R}{\mathbb R}

\title{A scaling-invariant condition for the three-dimensional full compressible Navier--Stokes equations with large  oscillations
	\thanks{This research was partially supported by National Natural Science Foundation of China (No. 12371227) and Fundamental Research Funds for the Central Universities (No. SWU--KU24001).}
}

\author{Lin Xu,\ Xin Zhong{\thanks{Corresponding author. E-mail addresses: mathxu@email.swu.edu.cn (L. Xu), xzhong1014@amss.ac.cn (X. Zhong).}}
	\date{}\\
	\footnotesize School of Mathematics and Statistics, Southwest University, Chongqing 400715, P. R. China}
\begin{document}
	\maketitle

\begin{abstract}
We consider the Cauchy problem for the three-dimensional
full compressible Navier--Stokes equations with positive
far-field density $\rho_\infty$ and temperature $\theta_\infty$.
Let $\bar\rho\triangleq\|\rho_0\|_{L^\infty}$ and define
\begin{align*}
\frac{\bar\rho}{\sqrt{\theta_\infty}}\|\nabla u_0\|_{L^2}^2+R\bar\rho^2\sqrt{\theta_\infty}
	\int_{\mathbb R^3}
	\bigg[\frac12\rho_0|u_0|^2+R\theta_\infty\bigg( \rho_{0}\log\Big(\frac{\rho_0}{\rho_\infty}\Big)-\rho_0+\rho_\infty\bigg)
	+\frac{C_v}{2\theta_\infty}\rho_0|\theta_0-\theta_\infty|^2\bigg]dx,
\end{align*}
\textit{which is invariant under the two-parameter scaling of the system}, if such a quantity is sufficiently small, we prove the global existence of a unique strong solution, allowing interior vacuum and arbitrarily large pointwise oscillations in both the initial density and temperature. \textit{In particular, the threshold depends only on the physical coefficients and the temperature remains uniformly close to $\theta_\infty$ after a specific time.}

\end{abstract}



\setcounter{tocdepth}{2}
\tableofcontents
	
\section{Introduction and main results}

\subsection{The system of equations}

The motion of a viscous, heat-conducting gas is governed by the conservation laws of mass, momentum, and total energy. These laws describe the transport of mass and momentum, the work done by pressure, the conversion of kinetic energy into internal energy through viscous dissipation, and the diffusion of thermal energy through heat conduction. In the present paper, we consider the Cauchy problem for a three-dimensional viscous, heat-conducting ideal gas in $\mathbb R^3$. The unknown functions are the density $\rho=\rho(x,t)\geq0$, the velocity $u=u(x,t)\in\mathbb R^3$, and the absolute temperature $\theta=\theta(x,t)\geq0$. Let $P$ denote the pressure, $e$ the specific internal energy, and $E=e+\frac12|u|^2$ the specific total energy. The conservation laws of mass, momentum, and total energy take the form
\begin{align}\tag{FCNS}\label{FCNS}
\begin{cases}
\rho_t+\operatorname{div}(\rho u)=0,\\
(\rho u)_t+\operatorname{div}(\rho u\otimes u)+\nabla P
=\operatorname{div}\mathbb S(u),\\
(\rho E)_t+\operatorname{div}\left((\rho E+P)u\right)
+\operatorname{div}q=\operatorname{div}\left(\mathbb S(u)u\right),
\end{cases}
\end{align}
where $\mathbb S(u)$ is the viscous stress tensor and $q$ is the heat flux. For
an isotropic Newtonian fluid with constant viscosity coefficients, the
constitutive law for the stress tensor is given by
\begin{align*}
\mathbb S(u)
=2\mu D(u)+\lambda(\operatorname{div}u)I_3,
\quad
D(u)=\frac12\big( \nabla u+(\nabla u)^{\mathsf T}\big),
\end{align*}
where $I_3$ denotes the $3\times3$ identity matrix. The viscosity coefficients $\mu$ and $\lambda$ are assumed to satisfy the physical conditions
\begin{align*}
\mu>0,\quad 2\mu+3\lambda\geq0.
\end{align*}
The heat flux obeys Fourier's law $q=-\kappa\nabla\theta$ with a constant heat-conductivity coefficient $\kappa>0$. Throughout the paper, we consider a polytropic ideal gas, for which the pressure and specific
internal energy satisfy the constitutive relations
\begin{align*}
P=(\gamma-1)\rho e=R\rho\theta,
\quad
e=C_v\theta,
\quad
C_v=\frac{R}{\gamma-1},
\end{align*}
where $R>0$ is the gas constant, $\gamma>1$ is the adiabatic exponent, and
$C_v>0$ is the specific heat at constant volume.

For sufficiently smooth solutions, subtracting the kinetic energy balance from
the total energy equation in \eqref{FCNS}, one has the following equivalent form
\begin{align}\label{1}
\begin{cases}
\rho_t+\operatorname{div}(\rho u)=0,\\
\rho(u_t+u\cdot\nabla u)+\nabla P=\mu\Delta u+(\mu+\lambda)\nabla\operatorname{div}u,\\
C_v\rho(\theta_t+u\cdot\nabla\theta)+P\operatorname{div}u
=\kappa\Delta\theta+2\mu|  D(u)|^2+\lambda(\operatorname{div}u)^2.
\end{cases}
\end{align}
We supplement \eqref{1} with the initial data
\begin{align}\label{2}
(\rho,\rho u,\rho\theta)|_{t=0}=(\rho_0,\rho_0u_0,\rho_0\theta_0)
\quad\text{in }\mathbb R^3,
\end{align}
and the far-field behavior
\begin{align}\label{3}
(\rho,u,\theta)(x,t)\longrightarrow(\rho_\infty,0,\theta_\infty)
\quad\text{as }|x|\to\infty,\quad t\geq0,
\end{align}
where $\rho_\infty>0$ and $\theta_\infty>0$ are prescribed constants.

\subsection{Classical well-posedness results}

The well-posedness theory for the compressible Navier--Stokes equations has been extensively studied in mathematical fluid mechanics. Nevertheless, establishing the global existence and uniqueness of strong solutions in multiple dimensions remains challenging due to the nonlinear coupling among transport, viscous dissipation, and heat conduction. A foundational contribution to the full compressible Navier--Stokes system was made by Matsumura and Nishida \cite{MatsumuraNishida1980}, who proved the global existence and uniqueness of smooth solutions for sufficiently small perturbations of a constant equilibrium state in Sobolev spaces. Their analysis requires the equilibrium density and temperature to be strictly positive. Hence, the momentum and temperature equations retain their non-degenerate parabolic character.

When vacuum is allowed, the mathematical difficulties become considerably more significant. Indeed, the momentum and temperature equations become degenerate on the vacuum region. Consequently, the classical theory for non-degenerate parabolic systems is no longer directly applicable. In 2006, Cho and Kim \cite{ChoKim2006}
established the local existence and uniqueness of strong solutions of \eqref{1} with vacuum under the
compatibility condition
\begin{align}\label{ey}
\begin{cases}
-\mu\Delta u_0-(\mu+\lambda)\nabla\operatorname{div}u_0+\nabla(R\rho_0\theta_0)=\sqrt{\rho_0} g_1,\\
\kappa\Delta\theta_0+2\mu|D(u_0)|^2+\lambda(\operatorname{div}u_0)^2=\sqrt{\rho_0} g_2,
\end{cases}
\end{align}
for some $(g_1,  g_2)\in L^2(\mathbb R^3)$. The assumption \eqref{ey} ensures initial control of the density-weighted time derivatives of the velocity and temperature, respectively. Whether the compatibility condition \eqref{ey} can be weakened or removed has attracted considerable interest. A notable
advance was achieved by Lai, Xu, and Zhang \cite{LaiXuZhang2022}, who demonstrated the local well-posedness without imposing \eqref{ey}$_{2}$. Their approach relies on time-weighted estimates to control the initial-layer temperature and its time derivatives. Subsequently, Li and Zheng \cite{LZ2023} refined the local theory without imposing the compatibility condition \eqref{ey}.  The central idea is to replace the initial compatibility conditions with weaker initial trace conditions coupled with singular-in-time weighted energy estimates.

Progress in the local well-posedness theory has also enabled some global existence results for system \eqref{1} with $(0,0,0)$ as the far-field behavior. In this direction, Wen and Zhu \cite{WenZhu2017} and Liang \cite{L21} showed the global existence and uniqueness of strong solutions with sufficiently small initial mass and energy, respectively. Building on their local theory, Lai, Xu, and Zhang \cite{LaiXuZhang2022} proved the global well-posedness and exponential decay for classical solutions  under a smallness condition on the total energy. More recently, Zhang, Wen, and Liang \cite{ZhangWenLiang2025} established the global well-posedness under a smallness assumption involving the initial velocity gradient and the density-weighted temperature. Compared with the case of vacuum at infinity, strictly positive far-field density and temperature pose different analytical difficulties. In particular, under the far-field condition \eqref{3}, both the total mass and the total internal energy are infinite over $\mathbb R^3$. Therefore, the energy estimates must be formulated relative to the nonzero equilibrium state $(\rho_\infty,0,\theta_\infty)$. Under the condition \eqref{3}, Huang and Li \cite{HL2018} obtained the global existence and uniqueness of classical solutions with small initial relative free energy, allowing the initial density to contain interior vacuum.

\subsection{Critical regularity and scaling of the system}

The full compressible Navier--Stokes equations possess a mixed hyperbolic--parabolic structure. This structure suggests that a natural scaling of the system. We recall the classical parabolic scaling of \eqref{1}. For any $\ell>0$, set
\begin{align}\label{eqr}
\rho^\ell(x,t)\triangleq\rho(\ell x,\ell^2t),\quad
u^\ell(x,t)\triangleq\ell u(\ell x,\ell^2t),\quad
\theta^\ell(x,t)\triangleq\ell^2\theta(\ell x,\ell^2t).
\end{align}
A direct calculation shows that the system \eqref{1} is invariant under \eqref{eqr} provided the pressure law verifies
\begin{align*}
P^\ell(\rho,\theta)=\ell^2P(\rho,\theta).
\end{align*}
This condition is naturally satisfied for the ideal gas law $P=R\rho\theta$, so \eqref{eqr} preserves the system \eqref{1}.

In three dimensions, the scaling property of homogeneous Besov spaces,
\begin{align*}
\left\|\ell^\alpha f(\ell\cdot)\right\|_{\dot B^s_{p^{\prime},1}}
\sim \ell^{\alpha+s-\frac{3}{p^{\prime}}}
\|f\|_{\dot B^s_{p^{\prime},1}},
\end{align*}
implies that the corresponding scaling-critical regularities are given by
\begin{align*}
(\rho_0-\rho_\infty)\in\dot B^{3/p^{\prime}}_{p^{\prime},1},\quad
u_0\in\dot B^{3/p^{\prime}-1}_{p^{\prime},1},\quad
(\theta_0-\theta_\infty)\in\dot B^{3/p^{\prime}-2}_{p^{\prime},1}.
\end{align*}
Danchin \cite{DanchinLocal2001} established the local existence in $L^{p^{\prime}}$-based critical Besov spaces for $1\leq p^{\prime}<3$ and uniqueness for $1\leq p^{\prime}<2$, provided that the initial density is sufficiently close to a positive constant. Under slightly stronger regularity assumptions, he also
obtained the local well-posedness for large initial density perturbations away from vacuum. The uniqueness issue at the critical exponent $p^{\prime}=2$ was subsequently resolved in \cite{Danchin2005}. By reformulating the system in Lagrangian coordinates, Chikami and Danchin~\cite{ChikamiDanchin2015} removed the smallness assumption on the initial density perturbation at critical regularity while retaining $\inf_{\mathbb R^3}\rho_0>0$. Their local well-posedness theory covers $1<p^{\prime}<6$ in the Lagrangian formulation based on the total energy and $1<p^{\prime}<3$ in the Eulerian coordinates. The restriction $p^{\prime}<3$ is sharp in this critical Besov framework. Indeed, Chen, Miao, and Zhang \cite{ChenMiaoZhang2015} proved norm inflation for the temperature in
$\dot B^{3/p^{\prime}-2}_{p^{\prime},1}$ for $p^{\prime}>3$, and Aoki and Iwabuchi \cite{AokiIwabuchi2025} extended this result to the endpoint $p^{\prime}=3$. For small perturbations of a stable equilibrium with positive density and temperature, Danchin \cite{Danchin2001} derived the global well-posedness in $L^2$-based critical Besov spaces. A key ingredient in his analysis is the separate treatment of low and high frequencies. At low frequencies, the first-order coupling terms predominate, whereas at high frequencies, the density perturbation exhibits damping and the velocity and temperature enjoy parabolic smoothing. Building on this approach, Danchin and He \cite{DanchinHe2016} extended the global theory to $L^{p^{\prime}}$-based critical Besov spaces. Under an additional smallness assumption on the low-frequency part of the initial perturbation in a Besov space of negative order, Danchin and Xu \cite{DanchinXu2018} obtained algebraic decay estimates for the resulting global solutions.

For any $a,b>0$, define
\begin{align}\label{eqt}
\rho^{a,b}(x,t)\triangleq\frac{a}{b}\rho(ax,abt),\quad
u^{a,b}(x,t)\triangleq b u(ax,abt),\quad
\theta^{a,b}(x,t)\triangleq b^2\theta(ax,abt).
\end{align}
The system \eqref{1} is invariant under the exact two-parameter scaling transformation \eqref{eqt}, please see \ref{sec} for a detailed derivation. Noting that classical parabolic scaling corresponds to the one-parameter specialization $a=b=\ell$. For general $a$ and $b$, the above critical norms satisfy
$$
\|\rho_0^{a,b}-\rho_\infty^{a,b}\|_{\dot B^{3/p^{\prime}}_{p^{\prime},1}}
\sim\frac{a}{b}\|\rho_0-\rho_\infty\|_{\dot B^{3/p^{\prime}}_{p^{\prime},1}},
\|u_0^{a,b}\|_{\dot B^{3/p^{\prime}-1}_{p^{\prime},1}}
\sim\frac{b}{a}\|u_0\|_{\dot B^{3/p^{\prime}-1}_{p^{\prime},1}},
\|\theta_0^{a,b}-\theta_\infty^{a,b}\|_{\dot B^{3/p^{\prime}-2}_{p^{\prime},1}}
 \sim\frac{b^2}{a^2}\|\theta_0-\theta_\infty\|_{\dot B^{3/p^{\prime}-2}_{p^{\prime},1}}.
$$
Thus, a norm need not be invariant under \eqref{eqt}, although it is critical for \eqref{eqr}. We are therefore led to ask whether the global well-posedness can be established under an invariant smallness condition with respect to the two-parameter scaling \eqref{eqt}.

A major breakthrough in this direction was achieved by Li \cite{JinkaiLi2020}, who proved the global existence of strong solutions of \eqref{1} with far-field vacuum under the smallness condition of a scaling-invariant quantity
\begin{align*}
\mathcal L_0\triangleq \bar\rho\left(\|\rho_0\|_{L^3}+\bar\rho^2\|\sqrt{\rho_0}u_0\|_{L^2}^2\right)
\left(\|\nabla u_0\|_{L^2}^2+\bar\rho\|\sqrt{\rho_0}E_0\|_{L^2}^2\right), \quad
E_0\triangleq C_v\theta_{0}+\frac12|u_{0}|^2.
\end{align*}
Although $\mathcal L_0$ is invariant under the exact scaling \eqref{eqt}, an additional viscosity restriction $\lambda<2\mu$ is required. From a physical perspective, such a restriction may exclude physically relevant regimes, since the bulk viscosity $\lambda$ of certain gases can exceed their shear viscosity $\mu$ by several orders of magnitude. As noted by Cramer \cite{Cramer2012}:
\begin{quote}
\textit{Several fluids, including common diatomic gases, are seen to have bulk viscosities which are hundreds or thousands of times larger than their shear viscosities.}
\end{quote}
Subsequently, Wen \cite{Wen2025} removed this viscosity restriction and established the global well-posedness of strong solutions with a modified scaling-invariant quantity
\begin{align*}
\mathcal W_0\triangleq \bar\rho\left(\|\rho_0\|_{L^3}+\bar\rho^2\|\sqrt{\rho_0}u_0\|_{L^2}^2\right)
\left(\|\nabla u_0\|_{L^2}^2+\bar\rho\|\sqrt{\rho_0}\theta_0\|_{L^2}^2\right).
\end{align*}
It should be pointed out that the smallness thresholds in \cite{JinkaiLi2020,Wen2025} depend on the physical coefficients of the system. More recently, Xu and the second author \cite{HaoXuZhong2026} introduced a coefficient-coupled scaling-invariant quantity which is independent of the system parameters.

\subsection{Observations, motivation, and difficulties}

The following four observations motivate our study of the full compressible Navier--Stokes equations with positive far-field density and temperature.

\medskip
\noindent$\bullet$\quad
Under the two-parameter scaling \eqref{eqt}, the ideal gas law gives
\begin{align*}
P^{a,b}(x,t)=abP(ax,abt).
\end{align*}
Taking $a=b=\ell$ recovers the classical parabolic scaling \eqref{eqr}, for which $P^\ell(x,t)=\ell^2P(\ell x,\ell^2t)$. While \eqref{eqr} alone does not imply invariance.

\medskip
\noindent$\bullet$\quad
The critical-space results discussed above require the density to be uniformly bounded away from zero. Such an assumption excludes initial data with  vacuum, even when the far-field density is strictly positive.

\medskip
\noindent$\bullet$\quad
The scaling-invariant criteria of Li \cite{JinkaiLi2020} and Wen \cite{Wen2025} for far-field vacuum involve $\|\rho_0\|_{L^3}$, which is infinite when $\rho_0(x)\to\rho_\infty>0$ as $|x|\to\infty$. Moreover, under \eqref{3}, both the total mass and the total energy are infinite.

\medskip
\noindent$\bullet$\quad
In our recent work \cite{XuZhong} concerning the isentropic compressible Navier--Stokes equations with $P(\rho)=A\rho^\gamma$ and $\rho_\infty>0$, we obtained a global well-posedness result based on the smallness of
\begin{align}\label{isn}
\mathcal S_0^{\mathrm{isn}}\triangleq\rho_\infty^{\frac{3-\gamma}{2}}
\left[\|\nabla u_0\|_{L^2}^2+P(\rho_\infty)\int_{\mathbb R^3}\left(\frac12\rho_0|u_0|^2+G(\rho_0)\right)\,dx
\right],
\end{align}
where $G$ denotes the relative potential energy density with respect to $\rho_\infty$. Although $\mathcal S_0^{\mathrm{isn}}$ is invariant under the natural scaling of the isentropic system, the smallness threshold still depends on $\bar\rho/\rho_\infty$.

The objective of the present paper is twofold. First, we seek a quantity guaranteing the global well-posedness of strong solutions that is invariant under the two-parameter scaling \eqref{eqt} and allows interior vacuum and large pointwise oscillations of the initial density and temperature. Second, we aim to remove the dependence of the smallness threshold on $\bar\rho/\rho_\infty$.

The main analytical obstacle lies in the structure of the pressure perturbation. Setting
$P_\infty\triangleq R\rho_\infty\theta_\infty$, we decompose the pressure perturbation as
\begin{align*}
P-P_\infty=R\theta_\infty(\rho-\rho_\infty)+R\rho(\theta-\theta_\infty).
\end{align*}
Unlike the isentropic case, the pressure perturbation couples the density and temperature perturbations, both
of which must be controlled simultaneously even when the initial density exhibits vacuum and large oscillations.  Although the background pressure $P_\infty$ is a natural choice and yields a scaling-invariant quantity analogous
to \eqref{isn}, yet the corresponding smallness threshold still depends on $\bar\rho/\rho_\infty$. To eliminate this dependence, we introduce the pressure term
\begin{align}\label{ppp}
P_*=R\bar\rho\theta_\infty
\end{align}
and consider the following scaling-invariant quantity
\begin{align*}
\frac{\bar\rho}{\sqrt{\theta_\infty}}\left(\|\nabla u_0\|_{L^2}^2+R\bar\rho\theta_\infty\mathcal H(0)\right).
\end{align*}
We emphasize that explicitly incorporating $\bar\rho$ into this quantity allows us to choose the smallness
threshold independently of $\bar\rho/\rho_\infty$.

A further difficulty is that the classical relative free energy is ill-suited for controlling the temperature gradient when the initial temperature develops large peaks. The relative free energy is defined by
\begin{align*}
\mathcal E(t)\triangleq \int_{\mathbb R^3}\bigg(\frac12\rho|u|^2+R\theta_\infty\Phi_\infty(\rho)
+C_v\rho\Psi_\infty(\theta)\bigg)dx,
\quad \text{where}\quad
\Psi_\infty(\theta)\triangleq \theta-\theta_\infty-\theta_\infty\log\frac{\theta}{\theta_\infty}.
\end{align*}
Testing the momentum and temperature equations with $u$ and $1-\theta_\infty/\theta$, respectively, yields
\begin{align}\label{117}
\mathcal E(t)+\theta_\infty\int_0^t\int\bigg(\frac{2\mu|D(u)|^2
+\lambda(\operatorname{div}u)^2}{\theta}+\kappa\frac{|\nabla\theta|^2}{\theta^2}\bigg)dxds
=\mathcal E(0).
\end{align}
Without an upper bound on $\theta$, the dissipation in \eqref{117} does not directly control the unweighted $L^2$ norms of $\nabla u$ and $\nabla\theta$ in space and time. To overcome this difficulty, we test the temperature equation by $\left(\theta-\theta_\infty\right) /\theta_\infty$. This multiplier generates the heat-dissipation term and leads to the quadratic perturbation energy
\begin{align*}
\mathcal H(0)\triangleq \int_{\mathbb R^3}\bigg(\frac12\rho_0|u_0|^2
+R\theta_\infty\Phi_\infty(\rho_0)+\frac{C_v}{2\theta_\infty}\rho_0(\theta_0-\theta_\infty)^2
\bigg)dx,
\end{align*}
where $\Phi_\infty(\rho)\triangleq\rho\log\frac{\rho}{\rho_\infty}-\rho+\rho_\infty.$
This observation motivates the use of the quadratic relative energy $\mathcal H(0)$ in the construction
of our scaling-invariant initial quantities $\mathcal S_0$ and $\mathcal S_0^*$ (see Theorems \ref{th1} and \ref{th2}).

\subsection{Main results}

Before stating our main results, we give some notations which will be used throughout this paper.

\medskip
\noindent\textbf{Notation.}

$\bullet$ For an integer $k\geq0$ and
$1\leq q\leq\infty$, we define $D^1\triangleq\{v\in L^6(\R^3):\nabla v\in L^2(\R^3)\}$,
\begin{gather*}
	D^{k,q}(\mathbb{R}^{3})\triangleq \{ u \in L^1_{loc}(\mathbb{R}^{2}) \mid \|\nabla^k u\|_{L^q} < \infty \}, \ \|u\|_{D^{k,q}} \triangleq \|\nabla^k u\|_{L^{q}(\mathbb{R}^{3})},\ \|  u \|_{L^{q}}\triangleq\|u \|_{L^{q}(\mathbb{R}^{3})}, \\
	W^{k,q}(\mathbb{R}^{3}) \triangleq L^q(\mathbb{R}^{3}) \cap D^{k,q}(\mathbb{R}^{3}), \ D^k(\mathbb{R}^{3}) \triangleq D^{k,2}(\mathbb{R}^{3}), \ H^k(\mathbb{R}^{3}) \triangleq W^{k,2}(\mathbb{R}^{3}),\\
	\|(\cdot, \ldots, \cdot)\|_{X} \triangleq\|\cdot\|_{X}+\ldots+\|\cdot\|_{X}, \quad\|\cdot\|_{X \cap Y} \triangleq\|\cdot\|_{X}+\|\cdot\|_{Y}.
\end{gather*}

$\bullet$
Unless otherwise specified, $c$ and $C$ denote generic
positive constants that may vary from line to line.   $C_\varsigma$ denotes a generic positive
constant depending on $\varsigma$.

$\bullet$
$
{\displaystyle\int} \cdot \, d x \triangleq {\displaystyle\int}_{\mathbb{R}^{3}} \cdot \, d x,\quad  \dot{u}\triangleq u_t+u\cdot\nabla u, \quad A:B=\operatorname{tr}(A^\top B)$
is the Frobenius inner product.

$\bullet$
$
P_\infty= R\rho_\infty\theta_\infty,\quad
p\triangleq P(\rho)-P_\infty, \quad \bar\rho=\|\rho_0\|_{L^\infty},\quad r\triangleq\rho-\rho_\infty,\quad \tau\triangleq\theta-\theta_\infty, \quad M_{\rho}\triangleq \frac{\bar\rho}{\rho_\infty}\geq1$.

$\bullet$
The effective viscous flux and vorticity are defined by
\begin{align*}
	F\triangleq\nu\operatorname{div}u-p,
	\quad\omega\triangleq\operatorname{curl}u=\nabla\times u,\quad \nu\triangleq2\mu+\lambda>0.
\end{align*}

$\bullet$
Denote
\begin{align*}
	\Phi_\infty(\rho) =\rho\log\frac{\rho}{\rho_\infty}-\rho+\rho_\infty,\quad
	\mathcal H(t) =\int\left[
	\frac12\rho|u|^2+R\theta_\infty\Phi_\infty(\rho)
	+\frac{C_v}{2\theta_\infty}\rho|\theta-\theta_\infty|^2
	\right]  \, dx.
\end{align*}

The strong solutions considered in this paper are defined as follows.
\begin{definition}\label{def}
Let $T>0$ and $q\in(3,6)$. Assume that the initial data $(\rho_0\geq 0,u_0, \theta_0\geq 0)$ satisfies
\begin{align}\label{sou}
(\rho_{0}-\rho_{\infty})\in H^{1} \cap W^{1, q}, \quad u_{0} \in D^{1,2}, \quad
(\sqrt{\rho_{0}} u_{0}, \sqrt{\rho_{0}}\left(\theta_{0}-\theta_{\infty}\right))\in L^{2}.
\end{align}
A triple $(\rho,u,\theta)$ is a strong solution on $[0,T]$ if it satisfies \eqref{1} almost everywhere in
$\mathbb R^3\times(0,T)$ and satisfies
\begin{align}\label{defs}
\begin{cases}
(\rho-\rho_\infty)\in C([0,T];H^1\cap W^{1,q}),\ \rho_t\in L^\infty(0,T;L^2),\\
\sqrt\rho u\in C([0,T];L^2),\ \sqrt\rho u_t\in L^2(0,T;L^2),\\
u\in L^\infty(0,T;H^1)\cap L^2(0,T;H^2)\cap L^1(0,T;W^{2,q}),\\
\sqrt t u\in L^\infty(0,T;H^2)\cap L^2(0,T;W^{2,q}),\ \sqrt t u_t\in L^2(0,T;H^1),\\
\sqrt\rho \tau\in C([0,T];L^2),\ \tau\in L^2(0,T;H^1),\\
\sqrt t \tau\in L^\infty(0,T;H^1)\cap L^2(0,T;H^2),\ \sqrt t \sqrt\rho\,\theta_t\in L^2(0,T;L^2),\\
t\tau\in L^2(0,T;W^{2,6}),\ t\theta_t\in L^2(0,T;H^1).
\end{cases}
\end{align}
The solution is global if it is a strong solution on $[0,T]$ for every $T>0$.
\end{definition}
\begin{remark}
Since $q>3$, the Gagliardo--Nirenberg inequality yields $(\rho-\rho_\infty)\in C([0,T];C_0)$,
where $C_0$ denotes the space of continuous functions vanishing at infinity. Hence, $\sqrt{\rho}\in C([0,T];L^\infty)$.	Recalling that $(\sqrt{\rho} u,\sqrt{\rho} (\theta-\theta_\infty))\in C([0,T];L^2)$, we deduce from
\begin{align*}
\rho u = \sqrt{\rho} (\sqrt{\rho} u),\quad\rho\theta-\rho_\infty\theta_\infty = \sqrt{\rho}
\left( \sqrt{\rho} (\theta-\theta_\infty)\right)+\theta_\infty(\rho-\rho_\infty)
\end{align*}
that $(\rho u, \rho\theta-\rho_\infty\theta_\infty)\in C([0,T];L^2)$. This shows that the initial values of $\rho u$ and $\rho \theta$ are well-defined.
\end{remark}
	
Our first result is the following.
\begin{theorem}\label{th1}
For $M_{\rho}= \bar\rho/\rho_\infty$ and $\bar\rho=\|\rho_0\|_{L^\infty}$. Assume that the initial data $(\rho_0,u_0, \theta_{0})$ satisfies \eqref{sou}. Then there exists a positive constant $\varepsilon_0=\varepsilon_0(M_{\rho},R,C_v,\mu,\kappa,\lambda)$ such that if
\begin{align}\label{sca}
\mathcal S_0\triangleq\frac{\rho_\infty}{\sqrt{\theta_\infty}}
\left( \|\nabla u_0\|_{L^2} ^2+P_\infty\mathcal H(0)\right)
\leq\varepsilon_0,
\end{align}
the Cauchy problem \eqref{1}--\eqref{3} admits a unique global strong solution $(\rho,u,\theta)$ satisfying
\begin{align}\label{dian}
\begin{cases}
0 \leq \rho(x, t) \leq 2 \bar{\rho},  & \quad x \in \mathbb{R}^{3},\ t \geq 0, \\ \frac{\theta_\infty}{2}
\leq\theta(x,t)
\leq\frac{3\theta_\infty}{2},
& \quad x \in \mathbb{R}^{3},\ t \geq  \nu/P_\infty.
\end{cases}
\end{align}
Moreover, one has the following large-time behaviors
\begin{gather}
\lim_{t\to\infty}\big(\|(\nabla u(t), \nabla\tau(t))\|_{L^2\cap L^6}+\|\nabla^2\tau(t)\|_{L^2}
+\|(\sqrt\rho \dot u(t), \sqrt\rho \dot\theta(t))\|_{L^2}\big)=0,\label{l11} \\
\lim_{t\to\infty}\big(\|(u,\theta -\theta_{\infty})(t)\|_{L^{q_1}\cap L^\infty}
+\|(\rho(t)-\rho_{\infty},P(t)-P_{\infty})\|_{L^{q_{1}}}\big)=0,\quad 2<q_{1}<\infty.\label{l111}
\end{gather}
\end{theorem}

Using $\bar\rho$ and $P_*$ in \eqref{ppp}, we state our second result.
\begin{theorem}\label{th2}
Assume that the initial data $(\rho_0,u_0,\theta_{0})$ satisfies \eqref{sou}. Then there exists a positive constant $\varepsilon^*=\varepsilon^*( R,C_v,\mu,\kappa,\lambda)$ such that if
\begin{align}\label{sca1}
\mathcal S_0^*\triangleq\frac{\bar\rho}{\sqrt{\theta_\infty}}
\left(\|\nabla u_0\|_{L^{2}}^2+P_*\mathcal H(0)\right)\leq \varepsilon^*,
\end{align}
the Cauchy problem \eqref{1}--\eqref{3} admits a unique global strong solution $(\rho,u,\theta)$ satisfying
\begin{align}\label{dian2}
\begin{cases}
0\leq\rho(x,t)\leq 2 \bar{\rho}, & \quad x \in \mathbb{R}^{3},\ t \geq 0, \\ \frac{\theta_\infty}{2}
\leq\theta(x,t)\leq\frac{3\theta_\infty}{2},
& \quad x\in \mathbb{R}^{3},\ t \geq  \nu/P_*.
\end{cases}
\end{align}
Moreover, \eqref{l11} and \eqref{l111} also hold.
\end{theorem}
\begin{remark}[Scaling invariance]
It should be noted that both $\mathcal S_0$ and $\mathcal S_0^*$ are invariant under the two-parameter scaling \eqref{eqt}; see \ref{sec} for details. Since $P_*=M_\rho P_\infty$ and $M_\rho\geq1$, one has
\begin{align}\label{eqson}
M_\rho\mathcal S_0\leq\mathcal S_0^*\leq M_\rho^2\mathcal S_0.
\end{align}
Thus, although the initial quantity \eqref{sca1} imposes a stronger smallness condition for a given threshold when $M_\rho>1$, yet its smallness threshold is independent of $M_\rho$.
	
It is worth pointing out that the density ratio $M_\rho=\bar\rho/\rho_\infty$ is invariant under the exact scaling \eqref{eqt}. Actually,
\begin{align*}
M_\rho^{a,b}\triangleq \frac{\bar\rho^{a,b}}{\rho_\infty^{a,b}}=\frac{(a/b)\bar\rho}{(a/b)\rho_\infty}=M_\rho.
\end{align*}
Consequently, the dependence of the smallness threshold on $M_\rho$ cannot be eliminated by rescaling alone. This highlights the distinction between \eqref{sca} and \eqref{sca1}.
\end{remark}

\begin{remark}
A noteworthy feature of Theorem \ref{th1} is that it provides an explicit characteristic time
\begin{align*}
t_*\triangleq\frac{\nu}{P_\infty}=\frac{2\mu+\lambda}{R\rho_\infty\theta_\infty},
\end{align*}
beyond which the temperature remains uniformly close to its far-field value in the sense that
\begin{align*}
\sup_{t\geq t_*}\|\theta(t)-\theta_\infty\|_{L^\infty}\leq\frac{\theta_\infty}{2}.
\end{align*}
Interestingly, this characteristic time depends only on the physical coefficients and the prescribed far-field state, regardless of the initial temperature oscillations.
\end{remark}

\begin{remark}[Large initial temperature]
The smallness of $\mathcal S_0$ does not impose a prescribed $L^\infty$ bound on the initial temperature, nor does it require	the initial temperature gradient to be small in $L^2$.
	
Actually, let $\phi\in C_c^\infty(\mathbb R^3)$ satisfy $0\leq\phi\leq1$ and $\phi=1$ in $B_1(0)$. For each integer $N\geq1$, set
\begin{align*}
\rho_0^{(N)}=\rho_\infty,\quad u_0^{(N)}=0,\quad\theta_0^{(N)}(x)=\theta_\infty[1+N\phi(Nx)].
\end{align*}
A direct computation indicates that
\begin{gather*}
\|\theta_0^{(N)}\|_{L^\infty}=\theta_\infty\left(1+N\|\phi\|_{L^\infty}\right)\longrightarrow\infty,
\quad\|\nabla\theta_0^{(N)}\|_{L^2} ^2=\theta_\infty^2N\|\nabla\phi\|_{L^2} ^2\longrightarrow\infty,\quad
\text{as}\ \ N\rightarrow\infty,\\[1mm]
\left\|\sqrt{\rho_0^{(N)}}(\theta_0^{(N)}-\theta_\infty)\right\|_{L^2} ^2
=\rho_\infty\theta_\infty^2N^{-1}\|\phi\|_{L^2} ^2.
\end{gather*}
Since the initial density is constant and the initial velocity vanishes, we obtain
\begin{align*}
\mathcal S_0^{(N)}=\frac{\rho_\infty}{\sqrt{\theta_\infty}}P_\infty\frac{C_v}{2\theta_\infty}
\left\|\sqrt{\rho_0^{(N)}}(\theta_0^{(N)}-\theta_\infty)\right\|_{L^2} ^2
=\frac{RC_v}{2}\rho_\infty^3\theta_\infty^{3/2}N^{-1}\|\phi\|_{L^2} ^2\longrightarrow0,\quad
\text{as}\ \ N\rightarrow\infty.
\end{align*}
Thus, arbitrarily large initial temperature peaks and temperature gradients are compatible with an arbitrarily small scaling-invariant initial quantity.
\end{remark}

For bounded positive initial temperatures, Theorem \ref{th1} also yields a criterion in terms of $\mathcal E(0)$. Its scaling invariance is verified in \ref{sec}.

\begin{corollary}\label{cor}
Under the assumptions of Theorem \ref{th1}, we additionally assume that $\bar\theta\triangleq\|\theta_0\|_{L^\infty}<\infty$. If
\begin{align}\label{scaa}
\mathcal S_0^{**}\triangleq\frac{\rho_\infty}{\sqrt{\theta_\infty}}\left( \|\nabla u_0\|_{L^2}^2+
\frac{\bar\theta}{\theta_\infty}P_\infty\mathcal E(0)\right)\leq\varepsilon_0
\end{align}
with $\varepsilon_0$ being the same as that in Theorem \ref{th1}, then the Cauchy problem \eqref{1}--\eqref{3} admits a unique global strong solution.
\end{corollary}

\begin{proof}
Applying $z-1-\log z\geq(z-1)^2/(2\max\{z,1\})$ with $z=\theta_0/\theta_\infty$ gives
\begin{align*}
\Psi_\infty(\theta_0)\geq\frac{|\theta_0-\theta_\infty|^2}{2\max\{\theta_0,\theta_\infty\}}
\geq\frac{|\theta_0-\theta_\infty|^2}{2\bar\theta}.
\end{align*}
Hence $\mathcal H(0)\leq(\bar\theta/\theta_\infty)\mathcal E(0)$ and $\mathcal S_0\leq\mathcal S_0^{**}\leq\varepsilon_0$. The conclusion follows from Theorem \ref{th1}.
\end{proof}

\begin{remark}[Arbitrarily large initial relative free energy]
\label{rem:large-relative-energy}
We emphasize that \eqref{sca} and \eqref{sca1} allow the initial relative free energy $\mathcal E(0)$ used in \cite{HL2018} to be arbitrarily large. Indeed, for each $N_{1}\geq1$, set
\begin{align*}
\rho_0^{(N_{1})}=\rho_\infty,\quad u_0^{(N_{1})}=0,\quad\theta_0^{(N_{1})}(x)
=\theta_\infty\big[1-(1-e^{-N_{1}^5})\phi(N_{1}x)\big].
\end{align*}
Since $\bar\rho=\rho_\infty$, a change of variables yields
\begin{align}\label{eqS0}
\mathcal S_0^{(N_{1})}=(\mathcal S_0^*)^{(N_{1})}=\frac{RC_v}{2}\rho_\infty^3\theta_\infty^{3/2}
(1-e^{-N_{1}^5})^2N_{1}^{-3}\|\phi\|_{L^2}^2\longrightarrow0
\end{align}
as $N_{1}\to\infty$. On the other hand, owing to $\theta_0^{(N_{1})}=\theta_\infty e^{-N_{1}^5}$ in $B_{1/N_{1}}(0)$,
\begin{align}\label{eqE0}
\mathcal E^{(N_{1})}(0) \geq C_v\rho_\infty\theta_\infty|B_1(0)|N_{1}^{-3}
\big(e^{-N_{1}^5}-1+N_{1}^5\big) \geq c\rho_\infty\theta_\infty N_{1}^2\longrightarrow+\infty
\end{align}
as $N_{1}\to\infty$, where $c>0$ is independent of $N_{1}$.
\end{remark}

\subsection{Strategy of the proof}
We briefly explain the main difficulties and key ideas in the proofs of Theorems \ref{th1} and \ref{th2}. According to the blow-up criterion \eqref{baopo1}, it suffices to bound $\|\rho\|_{L^\infty(0,T;L^\infty)}$
and $\int_0^T\|\nabla\theta\|_{L^2}^2dt$. The difficulty is that the estimate for $\nabla\theta$ requires an upper bound of density, while the temperature enters the density equation through the pressure. In fact, the continuity equation along particle trajectories takes the form
\begin{align*}
\frac{d}{dt}\rho+\frac{R\theta_\infty}{\nu}\rho(\rho-\rho_\infty)
=-\frac{\rho}{\nu}\left(F+R\rho\tau\right).
\end{align*}
Since the term $\rho(\rho-\rho_\infty)$ provides a damping mechanism whenever $\rho>\rho_\infty$, the key for obtaining a uniform upper bound of density is to derive suitable time-integrated estimates for both $\|F\|_{L^\infty}$ and $\|\tau\|_{L^\infty}$. This is the main issue in closing the bootstrap arguments in Propositions \ref{boot} and \ref{boot1}.

We first establish the low-order estimates. The starting point is to eliminate the pressure term $\int p\operatorname{div}u\,dx$ in the kinetic energy identity, see \eqref{ji}. In view of the decomposition
\begin{align*}
p=R\theta_\infty(\rho-\rho_\infty)+R\rho\tau,
\end{align*}
adding $R\theta_\infty$ times the relative density identity \eqref{31} to the kinetic energy identity cancels the
contribution of the density perturbation, leaving $R\int\rho\tau\operatorname{div}u\,dx$. To cancel this remaining term, we multiply the temperature equation by $\tau/\theta_\infty$ and integrate over $\mathbb R^3$. Indeed, since $\theta=\theta_\infty+\tau$, the pressure term can be decomposed as
\begin{align*}
-\frac{1}{\theta_\infty}\int P\tau\operatorname{div}u\,dx=-R\int\rho\tau\operatorname{div}u\,dx-\frac{R}{\theta_\infty}
\int\rho\tau^2\operatorname{div}u\,dx.
\end{align*}
The first term on the right-hand side yields the desired cancellation (see \eqref{35}--\eqref{37}).
However, the energy identity \eqref{38} for $\mathcal H$ still involves two nonlinear terms,
\begin{align*}
\frac{1}{\theta_\infty}\int Q(\nabla u)\tau\,dx
\quad\text{and}\quad
-\frac{R}{\theta_\infty}\int\rho\tau^2\operatorname{div}u\,dx,
\end{align*}
neither of which has a definite sign.

To control these terms, we test the momentum equation with $u_t$ and use the pressure equation to estimate the effective viscous flux and vorticity. The main difficulty comes from the background pressure term in \eqref{41}. The energy identity gives
\begin{align*}
\frac{\gamma P_\infty}{\nu}\int F\operatorname{div}u\,dx
=-\frac{d}{dt}\left(\frac{\gamma P_\infty}{2\nu}\int\rho|u|^2dx\right)
-\frac{\gamma\mu P_\infty}{\nu}\|\omega\|_{L^2}^2.
\end{align*}
This explains the kinetic energy correction in \eqref{bbb} and the additional dissipation for the vorticity. We then combine \eqref{43} with \eqref{38} multiplied by $LP_\infty$. Taking $L$ sufficiently large allows us to absorb the mixed term $\int\nabla F\cdot\nabla\tau\,dx$. The smallness assumption in \eqref{cp1} allows us to absorb the remaining terms in \eqref{41}, yielding the low-order estimate \eqref{300} in terms of $\mathcal S_0$. For Theorem \ref{th2}, we consider $\mathcal B+L_*P_*\mathcal H$.  The advantage of using $P_*$ is that the pressure estimate \eqref{70} and the low-order bound \eqref{81} in terms of $\mathcal S_0^*$ are uniform in $M_\rho$.

We next establish first-order time-weighted estimates. Testing the temperature equation by $\dot\theta$ gives \eqref{m9}. The dissipation $\|\sqrt\rho \dot\theta\|_{L^2}^2$ alone does not control this estimate. We therefore introduce the modified energy
\begin{align*}
\mathcal K_\theta(t)\triangleq\frac{\kappa}{2}\|\nabla\tau\|_{L^2}^2-\int Q(\nabla u)\tau\,dx.
\end{align*}
We estimate the term involving $\nabla\dot u$ by combining this identity with the energy estimate \eqref{m6} for $\dot u$. With the weights $\sigma(t)\triangleq\min\{1,P_\infty t/\nu\}$ and $\sigma_*(t)\triangleq\min\{1,P_*t/\nu\}$, we obtain \eqref{zui1} and \eqref{z1}, respectively. In both cases, it remains to estimate the weighted time integral of $\|\nabla u\|_{L^4}^4$.

The main difference between two proofs lies in the estimate of $\|\rho-\rho_\infty\|_{L^4}^4$ required by the  inequality \eqref{eqh}. For Theorem \ref{th1}, we multiply the equation \eqref{mi} for $\rho-\rho_\infty$ by $4(\rho-\rho_\infty)^3$. The estimate \eqref{m19} contains the damping coefficient $P_\infty/\nu$ and
leads to \eqref{m5}. However, using the same argument with $\sigma_*$ would introduce a factor of $M_\rho$. Indeed, for the term involving $\sigma_*'$, \eqref{90} gives
\begin{align*}
\frac{\nu\theta_\infty^{5/2}}{P_\infty}\int_0^T\sigma_*'(t)\|\rho-\rho_\infty\|_{L^4}^4\,dt
\leq \frac{C\theta_\infty^{5/2}\bar\rho^2}{P_\infty}\sup_{0\leq t\leq T}\|\rho-\rho_\infty\|_{L^2}^2
\leq C M_\rho\mathcal S_0^*.
\end{align*}
To overcome this difficulty, we introduce the density potential $\Phi_{\infty,4}$ in \eqref{z2}. As shown in Lemma \ref{lemfour}, the renormalized continuity equation yields
\begin{align*}
\frac{d}{dt}\int\Phi_{\infty,4}(\rho)\,dx+\frac{R\theta_\infty}{\nu}\|\rho-\rho_\infty\|_{L^4}^4
=-\frac1\nu\int(\rho-\rho_\infty)^3(F+R\rho\tau)dx.
\end{align*}
The coefficient of the fourth-power term is now independent of $\rho_\infty$. Moreover, $\Phi_{\infty,4}(\rho)\leq12\bar\rho^2\Phi_\infty(\rho)$, so the term involving $\sigma_*'$ is controlled by the low-order estimate \eqref{81}. For the thermal contribution, we estimate $\rho\tau$ directly by
\begin{align*}
\|\rho\tau\|_{L^4}^4\leq\|\rho\tau\|_{L^2}\|\rho\tau\|_{L^6}^3
\leq C\bar\rho^{7/2}\|\sqrt\rho \tau\|_{L^2}\|\nabla\tau\|_{L^2}^3.
\end{align*}
This gives \eqref{z8} without introducing inverse powers of $\rho_\infty$. Together with the estimates for $F$ and $\omega$, this yields \eqref{z10} and closes the first-order time-weighted estimate \eqref{z11} with a constant depending only on the physical coefficients.

It remains to improve the density bound in \eqref{cp1} and \eqref{ccp1}. The first-order time-weighted estimates and the temperature equation yield the weighted bounds for $\nabla^2\tau$ in \eqref{f10} and \eqref{yijie}.
By interpolation and the time-weighted estimates, we obtain $L^1(0,\min\{t_*,T\};L^\infty)$ bounds for
both $F$ and $\tau$. For $t\geq t_*$, we derive $L^2(t_*,T;L^\infty)$ bounds for these quantities
(see \eqref{f14} and \eqref{f15}). For sufficiently small $\mathcal S_0$ or $\mathcal S_0^*$
(see \eqref{f17} and Subsection~\ref{submi}), we establish a uniform upper bound for the density by applying
Zlotnik's inequality (Lemma \ref{lemz}). This closes the bootstrap argument in each case. The Sobolev inequality and the low-order estimates now give a uniform bound for $\int_0^T\|\nabla\theta\|_{L^2}^2\,dt$. We can therefore apply Lemma \ref{baopo} to extend the unique local strong solution globally in time.

The preceding argument for the density uses only the low-order and first-order time-weighted estimates. To obtain pointwise bounds for the temperature, we further differentiate the temperature equation along particle trajectories and use the square of the time weight. In particular, the Gagliardo--Nirenberg inequality together with \eqref{z11} and second-order time-weighted estimate \eqref{s9} gives
\begin{align*}
\sup_{0\leq t\leq T}\big(\sigma_*^{3/4}(t)\|\theta(t)-\theta_\infty\|_{L^\infty}\big)
\leq C\theta_\infty(\mathcal S_0^*)^{1/2}.
\end{align*}
Thus the temperature remains close to $\theta_\infty$ for $t\geq\nu/P_*$ even when the initial temperature has large oscillations. To study the large-time behavior, we use the time integrability of the dissipation and the differential inequalities derived in Subsection \ref{secl}.

The remainder of the paper is organized as follows. Section \ref{sec2} collects some preliminary results.
In Sections \ref{sec3} and \ref{sec4}, we derive the low-order and time-weighted estimates, respectively. We complete the proof of Theorem \ref{th1} in Section \ref{sec5} and prove Theorem \ref{th2} in Section \ref{sec6}.
Detailed derivations of some scaling invariant quantities and equalities are provided in the Appendix.

\section{Preliminaries}\label{sec2}

In this section we give some lemmas that will be used in the following sections. We begin with
the local well-posedness of strong solutions for problem \eqref{1}--\eqref{3} in \cite[Theorem 1.1]{LZ2023} and a blow-up criterion in \cite[Theorem 1.4]{FeireislWenZhu2024}.

\begin{lemma}\label{baopo}
Assume that the initial data $(\rho_0\geq 0,u_0, \theta_0\geq 0)$ satisfies \eqref{sou}. Then there exists a small time $T>0$ such that the problem \eqref{1}--\eqref{3} admits a unique strong solution $(\rho, u, \theta)$ verifying \eqref{defs} on $\mathbb{R}^{3} \times(0, T]$. Furthermore, if $T^*$ is the maximal time of existence for local solutions, then either  $T^*=\infty$ or
\begin{align}\label{baopo1}
\limsup_{t\rightarrow T^*}\big(\|\rho\|_{L^\infty(0,t;L^\infty)}
+\|\theta-\theta_\infty\|_{L^j(0,t;L^k)}\big)=\infty
\end{align}
for every $k\in(3/2,\infty]$ and $j\in[1,\infty]$ satisfying
$2/j+3/k\leq2$.
\end{lemma}

The next lemma provides an $L^2$ bound from the positive far-field density.
\begin{lemma}\label{lem1}
Let $\rho\geq0$ with $(\rho-\rho_\infty)\in L^2$. If $v\in D^1$ and $ \sqrt\rho v\in L^2$, there is an absolute constant $C$ such that
\begin{align}\label{21}
\|v\|_{L^2}^2\leq \frac{2}{\rho_\infty}\| \sqrt\rho v\|_{L^2}^2
+C\rho_\infty^{-4/3}\|\rho-\rho_\infty\|_{L^2}^{4/3}\|\nabla v\|_{L^2}^2.
\end{align}
\end{lemma}
\begin{proof}
Set $\Omega_-\triangleq\{x\in\mathbb R^3:\rho(x)<\rho_\infty/2\}$. Since $|\rho-\rho_\infty|\geq\rho_\infty/2$ on $\Omega_-$, one sees
\begin{align}\label{22}
|\Omega_-|\leq\frac{4}{\rho_\infty^2}\int_{\Omega_-}(\rho-\rho_\infty)^2dx
\leq4\rho_\infty^{-2}\|\rho-\rho_\infty\|_{L^2}^2.
\end{align}
On the complement of $\Omega_-$, the lower bound $\rho\geq\rho_\infty/2$ implies
\begin{align}\label{23}
\int_{\mathbb R^3\setminus\Omega_-}|v|^2dx\leq\frac{2}{\rho_\infty}\| \sqrt\rho v\|_{L^2}^2.
\end{align}
On $\Omega_-$, it follows from H\"older's inequality, Sobolev's inequality, and \eqref{22} that
\begin{align*}
\int_{\Omega_-}|v|^2dx \leq|\Omega_-|^{2/3}\|v\|_{L^6}^2
\leq C|\Omega_-|^{2/3}\|\nabla v\|_{L^2}^2 \leq C\rho_\infty^{-4/3}\|\rho-\rho_\infty\|_{L^2}^{4/3}\|\nabla v\|_{L^2}^2,
\end{align*}
which together with \eqref{23} yields \eqref{21}.
\end{proof}

We next estimate the pressure perturbation, the effective viscous
flux, and the velocity gradient. Recall that
\begin{align*}
\Phi_\infty(\rho)=\rho\log\frac{\rho}{\rho_\infty}-\rho+\rho_\infty,\quad
\mathcal H(t)=\int\bigg[\frac12\rho|u|^2
+R\theta_\infty\Phi_\infty(\rho)+\frac{C_v}{2\theta_\infty}
\rho|\theta-\theta_\infty|^2\bigg]dx.
\end{align*}

\begin{lemma} \label{l1}
Under the assumption $0\leq \rho(x,t)\leq 2M_\rho\rho_\infty$, let $(\rho, u, \theta)$ be a smooth solution of the problem \eqref{1}--\eqref{3}. Then there exists a constant $C$ depending only on the physical coefficients and $M_\rho$ such that
	\begin{gather}
		\|p\|_{L^{2}}^2
		\leq
		C	P_\infty\mathcal H,\label{25}\\[1mm]
		\|F\|_{L^{2}}^2
		\leq C\left(
		\|\nabla u\|_{L^{2}}^2
		+P_\infty\mathcal H
		\right),\label{26}\\
		\|\nabla u\|_{L^{6}}\le C\big(
		\rho_\infty^{1/2}\|\sqrt\rho \dot u\|_{L^{2}}
		+\rho_\infty\|\nabla\tau\|_{L^{2}} +\theta_\infty\rho_\infty^{2/3}\|r\|_{L^{2}}^{1/3}\big).\label{27}
\end{gather}
\end{lemma}
\begin{proof}
Let
\begin{align*}
h(s)=
\begin{cases}
s\log s-s+1, &\quad s>0,\\
0,&\quad s=0.
\end{cases}
\end{align*}
A direct calculation gives
\begin{align*}
h(1)=h'(1)=0,\quad h''(s)=\frac1s,
\end{align*}
which yields
\begin{align*}
h''(s)\geq\frac1{2M_\rho}
\end{align*}
for $0<s\leq 2M_\rho$. By Taylor's formula, there exists a number $\xi$ between $s$ and $1$ such that
\begin{align*}
h(s)=\frac1{2\xi}(s-1)^2 \geq\frac1{4M_\rho}(s-1)^2.
\end{align*}
By continuity, the same inequality holds at $s=0$.
	
The elementary inequality $\log s\leq s-1$, $s>0$, implies
\begin{align}\label{de}
h(s)\leq  (s-1)^2,
\end{align}
which also holds at $s=0$. Consequently,
	\begin{align}\label{eq}
		\frac{(s-1)^2}{4M_\rho}
		\leq s\log s-s+1
		\leq(s-1)^2,
		\qquad 0\leq s\leq2M_\rho.
	\end{align}
	
	Taking
	$
		s\triangleq  \rho/\rho_\infty$,
	we obtain
	\begin{align*}
		\Phi_\infty(\rho)
		=\rho_\infty
		h\left(\frac{\rho}{\rho_\infty}\right),\quad
		s-1
		=\frac{\rho-\rho_\infty}{\rho_\infty}
		=\frac r{\rho_\infty}.
	\end{align*}
It follows from $0\leq \rho(x,t)\leq 2M_\rho\rho_\infty$ and \eqref{eq} that
\begin{align*}
\frac{r^2}{4M_\rho\rho_\infty}
\leq\Phi_\infty(\rho)\leq\frac{r^2}{\rho_\infty},
\end{align*}
which yields
\begin{align*}
\frac{R\theta_\infty}{4M_\rho\rho_\infty}\|r\|_{L^{2}}^2
\leq R\theta_\infty\int\Phi_\infty(\rho)\,dx \leq
\frac{R\theta_\infty}{\rho_\infty}\|_{L^{2}}^2.
\end{align*}
This along with the definition of $\mathcal H$ gives
\begin{align}\label{eq1}
		\|r\|_{L^{2}}^2
		\leq
		C\frac{\rho_\infty}
		{\theta_\infty}\mathcal H.
	\end{align}

Noting that the pressure perturbation can be decomposed as
\begin{align}\label{depo}
p=R\rho\theta-R\rho_\infty\theta_\infty =R\theta_\infty(\rho-\rho_\infty)
+R\rho(\theta-\theta_\infty) =R\theta_\infty r+R\rho\tau.
\end{align}
It follows from \eqref{eq1} and \eqref{depo}  that
	\begin{align*}
		\|p\|_{L^{2}}^2
		\leq
		2R^2\theta_\infty^2\|r\|_{L^{2}}^2 +
		4R^2M_\rho\rho_\infty
		\|\sqrt\rho\tau\|_{L^{2}}^2\leq CP_\infty\mathcal H,
	\end{align*}
proving \eqref{25}. By the definition of the effective viscous flux $F$ and \eqref{25}, we obtain \eqref{26}.
	
Applying divergence and curl operators to the momentum equation, respectively, one sees
\begin{align}\label{eqe}
\Delta F=\operatorname{div}(\rho\dot u),\quad\mu\Delta\omega=\operatorname{curl}(\rho\dot u).
\end{align}
Hence, the standard $L^q$-estimate to \eqref{eqe} yields that, for $2\leq q\leq 6$,
\begin{align}\label{eqh}
\|\nabla F\|_{L^{q}}+\|\nabla\omega\|_{L^{q}} \le C_q\|\rho\dot u\|_{L^{q}},\quad
\|\nabla u\|_{L^{q}} \le C_q(\|F\|_{L^{q}}+\|\omega\|_{L^{q}}+\|p\|_{L^{q}}),
\end{align}
which together with Sobolev's inequality implies
\begin{align}\label{eqF6}
		\|F\|_{L^{6}}+\|\omega\|_{L^{6}}
		\le C \rho_\infty^{1/2}
		\|\sqrt\rho \dot u\|_{L^{2}}.
	\end{align}

By \eqref{depo}, H\"older's inequality, and interpolation inequality, one gets 	
\begin{gather}
\|p\|_{L^{2}}\le C\theta_\infty\|r\|_{L^{2}}
+C\rho_\infty^{1/2}\|\sqrt\rho \tau\|_{L^{2}},\label{eq2}\\
\|p\|_{L^{6}}\le C  \theta_\infty \rho_\infty^{2/3}\|r\|_{L^{2}}^{1/3}
+C \rho_\infty\|\nabla\tau\|_{L^{2}},\label{eq6}\\
\|p\|_{L^{3}}\le C  \theta_\infty \rho_\infty^{1/3}
\|r\|_{L^{2}}^{2/3}+C  \rho_\infty^{3/4}
\|\sqrt\rho \tau\|_{L^{2}}^{1/2}\|\nabla\tau\|_{L^{2}}^{1/2}.\label{28}
\end{gather}
The estimates \eqref{eqh}, \eqref{eqF6}, and \eqref{eq6} give \eqref{27}.
\end{proof}

Finally, the following Zlotnik's inequality (see \cite[Lemma 1.3]{Z2000}) plays a crucial role in achieving the uniform upper bound of density.

\begin{lemma}[Zlotnik's inequality]\label{lemz}
	Let $y, \beta\in W^{1,1}(0,T)$.
	Assume that $g\colon\mathbb R\to\mathbb R$ is continuous,
	$g(\zeta)\to-\infty$ as $\zeta\to+\infty$, and
	\begin{align*}
		y'(t)=g(y(t))+\beta'(t)
		\qquad\text{on }t\in(0,T).
	\end{align*}
	Suppose further that there exist constants $N_0,N_1\geq0$ such that
	\begin{align*}
		\beta(t_2)-\beta(t_1)\leq N_0+N_1(t_2-t_1)
		\qquad\text{for all }0\leq t_1<t_2\leq T.
	\end{align*}
	Choose $\bar\zeta\in\mathbb R$ such that
	$g(\zeta)\leq-N_1$ for every $\zeta\geq\bar\zeta$. Then
	\begin{align*}
		y(t)\leq\max\{y(0),\bar\zeta\}+N_0
		\qquad\text{for all }t\in[0,T].
	\end{align*}
\end{lemma}

\section{Low-order estimates}\label{sec3}

Let $(\rho,u,\theta)$ be a strong solution of \eqref{1}--\eqref{3}
on $\mathbb R^3\times[0,T]$ for some $T>0$.\footnote{Lemma \ref{baopo}
	guarantees the existence of such a solution for sufficiently small $T>0$.}
Throughout the proof of Theorem \ref{th1}, unless otherwise specified,
the positive constants $c$ and $C$ depend only on
$R$, $C_v$, $\mu$, $\lambda$, $\kappa$, and $M_\rho$ and are
independent of $T$.

\begin{proposition}[Bootstrap argument]\label{boot}
	There exist constants $0<\varepsilon_0\leq\varepsilon_1$,
	depending only on $R$, $C_v$, $\mu$, $\lambda$, $\kappa$, and
	$M_\rho$, with the following property.
	Suppose that $\mathcal S_0\leq\varepsilon_0<1$ and
	\begin{align}\label{cp1}
		0\leq\rho(x,t)\leq2\bar\rho,\qquad
		\sup_{0\leq t\leq T}
		\frac{\rho_\infty}{\sqrt{\theta_\infty}}
		\left(\|\nabla u\|_{L^2}^2+P_\infty\mathcal H\right)
		\leq\varepsilon_1
	\end{align}
	for all $(x,t)\in\mathbb R^3\times[0,T]$. Then
	\begin{align}\label{cp}
		0\leq\rho(x,t)\leq\frac32\bar\rho,\qquad
		\sup_{0\leq t\leq T}
		\frac{\rho_\infty}{\sqrt{\theta_\infty}}
		\left(\|\nabla u\|_{L^2}^2+P_\infty\mathcal H\right)
		\leq\frac{\varepsilon_1}{2}.
	\end{align}
\end{proposition}

We give the proof of Proposition \ref{boot} in Subsection \ref{pr}.

\begin{lemma}\label{3lem1}
	Under  the assumptions \eqref{cp1}, it holds that
	\begin{align}
		\sup_{0\leq t\leq T}
		\left(
		\|\nabla u\|_{L^{2}}^2
		+P_\infty\mathcal H
		\right)
		+
		\int_0^T
		\bigg(
		\|\sqrt\rho \dot u\|_{L^{2}}^2
		+P_\infty \|\nabla u\|_{L^{2}}^2
		+\frac{P_\infty }{\theta_\infty}
		\|\nabla\tau\|_{L^{2}}^2
	\bigg) dt
		\leq
		C\frac{\sqrt{\theta_\infty}}
		{\rho_\infty}\mathcal S_0.
		\label{300}
	\end{align}
\end{lemma}
\begin{proof}
\textbf{Step 1. Relative density energy identity.}
	For $\rho>0$, direct differentiation gives
	\begin{align*}
	\Phi_\infty'(\rho)=\log\frac{\rho}{\rho_\infty},\qquad
	\rho\Phi_\infty'(\rho)-\Phi_\infty(\rho)=r.
	\end{align*}
	The continuity equation \eqref{1}$_{1}$ then yields
	\begin{align*}
		\partial_t\Phi_\infty(\rho)
		+\operatorname{div}\left(u\Phi_\infty(\rho)\right)
		=-\left(\rho\Phi_\infty'(\rho)-\Phi_\infty(\rho)\right)
		\operatorname{div}u=-r\operatorname{div}u.
	\end{align*}
	Integrating over $\mathbb R^3$, we obtain
	\begin{align}\label{31}
		\frac{d}{dt}\int\Phi_\infty(\rho)\,dx
		=-\int r\operatorname{div}u\,dx.
	\end{align}
	
	To justify \eqref{31} in the presence of vacuum, let $\delta>0$ and set
	\begin{align*}
	\Phi_{\infty,\delta}(\rho)
	\triangleq(\rho+\delta)\log\frac{\rho+\delta}{\rho_\infty+\delta}
	-\rho+\rho_\infty.
	\end{align*}
	Applying the continuity equation to $\Phi_{\infty,\delta}(\rho)$ gives
	\begin{align}\label{32}
		\partial_t\Phi_{\infty,\delta}(\rho)
		+\operatorname{div}\left(u\Phi_{\infty,\delta}(\rho)\right)
		=-\left(r-\delta\log\frac{\rho+\delta}{\rho_\infty+\delta}\right)
		\operatorname{div}u.
	\end{align}
	Taking $s=(\rho+\delta)/(\rho_\infty+\delta)$ in \eqref{de}, we find
	\begin{align}\label{33}
		0\leq\Phi_{\infty,\delta}(\rho)
		=(\rho_\infty+\delta)(s\log s-s+1)
		\leq\frac{(\rho-\rho_\infty)^2}{\rho_\infty+\delta}
		\leq\frac{r^2}{\rho_\infty}.
	\end{align}
	For the logarithmic term in \eqref{32}, we have
	\begin{align}\label{34}
		\left|\delta\log\frac{\rho+\delta}{\rho_\infty+\delta}\right|
		=\left|\int_{\rho_\infty}^{\rho}\frac{\delta}{s+\delta}\,ds\right|
		\leq |r|.
	\end{align}
	We integrate \eqref{32} over $\mathbb R^3$ and let $\delta\rightarrow 0$.
	By \eqref{33}, \eqref{34}, and the dominated convergence theorem,
	we obtain \eqref{31}.

\textbf{Step 2. Energy identity for $\mathcal H(t)$.}
	Taking the $L^2$ inner product of the momentum equation \eqref{1}$_{2}$
	with $u$ yields
	\begin{align}\label{ji}
		\frac12\frac{d}{dt}\int\rho|u|^2\,dx
		+\mu\|\nabla u\|_{L^2}^2
		+(\mu+\lambda)\|\operatorname{div}u\|_{L^2}^2
		=\int p\operatorname{div}u\,dx.
	\end{align}
	Substituting \eqref{depo} into \eqref{ji}, we obtain
	\begin{align}\label{35}
			\frac12\frac{d}{dt}\int\rho|u|^2\,dx
			+\mu\|\nabla u\|_{L^2}^2
			+(\mu+\lambda)\|\operatorname{div}u\|_{L^2}^2 =R\theta_\infty\int r\operatorname{div}u\,dx
			+R\int\rho\tau\operatorname{div}u\,dx.
	\end{align}
	
	Since $\tau=\theta-\theta_\infty$, the temperature equation in
	\eqref{1} takes the form
	\begin{align}\label{36}
		C_v\rho\dot\tau+P\operatorname{div}u
		=\kappa\Delta\tau+Q(\nabla u),
	\end{align}
	where $Q(\nabla u)=2\mu|D(u)|^2+\lambda(\operatorname{div}u)^2$.
	Multiplying \eqref{36} by $\tau/\theta_\infty$ and integrating over
	$\mathbb R^3$, we find
	\begin{align}
		\frac{C_v}{2\theta_\infty}\frac{d}{dt}\int\rho\tau^2\,dx
		+\frac{\kappa}{\theta_\infty}\|\nabla\tau\|_{L^2}^2
		& =-\frac{1}{\theta_\infty}\int P\tau\operatorname{div}u\,dx
		+\frac{1}{\theta_\infty}\int Q(\nabla u)\tau\,dx\notag\\
		& =-R\int\rho\tau\operatorname{div}u\,dx
		-\frac{R}{\theta_\infty}\int\rho\tau^2\operatorname{div}u\,dx
		+\frac{1}{\theta_\infty}\int Q(\nabla u)\tau\,dx,\label{37}
	\end{align}
	where we used $P=R\rho(\theta_\infty+\tau)$ and the identity
	\begin{align*}
	\frac{1}{\theta_\infty}\int P\tau\operatorname{div}u\,dx
	=R\int\rho\tau\operatorname{div}u\,dx
	+\frac{R}{\theta_\infty}\int\rho\tau^2\operatorname{div}u\,dx.
	\end{align*}
	Multiplying \eqref{31} by $R\theta_\infty$ and adding the result
	to the sum of \eqref{35} and \eqref{37} gives
	\begin{align}\label{38}
			\frac{d}{dt}\mathcal H
			+\mu\|\nabla u\|_{L^2}^2
			+(\mu+\lambda)\|\operatorname{div}u\|_{L^2}^2
			+\frac{\kappa}{\theta_\infty}\|\nabla\tau\|_{L^2}^2 =-\frac{R}{\theta_\infty}\int\rho\tau^2\operatorname{div}u\,dx
			+\frac{1}{\theta_\infty}\int Q(\nabla u)\tau\,dx.
	\end{align}
	
\textbf{Step 3. Energy identity for $\mathcal B(t)$.}
	Set $\gamma\triangleq1+R/C_v$ and define
	\begin{align}\label{bbb}
	\mathcal B(t)\triangleq
	\frac{\mu}{2}\|\omega\|_{L^2}^2
	+\frac{1}{2\nu}\|F\|_{L^2}^2
	+\frac{\gamma P_\infty}{2\nu}\int\rho|u|^2\,dx.
	\end{align}
	Testing the momentum equation with $u_t=\dot u-u\cdot\nabla u$ yields
	\begin{align}\label{39}
			\frac{d}{dt}\left(
			\frac{\mu}{2}\|\omega\|_{L^2}^2
			+\frac{\nu}{2}\|\operatorname{div}u\|_{L^2}^2
			-\int p\operatorname{div}u\,dx\right)
			+\|\sqrt\rho \dot u\|_{L^2}^2=\int\rho(u\cdot\nabla u)\cdot\dot u\,dx
			-\int p_t\operatorname{div}u\,dx.
	\end{align}
	Since $F=\nu\operatorname{div}u-p$, we have
	\begin{align*}
		\frac{\mu}{2}\|\omega\|_{L^2}^2
		+\frac{\nu}{2}\|\operatorname{div}u\|_{L^2}^2
		-\int p\operatorname{div}u\,dx=\frac{\mu}{2}\|\omega\|_{L^2}^2
		+\frac{1}{2\nu}\|F\|_{L^2}^2
		-\frac{1}{2\nu}\|p\|_{L^2}^2.
	\end{align*}
Adding the identity
$\frac{1}{2\nu}\frac{d}{dt}\|p\|_{L^2}^2=\frac{1}{\nu}\int p p_tdx$ to \eqref{39}, we obtain
	\begin{align}
		\frac{d}{dt}\left(
		\frac{\mu}{2}\|\omega\|_{L^2}^2
		+\frac{1}{2\nu}\|F\|_{L^2}^2\right)
		+\|\sqrt\rho \dot u\|_{L^2}^2
		&=\int\rho(u\cdot\nabla u)\cdot\dot u\,dx
		-\int p_t\operatorname{div}u\,dx
		+\frac{1}{\nu}\int p p_t\,dx\notag\\
		&=\int\rho(u\cdot\nabla u)\cdot\dot u\,dx
		-\frac{1}{\nu}\int Fp_t\,dx.\label{40}
	\end{align}
	
The continuity equation implies
$\dot P=R\theta\dot\rho+R\rho\dot\tau=-P\operatorname{div}u+R\rho\dot\tau$.
Combining this with \eqref{36} gives
	\begin{align*}
		\dot P
		&=-P\operatorname{div}u
		+\frac{R}{C_v}\left(\kappa\Delta\tau+Q(\nabla u)
		-P\operatorname{div}u\right)\\
		&=-\left(1+\frac{R}{C_v}\right)P\operatorname{div}u
		+\frac{R}{C_v}\left(\kappa\Delta\tau+Q(\nabla u)\right)\\
		&=-\gamma P\operatorname{div}u
		+\frac{R}{C_v}\left(\kappa\Delta\tau+Q(\nabla u)\right).
	\end{align*}
	Thus the pressure perturbation satisfies
	\begin{align*}
	p_t+u\cdot\nabla p+\gamma(p+P_\infty)\operatorname{div}u
	=\frac{R}{C_v}\left(\kappa\Delta\tau+Q(\nabla u)\right).
	\end{align*}
	Substituting this expression for $p_t$ into \eqref{40} and
	integrating by parts, we arrive at
	\begin{align}
		&\frac{d}{dt}\left(
		\frac{\mu}{2}\|\omega\|_{L^2}^2
		+\frac{1}{2\nu}\|F\|_{L^2}^2\right)
		+\|\sqrt\rho \dot u\|_{L^2}^2\notag\\
		&=\int\rho(u\cdot\nabla u)\cdot\dot u\,dx
		+\frac{1}{\nu}\int F(u\cdot\nabla p)\,dx
		+\frac{\gamma}{\nu}\int pF\operatorname{div}u\,dx\notag\\
		&\quad+\frac{\gamma P_\infty}{\nu}\int F\operatorname{div}u\,dx
		-\frac{R\kappa}{C_v\nu}\int F\Delta\tau\,dx
		-\frac{R}{C_v\nu}\int FQ(\nabla u)\,dx\notag\\
		&=\int\rho(u\cdot\nabla u)\cdot\dot u\,dx
		-\frac{1}{\nu}\int p\,u\cdot\nabla F\,dx
		+\frac{\gamma-1}{\nu}\int pF\operatorname{div}u\,dx\notag\\
		&\quad+\frac{\gamma P_\infty}{\nu}\int F\operatorname{div}u\,dx
		+\frac{R\kappa}{C_v\nu}\int\nabla F\cdot\nabla\tau\,dx
		-\frac{R}{C_v\nu}\int FQ(\nabla u)dx.\label{41}
	\end{align}
	
	By the definition of $F$,
	\begin{align*}
		\int F\operatorname{div}u\,dx
		=\int(\nu\operatorname{div}u-p)\operatorname{div}u\,dx=\nu\|\operatorname{div}u\|_{L^2}^2
		-\int p\operatorname{div}u\,dx.
	\end{align*}
	Combining this with \eqref{ji} multiplied by
	$\gamma P_\infty/\nu$ yields
	\begin{align}\label{42}
		\frac{\gamma P_\infty}{\nu}\int F\operatorname{div}u\,dx
		=-\frac{d}{dt}\left(
		\frac{\gamma P_\infty}{2\nu}\int\rho|u|^2\,dx\right)
		-\frac{\gamma\mu P_\infty}{\nu}\|\omega\|_{L^2}^2.
	\end{align}
	Inserting \eqref{42} into \eqref{41}, we conclude that
	\begin{align}
		\frac{d}{dt}\mathcal B
		+\|\sqrt\rho \dot u\|_{L^2}^2
		+\frac{\gamma\mu P_\infty}{\nu}\|\omega\|_{L^2}^2
		&=\int\rho(u\cdot\nabla u)\cdot\dot u\,dx
		-\frac{1}{\nu}\int p\,u\cdot\nabla F\,dx
		+\frac{\gamma-1}{\nu}\int pF\operatorname{div}u\,dx\notag\\
		&\quad+\frac{R\kappa}{C_v\nu}\int\nabla F\cdot\nabla\tau\,dx
		-\frac{R}{C_v\nu}\int FQ(\nabla u)\,dx.\label{43}
	\end{align}
	
\textbf{Step 4. Closure of the low-order estimates.}
	Let $L\geq1$ be a constant to be fixed below. Multiplying
	\eqref{38} by $LP_\infty$ and adding the result to \eqref{43}, we find
	\begin{align}\label{46}
		&\frac{  d}{  d t}
		\left(\mathcal B+LP_\infty\mathcal H\right)
		+\|\sqrt\rho \dot u\|_{L^{2}}^2
		+\frac{\gamma\mu P_\infty}{\nu}
		\|\omega\|_{L^{2}}^2
		+
		LP_\infty\Big(
		\mu\|\nabla u\|_{L^{2}}^2
		+(\mu+\lambda)\|\operatorname{div} u\|_{L^{2}}^2
		+\frac{\kappa}{\theta_\infty}
		\|\nabla\tau\|_{L^{2}}^2
		\Big)
		\notag\\
		&=
		\int
		\rho(u\cdot\nabla u)\cdot\dot u\,dx
		-\frac1\nu\int
		p\,u\cdot\nabla F\,dx
		+
		\frac{\gamma-1}{\nu}
		\int pF\operatorname{div} u\,dx
		+\frac{R\kappa}{C_v\nu}
		\int
		\nabla F\cdot\nabla\tau\,dx
		\notag\\
		&\quad-
		\frac{R}{C_v\nu}
		\int FQ(\nabla u)\,dx
		-\frac{LP_\infty R}{\theta_\infty}
		\int
		\rho\tau^2\operatorname{div} u\,dx+
		\frac{LP_\infty}{\theta_\infty}
		\int Q(\nabla u)\tau\,dx \triangleq \sum_{i=1}^{7} K_{i}.
	\end{align}
	
	It follows from \eqref{eq1} and \eqref{cp1} that
	\begin{align}\label{45}
		\left\{
		\begin{aligned}
			&\|\nabla u\|_{L^{2}}^2
			\leq
			\frac{\varepsilon_1
				\sqrt{\theta_\infty}}{\rho_\infty},\quad
			\|r\|_{L^{2}}^2
			\leq
			\frac{C\varepsilon_1}
			{\rho_\infty\theta_\infty^{3/2}},\quad
			\|\sqrt\rho \tau\|_{L^{2}}^2
			\leq
			\frac{C\varepsilon_1
				\sqrt{\theta_\infty}}{\rho_\infty^2},\quad \rho_\infty^3\|\nabla u\|_{L^{2}}^6
			\leq
			C\varepsilon_1^2P_\infty
			\|\nabla u\|_{L^{2}}^2,\\
			&\frac{\rho_\infty^4\theta_\infty}{P_\infty}
			\|\nabla u\|_{L^{2}}^6
			\leq
			C\varepsilon_1^2P_\infty
			\|\nabla u\|_{L^{2}}^2,
			\quad
			\theta_\infty\rho_\infty^{5/3}
			\|\nabla u\|_{L^{2}}^3\|r\|_{L^{2}}^{1/3}
			\leq
			C\varepsilon_1^{2/3}P_\infty
			\|\nabla u\|_{L^{2}}^2,\\
			&\theta_\infty^2\rho_\infty^{5/3}
			\|\nabla u\|_{L^{2}}^2\|r\|_{L^{2}}^{4/3}
			\leq
			C\varepsilon_1^{2/3}P_\infty
			\|\nabla u\|_{L^{2}}^2,
			\quad
			\frac{\rho_\infty^5\theta_\infty}{P_\infty}
			\|\nabla u\|_{L^{2}}^4
			\|\sqrt\rho \tau\|_{L^{2}}^2
			\leq
			C\varepsilon_1^2P_\infty
			\|\nabla u\|_{L^{2}}^2.
		\end{aligned}
		\right.
	\end{align}
	
	We now estimate the terms on the right-hand side of \eqref{46}.
	By H\"older's inequality, the Sobolev inequality,
	\begin{align*}
		&\left|
		K_{1}
		\right|\leq
		C\|\sqrt\rho \dot u\|_{L^{2}}
		\|\sqrt\rho u\|_{L^{6}}
		\|\nabla u\|_{L^{3}}
		\leq
		C \rho_{\infty}^{1/2}
		\|\sqrt\rho \dot u\|_{L^{2}}
		\|\nabla u\|_{L^{2}}^{3/2}
		\|\nabla u\|_{L^{6}}^{1/2},\\[1mm]
		&\left|
		K_{2}+	K_{3}
		\right|
		\leq
		C\|p\|_{L^{3}}\|\nabla u\|_{L^{2}}\|\nabla F\|_{L^{2}}
		\leq
		C \rho_{\infty}^{1/2}
		\|\nabla u\|_{L^{2}}
		\|\sqrt\rho \dot u\|_{L^{2}}
		\|p\|_{L^{3}},\\[1mm]
		&\left|
		K_{4}
		\right|
		\leq C \rho_{\infty}^{1/2}
		\|\sqrt\rho \dot u\|_{L^{2}}
		\|\nabla\tau\|_{L^{2}},\\[1mm]
		&\left|	K_{5}  \right|
		\leq C\|F\|_{L^{6}}
		\|\nabla u\|_{L^{12/5}}^2
		\leq C \rho_{\infty}^{1/2}
		\|\sqrt\rho \dot u\|_{L^{2}}
		\|\nabla u\|_{L^{2}}^{3/2}
		\|\nabla u\|_{L^{6}}^{1/2}.
	\end{align*}
	
	Let $\delta_1,\delta_2,\eta>0$. Using \eqref{27}, Young's inequality,
	and \eqref{45}, we obtain
	\begin{align}\label{47}
		&\left|
		K_{1}+K_{5}\right|\notag\\
		& \leq
		C\rho_\infty^{3/4}
		\|\sqrt\rho \dot u\|_{L^{2}}^{3/2}
		\|\nabla u\|_{L^{2}}^{3/2}
		+
		C\rho_\infty
		\|\sqrt\rho \dot u\|_{L^{2}}
		\|\nabla u\|_{L^{2}}^{3/2}
		\|\nabla\tau\|_{L^{2}}^{1/2}
		+
		C\theta_\infty^{1/2}
		\rho_\infty^{5/6}
		\|\sqrt\rho \dot u\|_{L^{2}}
		\|\nabla u\|_{L^{2}}^{3/2}
		\|r\|_{L^{2}}^{1/6}\notag\\[1mm]
		&\leq\delta_{1}\|\sqrt\rho \dot u\|_{L^{2}}^2
		+C_{\delta_{1}}\rho_\infty^3
		\|\nabla u\|_{L^{2}}^6+\eta\frac{P_\infty\kappa}{\theta_\infty}
		\|\nabla\tau\|_{L^{2}}^2
		+
		C_{\delta_1,\eta}
		\frac{\rho_\infty^4\theta_\infty}{P_\infty}
		\|\nabla u\|_{L^{2}}^6+ C_{\delta_{1}}\theta_\infty\rho_\infty^{5/3}
		\|\nabla u\|_{L^{2}}^3\|r\|_{L^{2}}^{1/3}\notag\\
		&\leq
		\delta_{1}\|\sqrt\rho \dot u\|_{L^{2}}^2
		+\eta\frac{P_\infty\kappa}{\theta_\infty}
		\|\nabla\tau\|_{L^{2}}^2
+C_{\delta_1,\eta}\big(\varepsilon_1^{2/3}+\varepsilon_1^2\big)P_\infty\|\nabla u\|_{L^{2}}^2.
\end{align}
Next, \eqref{28} and \eqref{45} imply
\begin{align*}
		\rho_\infty\|\nabla u\|_{L^{2}}^2\|p\|_{L^{3}}^2
		&\leq
		C\theta_\infty^2\rho_\infty^{5/3}
		\|\nabla u\|_{L^{2}}^2\|r\|_{L^{2}}^{4/3}
		+
		C\rho_\infty^{5/2}
		\|\nabla u\|_{L^{2}}^2
		\|\sqrt\rho \tau\|_{L^{2}}
		\|\nabla\tau\|_{L^{2}}
		\\[1mm]&\leq
\eta\frac{P_\infty\kappa}{\theta_\infty}
\|\nabla\tau\|_{L^{2}}^2+C_\eta\left(\theta_\infty^2\rho_\infty^{5/3}
\|\nabla u\|_{L^{2}}^2\|r\|_{L^{2}}^{4/3}+\frac{\rho_\infty^5\theta_\infty}{P_\infty}
\|\nabla u\|_{L^{2}}^4\|\sqrt\rho \tau\|_{L^{2}}^2\right)\\
&\leq
\eta\frac{P_\infty\kappa}{\theta_\infty}\|\nabla\tau\|_{L^{2}}^2
+C_\eta\big(\varepsilon_1^{2/3}+\varepsilon_1^2\big)P_\infty\|\nabla u\|_{L^{2}}^2.
\end{align*}
Applying Young's inequality, we deduce
\begin{align}
\left|K_{2}+K_{3}\right|
\leq\delta_{1}\|\sqrt\rho \dot u\|_{L^{2}}^2+\eta\frac{P_\infty\kappa}{\theta_\infty}
\|\nabla\tau\|_{L^{2}}^2+C_{\delta_1,\eta}
\big(\varepsilon_1^{2/3}+\varepsilon_1^2\big)P_\infty\|\nabla u\|_{L^{2}}^2.
\label{48}
\end{align}
	Similarly,
	\begin{align}\label{49}
		|K_4|\leq\delta_1\|\sqrt\rho \dot u\|_{L^2}^2
		+C_{\delta_1}\frac{P_\infty\kappa}{\theta_\infty}
		\|\nabla\tau\|_{L^2}^2.
	\end{align}
	
	For $K_6$, interpolation and the Sobolev inequalities give
	\begin{align*}
	\|\sqrt\rho \tau\|_{L^4}^2
	\leq\|\sqrt\rho \tau\|_{L^2}^{1/2}
	\|\sqrt\rho \tau\|_{L^6}^{3/2}
	\leq C\rho_\infty^{3/4}\|\sqrt\rho \tau\|_{L^2}^{1/2}
	\|\nabla\tau\|_{L^2}^{3/2}.
	\end{align*}
	Hence, by \eqref{45},
	\begin{align}
		\left|
		K_{6}
		\right|
		&\leq
		C\frac{LP_\infty}{\theta_\infty}
		\rho_\infty^{3/4}
		\|\nabla u\|_{L^{2}}
		\|\sqrt\rho \tau\|_{L^{2}}^{1/2}
		\|\nabla\tau\|_{L^{2}}^{3/2}
		\notag\\
		&\leq
		\eta\frac{LP_\infty\kappa}{\theta_\infty}
		\|\nabla\tau\|_{L^{2}}^2
		+
		C_{\eta,L}
		\frac{\rho_\infty^5\theta_\infty}{P_\infty}
		\|\nabla u\|_{L^{2}}^4
		\|\sqrt\rho \tau\|_{L^{2}}^2\notag\\
		&\leq
		\eta\frac{LP_\infty\kappa}{\theta_\infty}
		\|\nabla\tau\|_{L^{2}}^2
		+C_{\eta,L}\varepsilon_1^2
		P_\infty\|\nabla u\|_{L^{2}}^2.
		\label{50}
	\end{align}	
	Finally, \eqref{27} and \eqref{45} yield
	\begin{align}
		&\left|
		K_{7}
		\right|\notag\\
		&\leq C\frac{LP_\infty}{\theta_\infty}\left( \|\tau\|_{L^{6}}
		\|\nabla u\|_{L^{12/5}}^2\right) \notag\\
		&\leq C\frac{LP_\infty}{\theta_\infty}\big( \|\nabla\tau\|_{L^{2}}
		\|\nabla u\|_{L^{2}}^{3/2}
		\|\nabla u\|_{L^{6}}^{1/2}\big)\notag\\
		&\leq
		C\frac{LP_\infty}{\theta_\infty}\big(
		\rho_\infty^{1/4}
		\|\nabla\tau\|_{L^{2}}
		\|\sqrt\rho \dot u\|_{L^{2}}^{1/2}
		\|\nabla u\|_{L^{2}}^{3/2}+
		\rho_\infty^{1/2}
		\|\nabla\tau\|_{L^{2}}^{3/2}
		\|\nabla u\|_{L^{2}}^{3/2}
		+
		\theta_\infty^{1/2}
		\rho_\infty^{1/3}
		\|\nabla\tau\|_{L^{2}}
		\|\nabla u\|_{L^{2}}^{3/2}
		\|r\|_{L^{2}}^{1/6}\big) \notag\\
		&\leq
		C \delta_{2}\|\sqrt\rho \dot u\|_{L^{2}}^2
		+\eta\frac{LP_\infty\kappa}{\theta_\infty}
		\|\nabla\tau\|_{L^{2}}^2
		+
		C_{\delta_2,\eta,L}
		\left(
		\frac{P_\infty^2\rho_\infty}{\theta_\infty^2}
		\|\nabla u\|_{L^{2}}^6
		+\frac{P_\infty\rho_\infty^2}{\theta_\infty}
		\|\nabla u\|_{L^{2}}^6
		+P_\infty\rho_\infty^{2/3}
		\|\nabla u\|_{L^{2}}^3
		\|r\|_{L^{2}}^{1/3}
		\right) \notag\\
		&\leq
		C\delta_{2}\|\sqrt\rho \dot u\|_{L^{2}}^2
		+\eta\frac{LP_\infty\kappa}{\theta_\infty}
		\|\nabla\tau\|_{L^{2}}^2
		+
		C_{\delta_2,\eta,L}
	\big( \varepsilon_1^{2/3}+\varepsilon_1^2\big)
		P_\infty\|\nabla u\|_{L^{2}}^2,
		\label{51}
	\end{align}
	where we have used the following three estimates
	\begin{align*}
		C\frac{LP_\infty}{\theta_\infty}
		\rho_\infty^{1/4}
		\|\nabla\tau\|_{L^{2}}
		\|\sqrt\rho \dot u\|_{L^{2}}^{1/2}
		\|\nabla u\|_{L^{2}}^{3/2}
		&=
		C\left(\|\sqrt\rho \dot u\|_{L^{2}}^2
		\right)^{1/4}
		\left(
		\frac{LP_\infty\kappa}{\theta_\infty}
		\|\nabla\tau\|_{L^{2}}^2
		\right)^{1/2}
		\left(
		\frac{L^2P_\infty^2\rho_\infty}
		{\kappa^2\theta_\infty^2}
		\|\nabla u\|_{L^{2}}^6
		\right)^{1/4}\notag\\
		&\leq
		\delta_{2}\|\sqrt\rho \dot u\|_{L^{2}}^2
		+\eta\frac{LP_\infty\kappa}{\theta_\infty}
		\|\nabla\tau\|_{L^{2}}^2
		+
		C_{\delta_2,\eta,L}
		\frac{ P_\infty^2\rho_\infty}
		{ \theta_\infty^2}
		\|\nabla u\|_{L^{2}}^6,\\[2mm]
		C\frac{LP_\infty}{\theta_\infty}
		\rho_\infty^{1/2}
		\|\nabla\tau\|_{L^{2}}^{3/2}
		\|\nabla u\|_{L^{2}}^{3/2}&=
		C\left(
		\frac{LP_\infty\kappa}{\theta_\infty}
		\|\nabla\tau\|_{L^{2}}^2
		\right)^{3/4}
		\left(
		\frac{LP_\infty\rho_\infty^2}
		{ \kappa^{3} \theta_\infty}
		\|\nabla u\|_{L^{2}}^6
		\right)^{1/4}\notag\\
		&\leq
		\eta\frac{LP_\infty\kappa}{\theta_\infty}
		\|\nabla\tau\|_{L^{2}}^2
		+C_{\eta,L}
		\frac{ P_\infty\rho_\infty^2}
		{ \theta_\infty}
		\|\nabla u\|_{L^{2}}^6,\\[2mm]
		C\frac{LP_\infty}{\sqrt{\theta_\infty}}
		\rho_\infty^{1/3}
		\|\nabla\tau\|_{L^{2}}
		\|\nabla u\|_{L^{2}}^{3/2}
		\|r\|_{L^{2}}^{1/6}
		&=
		C\left(
		\frac{LP_\infty\kappa}{\theta_\infty}
		\|\nabla\tau\|_{L^{2}}^2
		\right)^{1/2}
		\left(
		\frac{LP_\infty\rho_\infty^{2/3} }{\kappa}
		\|\nabla u\|_{L^{2}}^3
		\|r\|_{L^{2}}^{1/3}
		\right)^{1/2}\notag\\
		&\leq
		\eta\frac{LP_\infty\kappa}{\theta_\infty}
		\|\nabla\tau\|_{L^{2}}^2
		+C_{\eta,L}
		P_\infty\rho_\infty^{2/3}
		\|\nabla u\|_{L^{2}}^3
		\|r\|_{L^{2}}^{1/3}.
	\end{align*}
	
Choose $\delta_1>0$ in \eqref{47}--\eqref{49} so that $3\delta_1\leq1/8$. Then take $L\geq1$ sufficiently large such that
\begin{align*}
C_{\delta_1}\frac{P_\infty\kappa}{\theta_\infty}
\|\nabla\tau\|_{L^2}^2\leq\frac{LP_\infty\kappa}{8\theta_\infty}\|\nabla\tau\|_{L^2}^2.
\end{align*}
With $L$ fixed, choose $\delta_2$ and $\eta$ sufficiently small. Substituting \eqref{47}--\eqref{51} into \eqref{46}, we obtain
\begin{align*}
\frac{d}{dt}\left(\mathcal B+LP_\infty\mathcal H\right)
+\frac12\|\sqrt\rho \dot u\|_{L^2}^2+\frac{L\mu P_\infty}{2}\|\nabla u\|_{L^2}^2
+\frac{LP_\infty\kappa}{2\theta_\infty}\|\nabla\tau\|_{L^2}^2\leq C\big( \varepsilon_1^{2/3}+\varepsilon_1^2\big)P_\infty\|\nabla u\|_{L^2}^2,
\end{align*}
which leads to
\begin{align}\label{52}
\frac{d}{dt}\left(\mathcal B+LP_\infty\mathcal H\right)
+\frac12\|\sqrt\rho \dot u\|_{L^2}^2+\frac{L\mu P_\infty}{4}\|\nabla u\|_{L^2}^2
+\frac{LP_\infty\kappa}{2\theta_\infty}\|\nabla\tau\|_{L^2}^2\leq0
\end{align}
provided that $\varepsilon_1$ in \eqref{cp1} is sufficiently small such that
$C\big( \varepsilon_1^{2/3}+\varepsilon_1^2\big)\leq\frac{L\mu}{4}.$ By \eqref{25} and \eqref{26}, we conclude that
	\begin{align}\label{44}
		c\left(\|\nabla u\|_{L^2}^2+P_\infty\mathcal H\right)
		\leq\mathcal B+LP_\infty\mathcal H
		\leq C\left(\|\nabla u\|_{L^2}^2+P_\infty\mathcal H\right).
\end{align}
Integrating \eqref{52} over $(0,T)$ and using \eqref{44},
one gets \eqref{300}.
\end{proof}

\section{Time-weighted estimates}\label{sec4}

\subsection{First-order time-weighted estimate}\label{sec41}

Throughout this section, assume that \eqref{cp1} holds and write
$\varepsilon\triangleq\mathcal S_0\leq\varepsilon_1\leq1$. Set
\begin{align*}
t_*\triangleq\frac{\nu}{P_\infty},\quad
\sigma=\sigma(t)=\min\left\{1,\frac{P_\infty t}{\nu}\right\}.
\end{align*}
Then $0\leq\sigma\leq1$ and $0\leq\sigma'(t)\leq P_\infty/\nu$. Define
\begin{align*}
\mathfrak A(T)
\triangleq\frac{1}{\theta_\infty^{3/2}}
\bigg(\sup_{0\leq t\leq T}\sigma\|\sqrt\rho \dot u\|_{L^2}^2+\int_0^T\sigma\|\nabla\dot u\|_{L^2}^2dt\bigg)+\frac{\rho_\infty}{\theta_\infty^{3/2}}
\bigg(\sup_{0\leq t\leq T}\sigma\|\nabla\tau\|_{L^2}^2+\int_0^T\sigma\|\sqrt\rho \dot\theta\|_{L^2}^2dt\bigg).
\end{align*}
By \eqref{eq1} and \eqref{300},
\begin{align}\label{x1}
\begin{cases}
\sup\limits_{0\leq t\leq T}\|\nabla u\|_{L^2}^2+\int_0^T\|\sqrt\rho \dot u\|_{L^2}^2dt
\leq\frac{C\varepsilon\sqrt{\theta_\infty}}{\rho_\infty},\quad
\sup\limits_{0\leq t\leq T}\|r\|_{L^2}^2\leq\frac{C\varepsilon}{\rho_\infty\theta_\infty^{3/2}},\\
\sup\limits_{0\leq t\leq T}\|\sqrt\rho \tau\|_{L^2}^2+\int_0^T\|\nabla\tau\|_{L^2}^2dt
\leq\frac{C\varepsilon\sqrt{\theta_\infty}}{\rho_\infty^2},\quad
\int_0^T\|\nabla u\|_{L^2}^2dt\leq\frac{C\varepsilon}{\rho_\infty^2\sqrt{\theta_\infty}}.
\end{cases}
\end{align}
Using \eqref{27}, \eqref{x1}, H\"older's inequality, and
$\sigma\leq1$, we obtain
\begin{align}
	&\int_0^T\sigma\|\nabla u\|_{L^2}^3\|\nabla u\|_{L^6}\,dt\notag\\
	&\leq C\sup_{0\leq t\leq T}\|\nabla u\|_{L^2}^2\left(\int_0^T\|\nabla u\|_{L^2}^2\,dt\right)^{1/2}
\Bigg[\rho_\infty^{1/2}\left(\int_0^T\|\sqrt\rho \dot u\|_{L^2}^2\,dt\right)^{1/2}+\rho_\infty\left(\int_0^T\|\nabla\tau\|_{L^2}^2dt\right)^{1/2}\Bigg]\notag\\
	&\quad+C\theta_\infty\rho_\infty^{2/3}
	\sup_{0\leq t\leq T}\big(\|\nabla u\|_{L^2}\|r\|_{L^2}^{1/3}\big) \int_0^T\|\nabla u\|_{L^2}^2dt\notag\\
	&\leq C\frac{\sqrt{\theta_\infty}}{\rho_\infty^2}
	\left(\varepsilon^2+\varepsilon^{5/3}\right)
	\leq C\frac{\sqrt{\theta_\infty}}{\rho_\infty^2}\varepsilon^{5/3}.\label{m1}
\end{align}
The definition of $\mathfrak A(T)$ gives
\begin{align}\label{m2}
\sup_{0\leq t\leq T}\big(\sqrt\sigma\|\sqrt\rho \dot u\|_{L^2}\big)\leq\theta_\infty^{3/4}\mathfrak A(T)^{1/2},\quad
\sup_{0\leq t\leq T}\big(\sqrt\sigma\|\nabla\tau\|_{L^2}\big)\leq\frac{\theta_\infty^{3/4}}{\rho_\infty^{1/2}}\mathfrak A(T)^{1/2},
\end{align}
which combined with \eqref{27} and \eqref{x1} indicates
\begin{align}
	&\int_0^T\sigma\|\nabla u\|_{L^2}\|\nabla u\|_{L^6}\|\nabla\tau\|_{L^2}^2\,dt\notag\\
	&\leq C\sup_{0\leq t\leq T}\|\nabla u\|_{L^2}
	\bigg(\rho_\infty^{1/2}\sup_{0\leq t\leq T}\sqrt\sigma\|\sqrt\rho \dot u\|_{L^2}+\rho_\infty\sup_{0\leq t\leq T}\sqrt\sigma\|\nabla\tau\|_{L^2}\bigg)
	\int_0^T\|\nabla\tau\|_{L^2}^2\,dt\notag\\
	&\quad+C\theta_\infty\rho_\infty^{2/3}\sup_{0\leq t\leq T}\big(\|\nabla u\|_{L^2}\|r\|_{L^2}^{1/3}\big)
	\int_0^T\|\nabla\tau\|_{L^2}^2\,dt\notag\\
	&\leq C\frac{\theta_\infty^{3/2}}{\rho_\infty^2}
\big(\varepsilon^{5/3}+\varepsilon^{3/2}\mathfrak A(T)^{1/2}\big).\label{m3}
\end{align}
Similarly,
\begin{align}
	&\int_0^T\sigma\|\nabla u\|_{L^2}\|\nabla\tau\|_{L^2}\|\nabla u\|_{L^6}^2\,dt\notag\\
	&\leq C\sup_{0\leq t\leq T}\|\nabla u\|_{L^2}\sup_{0\leq t\leq T}\sqrt\sigma\|\nabla\tau\|_{L^2}
	\left(\rho_\infty\int_0^T\|\sqrt\rho \dot u\|_{L^2}^2\,dt+\rho_\infty^2\int_0^T\|\nabla\tau\|_{L^2}^2\,dt\right)\notag\\
	&\quad+C\theta_\infty^2\rho_\infty^{4/3}\sup_{0\leq t\leq T}\|r\|_{L^2}^{2/3}
	\left(\int_0^T\|\nabla u\|_{L^2}^2\,dt\right)^{1/2}
	\left(\int_0^T\|\nabla\tau\|_{L^2}^2\,dt\right)^{1/2}\notag\\
	&\leq C\frac{\theta_\infty^{3/2}}{\rho_\infty}
\big(\varepsilon^{4/3}+\varepsilon^{3/2}\mathfrak A(T)^{1/2}\big).\label{m4}
\end{align}

\begin{lemma}\label{prop2}
Under the assumption \eqref{cp1}, it holds that
\begin{align}\label{m5}
\mathfrak A(T)+\theta_\infty^{5/2}\int_0^T\sigma\|r\|_{L^{4}}^4  \, d t
+\frac{1}{\theta_\infty^{3/2}}\int_0^T\sigma\|\nabla u\|_{L^{4}}^4 \, d t
\leq C\mathcal S_0.
\end{align}
\end{lemma}

\begin{proof}
\textbf{Step 1. Estimate for the material derivative of velocity.}
Applying $\partial_t+\partial_k(u^k\,\cdot)$ to the momentum equation and testing the resultant  with $\dot u$, we obtain\footnote{See \ref{bb} for the derivation of \eqref{m6}.}
\begin{align}
\frac12\frac{d}{dt}\|\sqrt\rho \dot u\|_{L^2}^2
+\mu\|\nabla\dot u\|_{L^2}^2+(\mu+\lambda)\|\operatorname{div}\dot u\|_{L^2}^2 =R\int\rho\dot\theta\operatorname{div}\dot u\,dx
-\int\mathcal R:\nabla\dot u\,dx,\label{m6}
\end{align}
where $\mathcal R$ satisfies
\begin{align}\label{r}
|\mathcal R|\leq C\left(|\nabla u|^2+|P||\nabla u|\right).
\end{align}
Since $P=R\rho(\theta_\infty+\tau)$, H\"older's inequality and interpolation give
\begin{align}
\|P\nabla u\|_{L^2}&\leq C\left(\theta_\infty\|\rho\nabla u\|_{L^2}
+\|\rho\tau\nabla u\|_{L^2}\right)\notag\\[1mm]
&\leq C\left(P_\infty\|\nabla u\|_{L^2}+\rho_\infty\|\tau\|_{L^6}\|\nabla u\|_{L^3}\right)\notag\\
&\leq C\big(P_\infty\|\nabla u\|_{L^2}+\rho_\infty\|\nabla\tau\|_{L^2}\|\nabla u\|_{L^2}^{1/2}\|\nabla u\|_{L^6}^{1/2}\big).\label{d1}
\end{align}
Squaring \eqref{d1} yields
\begin{align}\label{m7}
\|P\nabla u\|_{L^2}^2\leq C\left(P_\infty^2\|\nabla u\|_{L^2}^2+\rho_\infty^2\|\nabla u\|_{L^2}\|\nabla u\|_{L^6}\|\nabla\tau\|_{L^2}^2\right).
\end{align}
Young's inequality, \eqref{r}, and \eqref{m7} give
\begin{align*}
&R\left|\int\rho\dot\theta\operatorname{div}\dot u\,dx\right|
+\left|\int\mathcal R:\nabla\dot u\,dx\right|\\
&\leq \frac{\mu}{2}\|\nabla\dot u\|_{L^2}^2+C\big(\rho_\infty\|\sqrt\rho \dot\theta\|_{L^2}^2+\|\nabla u\|_{L^4}^4+P_\infty^2\|\nabla u\|_{L^2}^2+\rho_\infty^2\|\nabla u\|_{L^2}\|\nabla u\|_{L^6}\|\nabla\tau\|_{L^2}^2\big).
\end{align*}
We infer from \eqref{m6} that
\begin{align}
\frac{d}{dt}\|\sqrt\rho \dot u\|_{L^2}^2+\mu\|\nabla\dot u\|_{L^2}^2 \leq C\big(\rho_\infty\|\sqrt\rho \dot\theta\|_{L^2}^2+\|\nabla u\|_{L^4}^4+P_\infty^2\|\nabla u\|_{L^2}^2+\rho_\infty^2\|\nabla u\|_{L^2}\|\nabla u\|_{L^6}\|\nabla\tau\|_{L^2}^2\big).\label{m77}
\end{align}
	
\textbf{Step 2. Modified energy for the temperature gradient.}
Recall the temperature equation
\begin{align}\label{m8}
C_v\rho\dot\theta=\kappa\Delta\tau+Q(\nabla u)-P\operatorname{div}u
\end{align}
and recall
\begin{align*}
\mathcal K_\theta\triangleq\frac{\kappa}{2}\|\nabla\tau\|_{L^2}^2-\int Q(\nabla u)\tau\,dx.
\end{align*}
Testing \eqref{m8} with $\dot\theta$ and integrating by parts, we obtain\footnote{See \ref{appw} for the derivation of \eqref{m9}.}
\begin{align}
\frac{d}{dt}\mathcal K_\theta+C_v\|\sqrt\rho \dot\theta\|_{L^2}^2& =-\kappa\int\nabla\tau\cdot(\nabla u\,\nabla\tau)\,dx
+\frac{\kappa}{2}\int\operatorname{div}u|\nabla\tau|^2dx\notag\\
&\quad-2\int\tau\,\mathbb S(u):\nabla\dot u\,dx-\int\tau\,\mathcal C(u)\,dx
-\int P\operatorname{div}u\,\dot\theta\,dx\triangleq\sum_{i=1}^5 T_i,\label{m9}
\end{align}
where
\begin{align}\label{c}
|\mathbb S(u)|\leq C|\nabla u|,\quad|\mathcal C(u)|\leq C|\nabla u|^3.
\end{align}
	
Using $P=R\rho(\theta_\infty+\tau)$ and \eqref{c}, we apply H\"older's and Young's inequalities to obtain, for any $\delta,\eta>0$,
\begin{align*}
|T_5|&\leq C\|\sqrt\rho \dot\theta\|_{L^{2}}
\left(\theta_\infty\|\sqrt\rho \operatorname{div} u\|_{L^{2}}
+\|\sqrt\rho \tau\operatorname{div} u\|_{L^{2}}\right)\\[1mm]
&\leq\delta\|\sqrt\rho \dot\theta\|_{L^{2}}^2
+C_\delta\rho_\infty\left( \theta_\infty^2\|\nabla u\|_{L^{2}}^2
+\|\nabla u\|_{L^{2}}\|\nabla u\|_{L^{6}}\|\nabla\tau\|_{L^{2}}^2\right),\\[2mm]
|T_3|&\leq C\|\tau\|_{L^{6}}\|\nabla u\|_{L^{3}}\|\nabla\dot u\|_{L^{2}} \leq\frac{\eta}{\rho_\infty}\|\nabla\dot u\|_{L^{2}}^2
+C_\eta\rho_\infty\|\nabla u\|_{L^{2}}\|\nabla u\|_{L^{6}}\|\nabla\tau\|_{L^{2}}^2,\\
|T_4|&\leq C\|\tau\|_{L^{6}}\|\nabla u\|_{L^{18/5}}^3
\leq C\|\nabla\tau\|_{L^{2}}\|\nabla u\|_{L^{2}}\|\nabla u\|_{L^{6}}^2.
\end{align*}
For the two terms involving $\nabla\tau$, we have
\begin{align}
|T_1+T_2|\leq C\|\nabla u\|_{L^3}\|\nabla\tau\|_{L^2}\|\nabla\tau\|_{L^6} \leq C\|\nabla u\|_{L^2}^{1/2}\|\nabla u\|_{L^6}^{1/2}\|\nabla\tau\|_{L^2}\|\nabla^2\tau\|_{L^2}.\label{m10}
\end{align}
The elliptic estimate for \eqref{m8} together with \eqref{d1} gives
\begin{align}
\|\nabla^2\tau\|_{L^2}&\leq C\big(C_v\|\rho\dot\theta\|_{L^2}
+\|Q(\nabla u)\|_{L^2}+\|P\operatorname{div}u\|_{L^2}\big)\notag\\
&\leq C\big(\rho_\infty^{1/2}\|\sqrt\rho \dot\theta\|_{L^2}+P_\infty\|\nabla u\|_{L^2}+\|\nabla u\|_{L^4}^2+\rho_\infty\|\nabla\tau\|_{L^2}\|\nabla u\|_{L^2}^{1/2}\|\nabla u\|_{L^6}^{1/2}\big).\label{m11}
\end{align}
Substituting \eqref{m11} into \eqref{m10} and using Young's inequality, we obtain
\begin{align*}
|T_1+T_2|&\leq C\rho_\infty^{1/2}\|\nabla u\|_{L^2}^{1/2}\|\nabla u\|_{L^6}^{1/2}\|\nabla\tau\|_{L^2}\|\sqrt\rho \dot\theta\|_{L^2}
+CP_\infty\|\nabla u\|_{L^2}^{3/2}\|\nabla u\|_{L^6}^{1/2}\|\nabla\tau\|_{L^2}\\
&\quad+C\|\nabla u\|_{L^2}^{1/2}\|\nabla u\|_{L^6}^{1/2}\|\nabla\tau\|_{L^2}\|\nabla u\|_{L^4}^2
+C\rho_\infty\|\nabla u\|_{L^2}\|\nabla u\|_{L^6}\|\nabla\tau\|_{L^2}^2,\\[1mm]
&\leq\delta\|\sqrt\rho \dot\theta\|_{L^2}^2+CP_\infty\left(\|\nabla\tau\|_{L^2}^2+\|\nabla u\|_{L^2}^3\|\nabla u\|_{L^6}\right)+C\rho_\infty^{-1}\|\nabla u\|_{L^4}^4 \notag\\ &\quad+C_\delta\rho_\infty\|\nabla u\|_{L^2}\|\nabla u\|_{L^6}\|\nabla\tau\|_{L^2}^2.
\end{align*}
Inserting the bounds for $T_1,\ldots,T_5$ into \eqref{m9} and choosing $\delta=C_v/4$, we deduce that
\begin{align}
\frac{d}{dt}\mathcal K_\theta+\frac{C_v}{2}\|\sqrt\rho \dot\theta\|_{L^2}^2
&\leq\frac{\eta}{\rho_\infty}\|\nabla\dot u\|_{L^2}^2
+C_\eta\big(\rho_\infty\theta_\infty^2\|\nabla u\|_{L^2}^2+P_\infty\|\nabla\tau\|_{L^2}^2+\rho_\infty^{-1}\|\nabla u\|_{L^4}^4+P_\infty\|\nabla u\|_{L^2}^3\|\nabla u\|_{L^6}\notag\\*
&\quad+\rho_\infty\|\nabla u\|_{L^2}\|\nabla u\|_{L^6}\|\nabla\tau\|_{L^2}^2
+\|\nabla u\|_{L^2}\|\nabla\tau\|_{L^2}\|\nabla u\|_{L^6}^2\big).\label{m12}
\end{align}

\textbf{Step 3. Estimate for the combined energy.}
We first bound the integral in $\mathcal K_\theta$. By H\"older's inequality, \eqref{27}, and \eqref{x1},
\begin{align}
&\left|\int Q(\nabla u)\tau\,dx\right|\notag\\
&\leq C\|\nabla\tau\|_{L^2}\|\nabla u\|_{L^2}^{3/2}\|\nabla u\|_{L^6}^{1/2}\notag\\
&\leq C\rho_\infty^{1/4}\|\nabla\tau\|_{L^2}\|\sqrt\rho \dot u\|_{L^2}^{1/2}\|\nabla u\|_{L^2}^{3/2}+C\rho_\infty^{1/2}\|\nabla\tau\|_{L^2}^{3/2}\|\nabla u\|_{L^2}^{3/2} +C\theta_\infty^{1/2}\rho_\infty^{1/3}\|\nabla\tau\|_{L^2}\|\nabla u\|_{L^2}^{3/2}\|r\|_{L^2}^{1/6}\notag\\
&\leq\frac{\kappa}{4}\|\nabla\tau\|_{L^2}^2+\frac{\eta}{\rho_\infty}\|\sqrt\rho \dot u\|_{L^2}^2
+C_\eta\rho_\infty^2\|\nabla u\|_{L^2}^6+C\theta_\infty\rho_\infty^{2/3}\|\nabla u\|_{L^2}^3\|r\|_{L^2}^{1/3}\notag\\
&\leq\frac{\kappa}{4}\|\nabla\tau\|_{L^2}^2+\frac{\eta}{\rho_\infty}\|\sqrt\rho \dot u\|_{L^2}^2
+C_\eta\varepsilon^2\theta_\infty\|\nabla u\|_{L^2}^2+C_\eta\varepsilon^{2/3}\theta_\infty\|\nabla u\|_{L^2}^2\notag\\
&\leq\frac{\kappa}{4}\|\nabla\tau\|_{L^2}^2+\frac{\eta}{\rho_\infty}\|\sqrt\rho \dot u\|_{L^2}^2
+C_\eta\varepsilon^{2/3}\theta_\infty\|\nabla u\|_{L^2}^2.\label{m13}
\end{align}
Consequently,
\begin{align}\label{m14}
\mathcal K_\theta\geq\frac{\kappa}{4}\|\nabla\tau\|_{L^2}^2-\frac{\eta}{\rho_\infty}\|\sqrt\rho \dot u\|_{L^2}^2-C_\eta\varepsilon^{2/3}\theta_\infty\|\nabla u\|_{L^2}^2.
\end{align}

For $L_1\geq1$, set
\begin{align*}
\mathcal J(t)\triangleq\|\sqrt\rho \dot u\|_{L^2}^2+L_1\rho_\infty\mathcal K_\theta(t).
\end{align*}
We multiply \eqref{m12} by $L_1\rho_\infty$ and add the resultant to \eqref{m77}. First choose $L_1$ large enough to absorb $C\rho_\infty\|\sqrt\rho \dot\theta\|_{L^2}^2$. With $L_1$ fixed, take $\eta>0$ sufficiently small to absorb $L_1\eta\|\nabla\dot u\|_{L^2}^2$ and ensure that $L_1\eta\leq1/2$ in \eqref{m14}. This gives
\begin{align}
\frac{d}{dt}\mathcal J+c\|\nabla\dot u\|_{L^2}^2+c\rho_\infty\|\sqrt\rho \dot\theta\|_{L^2}^2
&\leq C\big(P_\infty^2\|\nabla u\|_{L^2}^2+\rho_\infty P_\infty\|\nabla\tau\|_{L^2}^2
+\|\nabla u\|_{L^4}^4+\rho_\infty P_\infty\|\nabla u\|_{L^2}^3\|\nabla u\|_{L^6}\notag\\*
&\quad+\rho_\infty^2\|\nabla u\|_{L^2}\|\nabla u\|_{L^6}\|\nabla\tau\|_{L^2}^2+\rho_\infty\|\nabla u\|_{L^2}\|\nabla\tau\|_{L^2}\|\nabla u\|_{L^6}^2\big).\label{m15}
\end{align}
Moreover, \eqref{m13} and \eqref{m14} imply
\begin{align}\label{m16}
c\big( \|\sqrt\rho \dot u\|_{L^{2}}^2+\rho_\infty\|\nabla\tau\|_{L^{2}}^2
- \varepsilon^{\frac23}P_{\infty}\|\nabla u\|_{L^{2}}^2\big) \leq\mathcal J  \leq C\big( \|\sqrt\rho \dot u\|_{L^{2}}^2+\rho_\infty\|\nabla\tau\|_{L^{2}}^2
+ \varepsilon^{\frac23}P_{\infty}\|\nabla u\|_{L^{2}}^2\big).
\end{align}
	
\textbf{Step 4. Time-weighted estimate.}
Multiplying \eqref{m15} by $\sigma/\theta_\infty^{3/2}$
and integrating over $(0,s)$ for $0<s\leq T$, we obtain
	\begin{align}
		&\frac{\sigma(s)\mathcal J(s)}{\theta_\infty^{3/2}}
		+\frac{c}{\theta_\infty^{3/2}}\int_0^s\sigma
		\big(\|\nabla\dot u\|_{L^2}^2+\rho_\infty\|\sqrt\rho \dot\theta\|_{L^2}^2\big)dt\notag\\
		&\leq\frac{1}{\theta_\infty^{3/2}}\int_0^T\sigma'|\mathcal J|\,dt
		+\frac{C}{\theta_\infty^{3/2}}\int_0^T\sigma\big(
		P_\infty^2\|\nabla u\|_{L^2}^2+\rho_\infty P_\infty\|\nabla\tau\|_{L^2}^2+\|\nabla u\|_{L^4}^4\notag\\*
		&\quad+\rho_\infty P_\infty\|\nabla u\|_{L^2}^3\|\nabla u\|_{L^6}
		+\rho_\infty^2\|\nabla u\|_{L^2}\|\nabla u\|_{L^6}\|\nabla\tau\|_{L^2}^2+\rho_\infty\|\nabla u\|_{L^2}\|\nabla\tau\|_{L^2}\|\nabla u\|_{L^6}^2\big)dt.\label{m17}
	\end{align}
	By \eqref{x1}, \eqref{m16}, $0\leq\sigma'\leq P_\infty/\nu$,
	and $\sigma\leq1$,
	\begin{align}\label{m18}
		\frac{\sigma\mathcal J}{\theta_\infty^{3/2}}
		\geq\frac{c\sigma}{\theta_\infty^{3/2}}\left(\|\sqrt\rho \dot u\|_{L^2}^2+\rho_\infty\|\nabla\tau\|_{L^2}^2\right)
		-C\varepsilon^{5/3}
	\end{align}
	and
\begin{align}
\frac{1}{\theta_\infty^{3/2}}\int_0^T\sigma'|\mathcal J|dt
&\leq\frac{C}{\theta_\infty^{3/2}}\int_0^T\sigma'
\big(\|\sqrt\rho \dot u\|_{L^2}^2+\rho_\infty\|\nabla\tau\|_{L^2}^2+\varepsilon^{2/3}\rho_\infty\theta_\infty\|\nabla u\|_{L^2}^2\big)dt\notag\\
&\leq\frac{CP_\infty}{\theta_\infty^{3/2}}\frac{\varepsilon\sqrt{\theta_\infty}}{\rho_\infty}
+\frac{C\rho_\infty P_\infty}{\theta_\infty^{3/2}}\frac{\varepsilon\sqrt{\theta_\infty}}{\rho_\infty^2}
+\frac{C\varepsilon^{2/3}\rho_\infty P_\infty}{\sqrt{\theta_\infty}}
\frac{\varepsilon}{\rho_\infty^2\sqrt{\theta_\infty}}\leq C\varepsilon.\label{w3}
\end{align}
In addition, \eqref{x1} and \eqref{m1}--\eqref{m4} yield
\begin{gather*}
\frac{P_\infty^2}{\theta_\infty^{3/2}}\int_0^T\sigma\|\nabla u\|_{L^2}^2dt
\leq\frac{CP_\infty^2}{\theta_\infty^{3/2}}
\frac{\varepsilon}{\rho_\infty^2\sqrt{\theta_\infty}}\leq C\varepsilon,\\
\frac{\rho_\infty P_\infty}{\theta_\infty^{3/2}}\int_0^T\sigma\|\nabla\tau\|_{L^2}^2dt
\leq\frac{C\rho_\infty P_\infty}{\theta_\infty^{3/2}}
\frac{\varepsilon\sqrt{\theta_\infty}}{\rho_\infty^2}\leq C\varepsilon,\\
\frac{\rho_\infty P_\infty}{\theta_\infty^{3/2}}\int_0^T\sigma\|\nabla u\|_{L^2}^3\|\nabla u\|_{L^6}dt\leq C\varepsilon^{5/3},\\
\frac{\rho_\infty^2}{\theta_\infty^{3/2}}\int_0^T\sigma\|\nabla u\|_{L^2}\|\nabla u\|_{L^6}\|\nabla\tau\|_{L^2}^2dt
\leq C\big(\varepsilon^{5/3}+\varepsilon^{3/2}\mathfrak A(T)^{1/2}\big),\\
\frac{\rho_\infty}{\theta_\infty^{3/2}}\int_0^T\sigma\|\nabla u\|_{L^2}\|\nabla\tau\|_{L^2}\|\nabla u\|_{L^6}^2dt
\leq C\big(\varepsilon^{4/3}+\varepsilon^{3/2}\mathfrak A(T)^{1/2}\big).
\end{gather*}
Combining these bounds with \eqref{m17}--\eqref{w3} and taking the supremum over $0<s\leq T$, we conclude that
\begin{align}\label{zui1}
\mathfrak A(T)\leq C\varepsilon+\frac{C}{\theta_\infty^{3/2}}\int_0^T\sigma\|\nabla u\|_{L^4}^4dt+C\varepsilon^{3/2}\mathfrak A(T)^{1/2}.
\end{align}
	
\textbf{Step 5. Fourth-power estimates.}
	The continuity equation and the identity
	$\nu\operatorname{div}u=F+R\theta_\infty r+R\rho\tau$ give
	\begin{align}\label{mi}
		r_t+u\cdot\nabla r+\frac{P_\infty}{\nu}r
		=-r\operatorname{div}u-\frac{\rho_\infty}{\nu}F-\frac{R\rho_\infty}{\nu}\rho\tau.
	\end{align}
	Multiplying \eqref{mi} by $4r^3$ and integrating by parts over
	$\mathbb R^3$, we obtain
	\begin{align*}
		\frac{d}{dt}\|r\|_{L^4}^4+\frac{4P_\infty}{\nu}\|r\|_{L^4}^4 =-3\int r^4\operatorname{div}u\,dx
		-\frac{4\rho_\infty}{\nu}\int r^3F\,dx
		-\frac{4R\rho_\infty}{\nu}\int\rho r^3\tau\,dx.
	\end{align*}
	H\"older's and Young's inequalities yield
	\begin{gather*}
3\left|\int r^4\operatorname{div}u\,dx\right|
		\leq C\|r\|_{L^\infty}^2\|r\|_{L^4}^2\|\operatorname{div}u\|_{L^2} \leq\frac{P_\infty}{\nu}\|r\|_{L^4}^4+\frac{C}{P_\infty}\|r\|_{L^\infty}^4\|\nabla u\|_{L^2}^2,\\
\frac{4\rho_\infty}{\nu}\left|\int r^3F\,dx\right|
		\leq C\|r\|_{L^4}^3\frac{\rho_\infty}{\nu}\|F\|_{L^4} \leq\frac{P_\infty}{\nu}\|r\|_{L^4}^4+\frac{C\rho_\infty^4}{P_\infty^3}\|F\|_{L^4}^4,\\
\frac{4R\rho_\infty}{\nu}\left|\int\rho r^3\tau\,dx\right|
		\leq C\|r\|_{L^4}^3\frac{R\rho_\infty}{\nu}\|\rho\|_{L^\infty}\|\tau\|_{L^4} \leq\frac{P_\infty}{\nu}\|r\|_{L^4}^4+\frac{C\rho_\infty^4}{P_\infty^3}\|\rho\|_{L^\infty}^4\|\tau\|_{L^4}^4.
	\end{gather*}
	Absorbing the three terms of the form
	$(P_\infty/\nu)\|r\|_{L^4}^4$ and using
	$\|r\|_{L^\infty}+\|\rho\|_{L^\infty}\leq C\rho_\infty$, we find
	\begin{align}\label{m19}
		\frac{d}{dt}\|r\|_{L^4}^4+\frac{P_\infty}{\nu}\|r\|_{L^4}^4
		\leq C\frac{\rho_\infty^4}{P_\infty}\|\nabla u\|_{L^2}^2
		+C\frac{\rho_\infty^4}{P_\infty^3}\|F\|_{L^4}^4+C\frac{\rho_\infty^8}{P_\infty^3}\|\tau\|_{L^4}^4.
	\end{align}
	
	Multiplying \eqref{m19} by $\sigma$ and integrating over $(0,T)$ gives
	\begin{align}
		\frac{P_\infty}{\nu}\int_0^T\sigma\|r\|_{L^4}^4\,dt
		&\leq\int_0^T\sigma'\|r\|_{L^4}^4\,dt
		+\frac{C\rho_\infty^4}{P_\infty}\int_0^T\sigma\|\nabla u\|_{L^2}^2\,dt\notag\\
		&\quad+\frac{C\rho_\infty^4}{P_\infty^3}\int_0^T\sigma\|F\|_{L^4}^4\,dt
		+\frac{C\rho_\infty^8}{P_\infty^3}\int_0^T\sigma\|\tau\|_{L^4}^4\,dt.\label{m20}
	\end{align}
	By \eqref{cp1}, \eqref{x1},
	\begin{align*}
		\int_0^T\sigma'\|r\|_{L^4}^4\,dt
		\leq C\rho_\infty^2\sup_{0\leq t\leq T}\|r\|_{L^2}^2\leq\frac{C\varepsilon\rho_\infty}{\theta_\infty^{3/2}},\quad
		\frac{\rho_\infty^4}{P_\infty}\int_0^T\sigma\|\nabla u\|_{L^2}^2\,dt
		\leq\frac{C\varepsilon\rho_\infty}{\theta_\infty^{3/2}}.
	\end{align*}
	Inserting these bounds into \eqref{m20} and multiplying by
	$\nu\theta_\infty^{5/2}/P_\infty$, we deduce that
	\begin{align}
		\theta_\infty^{5/2}\int_0^T\sigma\|r\|_{L^4}^4\,dt
		\leq C\varepsilon+\frac{C}{\theta_\infty^{3/2}}\int_0^T\sigma\|F\|_{L^4}^4\,dt +\frac{C\rho_\infty^4}{\theta_\infty^{3/2}}\int_0^T\sigma\|\tau\|_{L^4}^4\,dt.\label{m21}
	\end{align}
	
	For the effective viscous flux and the vorticity,
	\eqref{26} and \eqref{300} imply
	\begin{align}\label{m22}
		\sup_{0\leq t\leq T}\left(\|F\|_{L^2}^2+\|\omega\|_{L^2}^2\right)
		\leq\frac{C\varepsilon\sqrt{\theta_\infty}}{\rho_\infty}.
	\end{align}
	Interpolation inequality and \eqref{eqF6} give
	\begin{align*}
	\|F\|_{L^4}^4+\|\omega\|_{L^4}^4
	\leq C\rho_\infty^{3/2}\left(\|F\|_{L^2}+\|\omega\|_{L^2}\right)\|\sqrt\rho \dot u\|_{L^2}^3.
	\end{align*}
	Together with \eqref{x1}, \eqref{m2}, and \eqref{m22}, this yields
	\begin{align}
		\int_0^T\sigma\left(\|F\|_{L^4}^4+\|\omega\|_{L^4}^4\right)\,dt
		&\leq C\rho_\infty^{3/2}\sup_{0\leq t\leq T}\left(\|F\|_{L^2}+\|\omega\|_{L^2}\right)
		\sup_{0\leq t\leq T}\sqrt\sigma\|\sqrt\rho \dot u\|_{L^2}\int_0^T\|\sqrt\rho \dot u\|_{L^2}^2\,dt\notag\\
		&\leq C\theta_\infty^{3/2}\varepsilon^{3/2}\mathfrak A(T)^{1/2}.\label{m23}
	\end{align}
	For the temperature perturbation, the Gagliardo--Nirenberg inequality
	and \eqref{21} give
	\begin{align*}
		\|\tau\|_{L^4}^4
		\leq C\|\tau\|_{L^2}\|\nabla\tau\|_{L^2}^3 \leq C\rho_\infty^{-1/2}\|\sqrt\rho \tau\|_{L^2}\|\nabla\tau\|_{L^2}^3+C\rho_\infty^{-2/3}\|r\|_{L^2}^{2/3}\|\nabla\tau\|_{L^2}^4.
	\end{align*}
	It follows from \eqref{x1} and \eqref{m2} that
	\begin{align}
		\int_0^T\sigma\|\tau\|_{L^4}^4\,dt
		&\leq C\rho_\infty^{-1/2}\sup_{0\leq t\leq T}\|\sqrt\rho \tau\|_{L^2}
		\sup_{0\leq t\leq T}\sqrt\sigma\|\nabla\tau\|_{L^2}\int_0^T\|\nabla\tau\|_{L^2}^2\,dt\notag\\
		&\quad+C\rho_\infty^{-2/3}\sup_{0\leq t\leq T}\|r\|_{L^2}^{2/3}
		\sup_{0\leq t\leq T}\sigma\|\nabla\tau\|_{L^2}^2\int_0^T\|\nabla\tau\|_{L^2}^2\,dt\notag\\
		&\leq C\frac{\theta_\infty^{3/2}}{\rho_\infty^4}
\big(\varepsilon^{3/2}\mathfrak A(T)^{1/2}+\varepsilon^{4/3}\mathfrak A(T)\big).\label{m24}
	\end{align}
Substituting \eqref{m23} and \eqref{m24} into \eqref{m21}, we obtain
\begin{align}\label{m25}
\theta_\infty^{5/2}\int_0^T\sigma\|r\|_{L^4}^4\,dt
\leq C\varepsilon+C\varepsilon^{3/2}\mathfrak A(T)^{1/2}+C\varepsilon^{4/3}\mathfrak A(T).
\end{align}
	
Finally, one infers from \eqref{eqh} and the decomposition $p=R\theta_\infty r+R\rho\tau$ that
\begin{align*}
\|\nabla u\|_{L^4}^4\leq C\left(\|F\|_{L^4}^4+\|\omega\|_{L^4}^4+\theta_\infty^4\|r\|_{L^4}^4+\rho_\infty^4\|\tau\|_{L^4}^4\right).
\end{align*}
Hence, according to \eqref{m23}--\eqref{m25},
\begin{align}\label{m26}
\frac{1}{\theta_\infty^{3/2}}\int_0^T\sigma\|\nabla u\|_{L^4}^4\,dt
\leq C\varepsilon+C\varepsilon^{3/2}\mathfrak A(T)^{1/2}+C\varepsilon^{4/3}\mathfrak A(T),
\end{align}
which together with \eqref{zui1} and Young's inequality implies
\begin{align*}
\mathfrak A(T)\leq C\varepsilon+C\varepsilon^{3/2}\mathfrak A(T)^{1/2}+C\varepsilon^{4/3}\mathfrak A(T) \leq C\varepsilon+\frac14\mathfrak A(T)+C\varepsilon^3+C\varepsilon^{4/3}\mathfrak A(T).
\end{align*}
Taking $\varepsilon_1$ small enough so that $C\varepsilon_1^{4/3}\leq1/4$, we conclude
\begin{align*}
\mathfrak A(T)\leq C\varepsilon.
\end{align*}
This combined with \eqref{m25} and \eqref{m26} gives \eqref{m5}.
\end{proof}

\subsection{Second-order time-weighted estimate}\label{sec42}

We next establish the second-order time-weighted estimate for the temperature. We begin with deriving several consequences of the low-order bounds in \eqref{x1} and the first-order estimate
\eqref{m5}.

Since $0\leq\sigma\leq1$, these estimates yield
\begin{gather}
\int_0^T\big(P_\infty^2\sigma\|\nabla u\|_{L^2}^2+\rho_\infty\sigma\|\sqrt\rho \dot\theta\|_{L^2}^2+\sigma\|\nabla u\|_{L^4}^4\big)dt
\leq C\theta_\infty^{3/2}\varepsilon,\label{f6}\\
\rho_\infty^3\|\nabla u\|_{L^2}^4\leq CP_\infty\varepsilon^2,\quad
P_\infty^2\rho_\infty^{-4/3}\|r\|_{L^2}^{4/3}
\leq C\theta_\infty\varepsilon^{2/3}.\label{f1}
\end{gather}
For the pressure perturbation, \eqref{28} gives
\begin{align}
\sup_{0\leq t\leq T}\big(\sigma\|p\|_{L^3}^2\big)
&\leq C\theta_\infty^2\rho_\infty^{2/3}\sup_{0\leq t\leq T}\|r\|_{L^2}^{4/3}
+C\rho_\infty^{3/2}\sup_{0\leq t\leq T}\|\sqrt\rho \tau\|_{L^2}\sup_{0\leq t\leq T}\sqrt\sigma\|\nabla\tau\|_{L^2}\notag\\
&\leq C\theta_\infty^2\rho_\infty^{2/3}
\Bigg(\frac{\varepsilon}{\rho_\infty\theta_\infty^{3/2}}\Bigg)^{2/3} +C\rho_\infty^{3/2}\bigg(\frac{\varepsilon\sqrt{\theta_\infty}}{\rho_\infty^2}\bigg)^{1/2}
\bigg(\frac{\varepsilon\theta_\infty^{3/2}}{\rho_\infty}\bigg)^{1/2}\notag\\[1mm]
&\leq C\theta_\infty\varepsilon^{2/3}.\label{p3}
\end{align}
We infer from \eqref{27} that
\begin{align}
\sup_{0\leq t\leq T}\big(\sigma\|\nabla u\|_{L^6}^2\big)
&\leq C\rho_\infty\sup_{0\leq t\leq T}\sigma\|\sqrt\rho \dot u\|_{L^2}^2+C\rho_\infty^2\sup_{0\leq t\leq T}\sigma\|\nabla\tau\|_{L^2}^2 +C\theta_\infty^2\rho_\infty^{4/3}\sup_{0\leq t\leq T}\|r\|_{L^2}^{2/3}\notag\\
&\leq C\rho_\infty\theta_\infty^{3/2}\varepsilon +C\theta_\infty^2\rho_\infty^{4/3}\Bigg(\frac{\varepsilon}{\rho_\infty\theta_\infty^{3/2}}\Bigg)^{1/3}\notag\\[1mm]
&\leq C\rho_\infty\theta_\infty^{3/2}\varepsilon^{1/3}.\label{p7}
\end{align}
Combining \eqref{p7} with \eqref{x1}, we obtain
\begin{gather}
\sup_{0\leq t\leq T}\big(\sigma\|\nabla u\|_{L^2}^2\|\nabla u\|_{L^6}^2\big)
\leq\sup_{0\leq t\leq T}\|\nabla u\|_{L^2}^2\sup_{0\leq t\leq T}\sigma\|\nabla u\|_{L^6}^2
\leq C\theta_\infty^2\varepsilon^{4/3},\label{p4}\\
\int_0^T\sigma\|\nabla u\|_{L^2}^2\|\nabla u\|_{L^6}^2\,dt
\leq C\sup_{0\leq t\leq T}\sigma\|\nabla u\|_{L^6}^2\int_0^T\|\nabla u\|_{L^2}^2\,dt
\leq C\frac{\theta_\infty}{\rho_\infty}\varepsilon^{4/3},\label{p6}\\
\sup_{0\leq t\leq T}\big(\sigma\|\nabla u\|_{L^2}\|\nabla u\|_{L^6}\big)
\leq\Big(\sup_{0\leq t\leq T}\|\nabla u\|_{L^2}^2\Big)^{1/2}
\Big(\sup_{0\leq t\leq T}\sigma\|\nabla u\|_{L^6}^2\Big)^{1/2}
\leq C\theta_\infty\varepsilon^{2/3},\label{p5}\\
\rho_\infty^2\int_0^T\sigma\|\nabla u\|_{L^2}\|\nabla u\|_{L^6}\|\nabla\tau\|_{L^2}^2\,dt \leq C\rho_\infty^2\sup_{0\leq t\leq T}\left(\sigma\|\nabla u\|_{L^2}\|\nabla u\|_{L^6}\right)
\int_0^T\|\nabla\tau\|_{L^2}^2\,dt\leq C\theta_\infty^{3/2}\varepsilon^{5/3}.\label{f9}
\end{gather}
Squaring \eqref{m11} gives
\begin{align}\label{mm12}
\|\nabla^2\tau\|_{L^2}^2\leq C\big(\rho_\infty\|\sqrt\rho \dot\theta\|_{L^2}^2+P_\infty^2\|\nabla u\|_{L^2}^2+\|\nabla u\|_{L^4}^4
+\rho_\infty^2\|\nabla u\|_{L^2}\|\nabla u\|_{L^6}\|\nabla\tau\|_{L^2}^2\big).
\end{align}
Multiplying \eqref{mm12} by $\sigma$, integrating over $(0,T)$,
and using \eqref{f6} and \eqref{f9}, we arrive at
\begin{align}\label{f10}
\int_0^T\sigma\|\nabla^2\tau\|_{L^2}^2\,dt\leq C\theta_\infty^{3/2}\varepsilon.
\end{align}

\begin{lemma}\label{prop3}
Under the assumption \eqref{cp1}, it holds that
\begin{gather}\label{v1}
\frac{1}{\theta_\infty^{5/2}}\bigg(
\sup_{0\leq t\leq T}\sigma^2\|\sqrt\rho \dot\theta\|_{L^2}^2+\int_0^T\sigma^2\|\nabla\dot\theta\|_{L^2}^2\,dt\bigg)
\leq C\mathcal S_0,\\ \label{v2}
\sup_{0\leq t\leq T}\sigma^2\|\nabla^2\tau\|_{L^2}^2\leq C\rho_\infty\theta_\infty^{5/2}\mathcal S_0.
\end{gather}
\end{lemma}

\begin{proof}
	Applying $\partial_t+\partial_k(u^k\,\cdot)$ to \eqref{m8} and
	testing the resultant with $\dot\theta$, we obtain\footnote{See
		\ref{appd} for the derivation of \eqref{550}.}
	\begin{align}
\frac{C_v}{2}\frac{d}{dt}\|\sqrt\rho \dot\theta\|_{L^2}^2+\kappa\|\nabla\dot\theta\|_{L^2}^2
		&=-\kappa\int\mathcal G\cdot\nabla\dot\theta\,dx
		+2\int\mathbb S(u):\nabla\dot u\,\dot\theta\,dx
		-\int P\operatorname{div}\dot u\,\dot\theta\,dx\notag\\
		&\quad-R\int\rho\dot\theta^2\operatorname{div}u\,dx
		+\int\mathcal C(u)\dot\theta\,dx
		+\int P\operatorname{tr}\left((\nabla u)^2\right)\dot\theta\,dx
		\triangleq\sum_{i=1}^6 S_i,\label{550}
	\end{align}
where
\begin{align}\label{d}
|\mathcal G|\leq C|\nabla u||\nabla\tau|.
\end{align}
	
For any $\delta>0$, it follows from H\"older's and Young's inequalities, \eqref{mm12}, and \eqref{d} that
\begin{align*}
|S_1|&\leq C\|\nabla u\|_{L^3}\|\nabla\tau\|_{L^6}\|\nabla\dot\theta\|_{L^2}\\
&\leq\delta\|\nabla\dot\theta\|_{L^2}^2+C_\delta\|\nabla u\|_{L^2}\|\nabla u\|_{L^6}\|\nabla^2\tau\|_{L^2}^2\\
&\leq\delta\|\nabla\dot\theta\|_{L^2}^2+C_\delta\big(
\rho_\infty\|\nabla u\|_{L^2}\|\nabla u\|_{L^6}\|\sqrt\rho \dot\theta\|_{L^2}^2+P_\infty^2\|\nabla u\|_{L^2}^3\|\nabla u\|_{L^6}\big)\\
&\quad+C_\delta\big(\|\nabla u\|_{L^2}\|\nabla u\|_{L^6}\|\nabla u\|_{L^4}^4+\rho_\infty^2\|\nabla u\|_{L^2}^2\|\nabla u\|_{L^6}^2\|\nabla\tau\|_{L^2}^2\big).
\end{align*}
To estimate $S_3$, we write $P=P_\infty+p$. Applying \eqref{21} to $\dot\theta$ gives
\begin{align*}
\|\dot\theta\|_{L^2}\leq\left(\frac{2}{\rho_\infty}\right)^{1/2}\|\sqrt\rho \dot\theta\|_{L^2}
+C\rho_\infty^{-2/3}\|r\|_{L^2}^{2/3}\|\nabla\dot\theta\|_{L^2},
\end{align*}
which together with H{\"o}lder's inequality and Sobolev's inequality yields
\begin{align*}
|S_3|&\leq CP_\infty\|\nabla\dot u\|_{L^2}\|\dot\theta\|_{L^2}+C\|p\|_{L^3}\|\nabla\dot u\|_{L^2}\|\nabla\dot\theta\|_{L^2}\\[1mm]
&\leq CP_\infty\rho_\infty^{-1/2}\|\sqrt\rho \dot\theta\|_{L^2}\|\nabla\dot u\|_{L^2}
+C\big(P_\infty\rho_\infty^{-2/3}\|r\|_{L^2}^{2/3}+\|p\|_{L^3}\big)\|\nabla\dot u\|_{L^2}\|\nabla\dot\theta\|_{L^2}\\
&\leq\delta\|\nabla\dot\theta\|_{L^2}^2+C_\delta P_\infty\|\sqrt\rho \dot\theta\|_{L^2}^2 +C_\delta\left(\frac{P_\infty}{\rho_\infty}
+P_\infty^2\rho_\infty^{-4/3}\|r\|_{L^2}^{4/3}+\|p\|_{L^3}^2\right)\|\nabla\dot u\|_{L^2}^2.
\end{align*}
For the remaining terms, we use \eqref{c} and Young's inequality to obtain
\begin{align*}
&|S_2|\leq\delta\|\nabla\dot\theta\|_{L^{2}}^2
+C_\delta\|\nabla u\|_{L^{2}}\|\nabla u\|_{L^{6}}\|\nabla\dot u\|_{L^{2}}^2,\\[2mm]
&|S_4|\leq C \rho_\infty^{3/4}\|\nabla u\|_{L^{2}}
\|\sqrt\rho \dot\theta\|_{L^{2}}^{1/2}\|\nabla\dot\theta\|_{L^{2}}^{3/2} \leq\delta\|\nabla\dot\theta\|_{L^{2}}^2
+C_\delta  \rho_\infty^3\|\nabla u\|_{L^{2}}^4\|\sqrt\rho \dot\theta\|_{L^{2}}^2,\\[2mm]
&|S_5|\leq C\|\nabla u\|_{L^{18/5}}^3\|\dot\theta\|_{L^{6}}
\leq C\|\nabla u\|_{L^{2}}\|\nabla u\|_{L^{6}}^2\|\nabla\dot\theta\|_{L^{2}} \leq\delta\|\nabla\dot\theta\|_{L^{2}}^2
+C_\delta\|\nabla u\|_{L^{2}}^2\|\nabla u\|_{L^{6}}^4,\\[2mm]
&|S_6|\leq C\left(P_\infty\|\nabla u\|_{L^{12/5}}^2
+\|p\|_{L^{3}}\|\nabla u\|_{L^{4}}^2\right)\|\nabla\dot\theta\|_{L^{2}}\leq\delta\|\nabla\dot\theta\|_{L^{2}}^2
+C_\delta\left(P_\infty^2\|\nabla u\|_{L^{2}}^3\|\nabla u\|_{L^{6}}
+\|p\|_{L^{3}}^2\|\nabla u\|_{L^{4}}^4\right).
\end{align*}
Substituting the bounds for $S_1,\ldots,S_6$ into \eqref{550} and taking $\delta=\kappa/12$, we find
\begin{align}
\frac{C_v}{2}\frac{d}{dt}\|\sqrt\rho \dot\theta\|_{L^2}^2+\frac{\kappa}{2}\|\nabla\dot\theta\|_{L^2}^2
&\leq C\big(\theta_\infty+\|\nabla u\|_{L^2}\|\nabla u\|_{L^6}+\|p\|_{L^3}^2
+P_\infty^2\rho_\infty^{-4/3}\|r\|_{L^2}^{4/3}\big)\|\nabla\dot u\|_{L^2}^2\notag\\
&\quad+C\big(P_\infty+\rho_\infty\|\nabla u\|_{L^2}\|\nabla u\|_{L^6}+\rho_\infty^3\|\nabla u\|_{L^2}^4\big)\|\sqrt\rho \dot\theta\|_{L^2}^2\notag\\[1mm]
&\quad+C P_\infty^2\|\nabla u\|_{L^2}^3\|\nabla u\|_{L^6}+C\rho_\infty^2\|\nabla u\|_{L^2}^2\|\nabla u\|_{L^6}^2\|\nabla\tau\|_{L^2}^2 \notag\\[1mm]
&\quad+C \big(\|\nabla u\|_{L^2}\|\nabla u\|_{L^6}+\|p\|_{L^3}^2\big)\|\nabla u\|_{L^4}^4+C\|\nabla u\|_{L^2}^2\|\nabla u\|_{L^6}^4.\label{v3}
\end{align}
	
Multiplying \eqref{v3} by $\sigma^2/\theta_\infty^{5/2}$ gives
\begin{align}
\frac{C_v}{2\theta_\infty^{5/2}}\frac{d}{dt}\big(\sigma^2\|\sqrt\rho \dot\theta\|_{L^2}^2\big)
+\frac{\kappa\sigma^2}{\theta_\infty^{5/2}}\|\nabla\dot\theta\|_{L^2}^2 =\frac{C_v\sigma\sigma'}{\theta_\infty^{5/2}}\|\sqrt\rho \dot\theta\|_{L^2}^2
+\frac{\sigma^2}{\theta_\infty^{5/2}}\sum_{i=1}^6 S_i^{\prime}.\label{v4}
\end{align}
For the terms involving $\nabla\dot u$ in \eqref{v3}, we use \eqref{m5}, \eqref{f1}, \eqref{p3}, and \eqref{p5} to obtain
\begin{align}
&\frac{1}{\theta_\infty^{5/2}}\int_0^T\sigma^2\big(\theta_\infty+\|\nabla u\|_{L^2}\|\nabla u\|_{L^6}+\|p\|_{L^3}^2+P_\infty^2\rho_\infty^{-4/3}\|r\|_{L^2}^{4/3}\big)
\|\nabla\dot u\|_{L^2}^2dt\notag\\
& \leq C\theta_\infty^{-3/2}(1+\varepsilon^{2/3})\int_0^T\sigma\|\nabla\dot u\|_{L^2}^2dt\leq C\varepsilon.\label{v5}
\end{align}
Similarly, it follows from \eqref{m5}, \eqref{f1}, and \eqref{p5} that
\begin{align}
&\frac{1}{\theta_\infty^{5/2}}\int_0^T\sigma^2
\left(P_\infty+\rho_\infty\|\nabla u\|_{L^2}\|\nabla u\|_{L^6}+\rho_\infty^3\|\nabla u\|_{L^2}^4\right)\|\sqrt\rho \dot\theta\|_{L^2}^2dt\notag\\
& \leq\frac{CP_\infty}{\theta_\infty^{5/2}}
(1+\varepsilon^{2/3}+\varepsilon^2)\int_0^T\sigma\|\sqrt\rho \dot\theta\|_{L^2}^2dt\leq C\varepsilon.\label{v6}
\end{align}
By \eqref{m1},
\begin{align}\label{v7}
\frac{P_\infty^2}{\theta_\infty^{5/2}}\int_0^T\sigma^2\|\nabla u\|_{L^2}^3\|\nabla u\|_{L^6}dt
\leq C\frac{\rho_\infty^2}{\sqrt{\theta_\infty}}\frac{\sqrt{\theta_\infty}}{\rho_\infty^2}\varepsilon^{5/3}
\leq C\varepsilon^{5/3}.
\end{align}
Next, \eqref{p4} and \eqref{x1} give
\begin{align}
\frac{\rho_\infty^2}{\theta_\infty^{5/2}}\int_0^T\sigma^2\|\nabla u\|_{L^2}^2\|\nabla u\|_{L^6}^2\|\nabla\tau\|_{L^2}^2dt& \leq\frac{C\rho_\infty^2}{\theta_\infty^{5/2}}
\sup_{0\leq t\leq T}\left(\sigma\|\nabla u\|_{L^2}^2\|\nabla u\|_{L^6}^2\right)\int_0^T\|\nabla\tau\|_{L^2}^2\,dt\notag\\
& \leq\frac{C\rho_\infty^2}{\theta_\infty^{5/2}}	\big(\theta_\infty^2\varepsilon^{4/3}\big)\frac{\varepsilon\sqrt{\theta_\infty}}{\rho_\infty^2}
\leq C\varepsilon^{7/3}.\label{v8}
\end{align}
For the terms containing $\|\nabla u\|_{L^4}^4$, we deduce from \eqref{m5}, \eqref{p3}, and
\eqref{p5} that
\begin{gather}
\frac{1}{\theta_\infty^{5/2}}\int_0^T\sigma^2\|\nabla u\|_{L^2}\|\nabla u\|_{L^6}\|\nabla u\|_{L^4}^4\,dt \leq\frac{1}{\theta_\infty^{5/2}}
\sup_{0\leq t\leq T}\left(\sigma\|\nabla u\|_{L^2}\|\nabla u\|_{L^6}\right)
\int_0^T\sigma\|\nabla u\|_{L^4}^4\,dt\leq C\varepsilon^{5/3},\label{v88}\\
\frac{1}{\theta_\infty^{5/2}}\int_0^T\sigma^2\|p\|_{L^3}^2\|\nabla u\|_{L^4}^4\,dt \leq\frac{1}{\theta_\infty^{5/2}}\sup_{0\leq t\leq T}\left(\sigma\|p\|_{L^3}^2\right)
\int_0^T\sigma\|\nabla u\|_{L^4}^4\,dt\leq C\varepsilon^{5/3}.\label{v9}
\end{gather}
For the last term in \eqref{p7}, one derives from \eqref{p6} and \eqref{v3} that
\begin{align}
\frac{1}{\theta_\infty^{5/2}}\int_0^T\sigma^2\|\nabla u\|_{L^2}^2\|\nabla u\|_{L^6}^4\,dt
& \leq\frac{1}{\theta_\infty^{5/2}}\sup_{0\leq t\leq T}\left(\sigma\|\nabla u\|_{L^6}^2\right)
\int_0^T\sigma\|\nabla u\|_{L^2}^2\|\nabla u\|_{L^6}^2\,dt\notag\\[1mm]
& \leq\frac{C}{\theta_\infty^{5/2}}
\big(\rho_\infty\theta_\infty^{3/2}\varepsilon^{1/3}\big)
\frac{\theta_\infty}{\rho_\infty}\varepsilon^{4/3}\leq C\varepsilon^{5/3}.\label{v10}
\end{align}
Combining the estimates for $S_1,\ldots,S_6$ with \eqref{v5}--\eqref{v10}, we find that
\begin{align}
\frac{1}{\theta_\infty^{5/2}}\int_0^T\sigma^2\sum_{i=1}^6|S_i^{\prime}|\,dt \leq C\big(\varepsilon+\varepsilon^{5/3}+\varepsilon^{7/3}+\varepsilon^3\big)\leq C \varepsilon.\label{v11}
\end{align}
Since $\sigma'\leq P_\infty/\nu$, \eqref{m5} implies
\begin{align}
\frac{C_v}{\theta_\infty^{5/2}}\int_0^T\sigma\sigma'\|\sqrt\rho \dot\theta\|_{L^2}^2\,dt
\leq\frac{C_v P_\infty}{\nu\theta_\infty^{5/2}}\int_0^T\sigma\|\sqrt\rho \dot\theta\|_{L^2}^2\,dt \leq C\frac{\rho_\infty\theta_\infty}{\theta_\infty^{5/2}}
\frac{\varepsilon\theta_\infty^{3/2}}{\rho_\infty}\leq C\varepsilon.\label{v12}
\end{align}
We integrate \eqref{v4} over $(0,T)$ and apply \eqref{v11} and \eqref{v12} to obtain \eqref{v1}.
	
Multiplying \eqref{mm12} by $\sigma^2$ gives
\begin{align}
\sigma^2\|\nabla^2\tau\|_{L^2}^2
\leq C\big(\rho_\infty\sigma^2\|\sqrt\rho \dot\theta\|_{L^2}^2+P_\infty^2\sigma^2\|\nabla u\|_{L^2}^2+\sigma^2\|\nabla u\|_{L^4}^4 +\rho_\infty^2\sigma^2\|\nabla u\|_{L^2}\|\nabla u\|_{L^6}\|\nabla\tau\|_{L^2}^2\big).\label{v13}
\end{align}
For the first two terms on the right-hand side of \eqref{x1}, one derives from \eqref{v1} and \eqref{v13} that
\begin{align*}
\rho_\infty\sup_{0\leq t\leq T}\sigma^2\|\sqrt\rho \dot\theta\|_{L^2}^2
		\leq C\rho_\infty\theta_\infty^{5/2}\varepsilon,\quad
		P_\infty^2\sup_{0\leq t\leq T}\sigma^2\|\nabla u\|_{L^2}^2
		\leq CP_\infty^2\frac{\varepsilon\sqrt{\theta_\infty}}{\rho_\infty}
		\leq C\rho_\infty\theta_\infty^{5/2}\varepsilon.
	\end{align*}
	By interpolation inequality, \eqref{x1}, and \eqref{p7},
	\begin{align*}
		\sup_{0\leq t\leq T}\sigma^2\|\nabla u\|_{L^4}^4
		&\leq \sup_{0\leq t\leq T}\|\nabla u\|_{L^2}\bigg(\sup_{0\leq t\leq T}\sigma\|\nabla u\|_{L^6}^2\bigg)^{3/2}\\
		&\leq C\left(\frac{\varepsilon\sqrt{\theta_\infty}}{\rho_\infty}\right)^{1/2}
\big(\rho_\infty\theta_\infty^{3/2}\varepsilon^{1/3}\big)^{3/2}
		\leq C\rho_\infty\theta_\infty^{5/2}\varepsilon.
	\end{align*}
For the last term in \eqref{v13}, it follows from \eqref{m5} and \eqref{p5} that
\begin{align*}
\rho_\infty^2\sup_{0\leq t\leq T}\left(\sigma^2\|\nabla u\|_{L^2}\|\nabla u\|_{L^6}\|\nabla\tau\|_{L^2}^2\right)
& \leq\rho_\infty^2\sup_{0\leq t\leq T}\left(\sigma\|\nabla\tau\|_{L^2}^2\right)
\sup_{0\leq t\leq T}\left(\sigma\|\nabla u\|_{L^2}\|\nabla u\|_{L^6}\right)\\[1mm]
& \leq C\rho_\infty^2\frac{\varepsilon\theta_\infty^{3/2}}{\rho_\infty}
\big(\theta_\infty\varepsilon^{2/3}\big)\leq C\rho_\infty\theta_\infty^{5/2}\varepsilon^{5/3}.
\end{align*}
Substituting these four bounds into \eqref{v13} proves \eqref{v2}.
\end{proof}

\section{Proof of Theorem \ref{th1}}\label{sec5}

We now combine the low-order estimates of Section \ref{sec3} with the time-weighted estimates of Section \ref{sec4} to close the bootstrap argument in Proposition \ref{boot}. The key step is to
improve the upper bound on the density by applying Zlotnik's inequality.

\subsection{Proof of Proposition \ref{boot}}\label{pr}

It follows from \eqref{300} that
\begin{align}\label{399}
	\sup_{0\leq t\leq T}
	\frac{\rho_\infty}{\sqrt{\theta_\infty}}
	\left(\|\nabla u\|_{L^2}^2+P_\infty\mathcal H\right)
	\leq C\mathcal S_0.
\end{align}
Choose $\varepsilon_0\leq\varepsilon_1/(2C)$. Then
\begin{align*}
\sup_{0\leq t\leq T}
\frac{\rho_\infty}{\sqrt{\theta_\infty}}
\left(\|\nabla u\|_{L^2}^2+P_\infty\mathcal H\right)
\leq\frac{\varepsilon_1}{2},
\end{align*}
which proves the second bound in \eqref{cp}$_{2}$.
It remains to improve the upper bound on the density.

The Gagliardo--Nirenberg inequality, \eqref{eqh}, and \eqref{eqF6} yield
\begin{align}\label{f11}
\|F\|_{L^\infty}\leq C\|F\|_{L^6}^{1/2}\|\nabla F\|_{L^6}^{1/2}
\leq C\rho_\infty^{3/4}\|\sqrt\rho \dot u\|_{L^2}^{1/2}\|\nabla\dot u\|_{L^2}^{1/2}.
\end{align}
Recall that
\begin{align*}
\sigma(t)=\min\left\{1,\frac{t}{t_*}\right\},\quad t_*=\frac{\nu}{P_\infty}.
\end{align*}
Set $T_0\triangleq\min\{t_*,T\}$. Then
\begin{align*}
\int_0^{T_0}\sigma^{-1/2}\,dt=t_*^{1/2}\int_0^{T_0}t^{-1/2}dt=2t_*^{1/2}T_0^{1/2}\leq 2t_*.
\end{align*}
Applying H\"older's inequality to \eqref{f11} and using
\eqref{300} and \eqref{m5}, we find
\begin{align}
	\int_0^{T_0}\|F\|_{L^\infty}\,dt
	&\leq C\rho_\infty^{3/4}
	\left(\int_0^{T_0}\|\sqrt\rho \dot u\|_{L^2}^2\,dt\right)^{1/4}
	\left(\int_0^{T_0}\sigma\|\nabla\dot u\|_{L^2}^2\,dt\right)^{1/4}
	\left(\int_0^{T_0}\sigma^{-1/2}\,dt\right)^{1/2}\notag\\
	&\leq C\rho_\infty^{3/4}
	\left(\frac{\varepsilon\sqrt{\theta_\infty}}{\rho_\infty}\right)^{1/4}
\big(\varepsilon\theta_\infty^{3/2}\big)^{1/4}t_*^{1/2}
	\leq C\varepsilon^{1/2}.\label{f12}
\end{align}
Similarly, according to Gagliardo--Nirenberg inequality $\|\tau\|_{L^\infty}\leq C\|\nabla\tau\|_{L^2}^{1/2}
\|\nabla^2\tau\|_{L^2}^{1/2}$, together with \eqref{300} and
\eqref{f10}, gives
\begin{align}
\int_0^{T_0}\|\tau\|_{L^\infty}\,dt
&\leq C\left(\int_0^{T_0}\|\nabla\tau\|_{L^2}^2\,dt\right)^{1/4}
\left(\int_0^{T_0}\sigma\|\nabla^2\tau\|_{L^2}^2\,dt\right)^{1/4}
\left(\int_0^{T_0}\sigma^{-1/2}\,dt\right)^{1/2}\notag\\
&\leq C\left(\frac{\varepsilon\sqrt{\theta_\infty}}{\rho_\infty^2}\right)^{1/4}
\big(\varepsilon\theta_\infty^{3/2}\big)^{1/4}t_*^{1/2}
	\leq\frac{C\varepsilon^{1/2}}{\rho_\infty}.\label{f13}
\end{align}
Multiplying \eqref{f12} and \eqref{f13} by $1/\nu$ and
$2R\bar\rho/\nu$, respectively, and adding the resulting inequalities,
we obtain
\begin{align}\label{f14}
	\frac1\nu\int_0^{T_0}
	\left(\|F\|_{L^\infty}+2R\bar\rho\|\tau\|_{L^\infty}\right)\,dt
	\leq C\varepsilon^{1/2}.
\end{align}

On $(T_0,T)$, we have $\sigma=1$ if this interval is nonempty.
Applying the Cauchy--Schwarz inequality and using \eqref{300},
\eqref{m5}, \eqref{f10}, and \eqref{f11}, we deduce that
\begin{gather*}
\int_{T_0}^T\|F\|_{L^\infty}^2dt\leq C\rho_\infty^{3/2}
\left(\int_{T_0}^T\|\sqrt\rho \dot u\|_{L^2}^2dt\right)^{1/2}
\left(\int_{T_0}^T\|\nabla\dot u\|_{L^2}^2dt\right)^{1/2}
\leq C\rho_\infty\theta_\infty\varepsilon,\\
\int_{T_0}^T\|\tau\|_{L^\infty}^2dt
\leq C\left(\int_{T_0}^T\|\nabla\tau\|_{L^2}^2\,dt\right)^{1/2}
\left(\int_{T_0}^T\|\nabla^2\tau\|_{L^2}^2\,dt\right)^{1/2} \leq\frac{C\theta_\infty}{\rho_\infty}\varepsilon.
\end{gather*}
Consequently,
\begin{align}\label{f15}
	\frac{t_*}{\nu^2}\int_{T_0}^T
	\left(\|F\|_{L^\infty}+2R\bar\rho\|\tau\|_{L^\infty}\right)^2\,dt
	\leq C\varepsilon.
\end{align}

Fix $(x,t)\in\mathbb R^3\times[0,T]$ and let
$X\colon[0,T]\to\mathbb R^3$ solve
\begin{align*}
X'(s)=u(X(s),s),\qquad X(t)=x.
\end{align*}
Since $\nu\operatorname{div}u=F+R\theta_\infty(\rho-\rho_\infty)+R\rho\tau$,
the continuity equation gives
\begin{align*}
	\frac{d}{ds}\rho(X(s),s)
	=-\frac{R\theta_\infty}{\nu}\rho(X(s),s)
	\left(\rho(X(s),s)-\rho_\infty\right) -\frac{\rho(X(s),s)}{\nu}(F+R\rho\tau)(X(s),s),
\end{align*}
which can be rewritten as
\begin{align*}
y'(s)=g(y(s))+\beta'(s),
\end{align*}
where
\begin{align*}
	y(s) \triangleq\rho(X(s),s),\quad
	g(y)\triangleq-\frac{R\theta_\infty}{\nu}y(y-\rho_\infty),\quad
	\beta(s) \triangleq-\frac1\nu\int_0^s
	\rho(X(\xi),\xi)(F+R\rho\tau)(X(\xi),\xi)\,d\xi.
\end{align*}
Clearly, $g(y)\to-\infty$ as $y\to+\infty$.

For any $0\leq t_1<t_2\leq T$, the density bound in \eqref{cp1} implies
\begin{align}
\beta(t_2)-\beta(t_1)&\leq\frac1\nu\int_{t_1}^{t_2}
y(s)\left(|F(X(s),s)|+Ry(s)|\tau(X(s),s)|\right)ds\notag\\
&\leq\frac{2\bar\rho}{\nu}\int_{t_1}^{t_2}
\left(\|F\|_{L^\infty}+2R\bar\rho\|\tau\|_{L^\infty}\right)ds.\label{f16}
\end{align}
We estimate the contributions from $[0,T_0]$ and $[T_0,T]$ in
\eqref{f16} using \eqref{f14} and \eqref{f15}, respectively.
The Cauchy--Schwarz and Young inequalities give
\begin{align*}
	&\frac{2\bar\rho}{\nu}\int_{t_1}^{t_2}
	\left(\|F\|_{L^\infty}+2R\bar\rho\|\tau\|_{L^\infty}\right)\,ds\\
	&\leq\frac{2\bar\rho}{\nu}\int_0^{T_0}
	\left(\|F\|_{L^\infty}+2R\bar\rho\|\tau\|_{L^\infty}\right)\,ds +\frac{2\bar\rho}{\nu}\int_{[t_1,t_2]\cap[T_0,T]}
	\left(\|F\|_{L^\infty}+2R\bar\rho\|\tau\|_{L^\infty}\right)\,ds\\
	&\leq C\bar\rho\varepsilon^{1/2}
	+2\bar\rho(t_2-t_1)^{1/2}
	\left[\frac1{\nu^2}\int_{T_0}^T
	\left(\|F\|_{L^\infty}+2R\bar\rho\|\tau\|_{L^\infty}\right)^2\,ds\right]^{1/2}\\
	&\leq C\bar\rho\varepsilon^{1/2}
	+2\bar\rho(C\varepsilon)^{1/2}
	\left(\frac{t_2-t_1}{t_*}\right)^{1/2}\\
	&\leq C\bar\rho\varepsilon^{1/2}+4C\rho_\infty\varepsilon
	+\frac{\bar\rho^2}{4\rho_\infty t_*}(t_2-t_1),
\end{align*}
which combined with \eqref{f16} shows
\begin{align}\label{f17}
\beta(t_2)-\beta(t_1)\leq N_0+N_1(t_2-t_1),
\end{align}
where
\begin{align}\label{f18}
	N_0\triangleq C\bar\rho\varepsilon^{1/2}+4C\rho_\infty\varepsilon,\quad
	N_1\triangleq\frac{\bar\rho^2P_\infty}{4\rho_\infty\nu}
	=\frac{R\theta_\infty\bar\rho^2}{4\nu}.
\end{align}

Since $\rho_\infty\leq\bar\rho$, we have, for every $y\geq\frac54\bar\rho$,
\begin{align*}
g(y)=-\frac{R\theta_\infty}{\nu}y(y-\rho_\infty)
\leq-\frac{R\theta_\infty}{\nu}y(y-\bar\rho)
\leq-\frac{5R\theta_\infty\bar\rho^2}{16\nu}
\leq-\frac{R\theta_\infty\bar\rho^2}{4\nu}=-N_1.
\end{align*}
Thus, we may take $\bar\zeta=\frac54\bar\rho$ in
Lemma \ref{lemz}. By \eqref{f18},
\begin{align*}
N_0=\bar\rho\left(C\varepsilon^{1/2}+4CM_\rho^{-1}\varepsilon\right)
\leq\frac14\bar\rho,
\end{align*}
provided that $\varepsilon_0$ is sufficiently small.
Applying Zlotnik's inequality to \eqref{f17}, we conclude that
\begin{align*}
\rho(x,t)\leq\max\left\{\|\rho_0\|_{L^\infty},\bar\zeta\right\}+N_0
\leq\max\left\{\bar\rho,\frac54\bar\rho\right\}+\frac14\bar\rho
=\frac32\bar\rho,
\end{align*}
proving \eqref{cp}$_{1}$.\qed

\subsection{Completion of the proof of Theorem \ref{th1}}

In view of \eqref{cp} and \eqref{300}, the continuation argument
used to prove Theorem \ref{th2} in Subsection \ref{proof} applies
here as well. We omit the details.

\section{Proof of Theorem \ref{th2}}\label{sec6}

The smallness threshold $\varepsilon_0$ in Theorem \ref{th1} depends on
$M_\rho=\bar\rho/\rho_\infty$. We now show that the threshold for
$\mathcal S_0^*$ can be chosen independently of $M_\rho$.
Unless otherwise specified, the positive constants $c$ and $C$ in
this section depend only on $R$, $C_v$, $\mu$, $\lambda$, and $\kappa$.

Set
\begin{align*}
	t_{\bar\rho}\triangleq\frac{\nu}{P_*},\qquad
	\sigma_*(t)=\min\left\{1,\frac{P_*t}{\nu}\right\}.
\end{align*}
Recall that
\begin{align*}
P_*= R\bar\rho\theta_\infty,\qquad	\mathcal S_0^*=\frac{\bar\rho}{\sqrt{\theta_\infty}}
	\left[\|\nabla u_0\|_{L^2}^2+P_*\mathcal H(0)\right].
\end{align*}

As in Section \ref{sec3}, let $(\rho,u,\theta)$ be a strong solution
of \eqref{1}--\eqref{3} on $\mathbb R^3\times[0,T]$.

\begin{proposition}[Bootstrap argument]\label{boot1}
	There exist constants $0<\varepsilon_0^*\leq\varepsilon_*$,
	depending only on the physical coefficients.
	Suppose that $\mathcal S_0^*\leq\varepsilon_0^*<1$ and that
	\begin{align}\label{ccp1}
		0\leq\rho(x,t)\leq2\bar\rho,\qquad
		\sup_{0\leq t\leq T}\frac{\bar\rho}{\sqrt{\theta_\infty}}
		\left(\|\nabla u\|_{L^2}^2+P_*\mathcal H\right)
		\leq\varepsilon_*
	\end{align}
	for all $(x,t)\in\mathbb R^3\times[0,T]$. Then
	\begin{align}\label{ccp11}
		0\leq\rho(x,t)\leq\frac32\bar\rho,\qquad
		\sup_{0\leq t\leq T}\frac{\bar\rho}{\sqrt{\theta_\infty}}
		\left(\|\nabla u\|_{L^2}^2+P_*\mathcal H\right)
		\leq\frac{\varepsilon_*}{2}.
	\end{align}
\end{proposition}

We prove Proposition \ref{boot1} in
Subsections \ref{subsca}--\ref{submi}.

\subsection{Low-order estimates}\label{subsca}

Under \eqref{ccp1} and the assumption $P_\infty\leq P_*$,
arguing as in Lemma \ref{l1}, we obtain the following estimates
\begin{gather}
\|p\|_{L^2}^2\leq CP_*\mathcal H(t),\label{70}\\
\|p\|_{L^3}^2\leq C\big(\theta_\infty^2\bar\rho^{2/3}\|r\|_{L^2}^{4/3}
+\bar\rho^{3/2}\|\sqrt\rho \tau\|_{L^2}\|\nabla\tau\|_{L^2}\big),\label{71}\\
\|\nabla u\|_{L^6}\leq C\big(\bar\rho^{1/2}\|\sqrt\rho \dot u\|_{L^2}
+\bar\rho\|\nabla\tau\|_{L^2}+\theta_\infty\bar\rho^{2/3}\|r\|_{L^2}^{1/3}\big).\label{72}
\end{gather}
The definition of $\mathcal H$, together with \eqref{eq1} and \eqref{ccp1}, implies
\begin{align}\label{73}
\begin{cases}
\|\nabla u\|_{L^{2}}^2 \leq\frac{\varepsilon_*\sqrt{\theta_\infty}}{\bar\rho},\quad
\|r\|_{L^{2}}^2 \leq\frac{C\varepsilon_*}{\bar\rho\theta_\infty^{3/2}},
\quad\|\sqrt\rho \tau\|_{L^{2}}^2 \leq
\frac{C\varepsilon_*\sqrt{\theta_\infty}}{\bar\rho^2},\\
\theta_\infty\bar\rho^{5/3}\|\nabla u\|_{L^{2}}^3\|r\|_{L^{2}}^{1/3}
\leq C\varepsilon_*^{2/3}P_*\|\nabla u\|_{L^{2}}^2,\quad
\theta_\infty^2\bar\rho^{5/3}\|r\|_{L^{2}}^{4/3}\|\nabla u\|_{L^{2}}^2
\leq C\varepsilon_*^{2/3}P_*\|\nabla u\|_{L^{2}}^2,\\[2mm]
\bar\rho^4\|\nabla u\|_{L^{2}}^4\|\sqrt\rho \tau\|_{L^{2}}^2
\leq C\varepsilon_*^2 P_*\|\nabla u\|_{L^{2}}^2,\quad \bar\rho^3\|\nabla u\|_{L^{2}}^6
\leq C\varepsilon_*^2 P_*\|\nabla u\|_{L^{2}}^2.
\end{cases}
\end{align}
For any $\delta,\eta>0$, Young's inequality and
\eqref{71}--\eqref{73} yield
\begin{align}
	\bar\rho\|\nabla u\|_{L^2}^3\|\nabla u\|_{L^6}
	&\leq C\big(\bar\rho^{3/2}\|\nabla u\|_{L^2}^3\|\sqrt\rho \dot u\|_{L^2}
	+\bar\rho^2\|\nabla u\|_{L^2}^3\|\nabla\tau\|_{L^2} +\theta_\infty\bar\rho^{5/3}\|\nabla u\|_{L^2}^3\|r\|_{L^2}^{1/3}\big)\notag\\
	&\leq\delta\|\sqrt\rho \dot u\|_{L^2}^2
	+\eta\bar\rho\|\nabla\tau\|_{L^2}^2 +C_{\delta,\eta}\big(\varepsilon_*^{2/3}+\varepsilon_*^2\big)
	P_*\|\nabla u\|_{L^2}^2,\label{74}\\[1mm]
	\bar\rho\|\nabla u\|_{L^2}^2\|p\|_{L^3}^2
	&\leq C\theta_\infty^2\bar\rho^{5/3}\|r\|_{L^2}^{4/3}\|\nabla u\|_{L^2}^2 +C\bar\rho^{5/2}\|\nabla u\|_{L^2}^2
	\|\sqrt\rho \tau\|_{L^2}\|\nabla\tau\|_{L^2}\notag\\
	&\leq\eta\bar\rho\|\nabla\tau\|_{L^2}^2
	+C_\eta\big(\varepsilon_*^{2/3}+\varepsilon_*^2\big)
	P_*\|\nabla u\|_{L^2}^2.\label{75}
\end{align}

We estimate $K_1,\ldots,K_5$ in \eqref{46} as in Section \ref{sec3},
keeping the factors of $\bar\rho$ explicit. Using \eqref{43},
\eqref{74}, and \eqref{75}, we obtain
\begin{align*}
	\frac{d}{dt}\mathcal B+\|\sqrt\rho \dot u\|_{L^2}^2
	+\frac{\gamma\mu P_\infty}{\nu}\|\omega\|_{L^2}^2
	&=\int\rho(u\cdot\nabla u)\cdot\dot u\,dx
	-\frac1\nu\int p\,u\cdot\nabla F\,dx
	+\frac{\gamma-1}{\nu}\int pF\operatorname{div}u\,dx\\
	&\quad+\frac{R\kappa}{C_v\nu}\int\nabla F\cdot\nabla\tau\,dx
	-\frac{R}{C_v\nu}\int FQ(\nabla u)\,dx\\
	&\leq\frac18\|\sqrt\rho \dot u\|_{L^2}^2
	+C\left(\bar\rho\|\nabla u\|_{L^2}^3\|\nabla u\|_{L^6}
	+\bar\rho\|\nabla u\|_{L^2}^2\|p\|_{L^3}^2
	+\bar\rho\|\nabla\tau\|_{L^2}^2\right)\\
	&\leq\frac14\|\sqrt\rho \dot u\|_{L^2}^2
	+C\bar\rho\|\nabla\tau\|_{L^2}^2
	+C\left(\varepsilon_*^{2/3}+\varepsilon_*^2\right)
	P_*\|\nabla u\|_{L^2}^2.
\end{align*}
Hence, for some constant $C_B>0$ depending only on the physical coefficients,
\begin{align}\label{76}
	\frac{d}{dt}\mathcal B+\frac34\|\sqrt\rho \dot u\|_{L^2}^2
	\leq C_B\bar\rho\|\nabla\tau\|_{L^2}^2
	+C\left(\varepsilon_*^{2/3}+\varepsilon_*^2\right)
	P_*\|\nabla u\|_{L^2}^2.
\end{align}

Let $L_*\geq1$ be a constant to be fixed below.
By interpolation, Young's inequality, \eqref{73}, and \eqref{74},
\begin{align}
	\frac{L_*RP_*}{\theta_\infty}
	\left|\int\rho\tau^2\operatorname{div}u\,dx\right|
	& \leq C_{L_*}\bar\rho^{7/4}\|\nabla u\|_{L^2}
	\|\sqrt\rho \tau\|_{L^2}^{1/2}\|\nabla\tau\|_{L^2}^{3/2}\notag\\
	&\leq\frac{L_*\kappa P_*}{4\theta_\infty}\|\nabla\tau\|_{L^2}^2
	+C_{L_*}\bar\rho^4\|\nabla u\|_{L^2}^4\|\sqrt\rho \tau\|_{L^2}^2\notag\\
	&\leq\frac{L_*\kappa P_*}{4\theta_\infty}\|\nabla\tau\|_{L^2}^2
	+C_{L_*}\varepsilon_*^2P_*\|\nabla u\|_{L^2}^2,\label{77}\\
	\frac{L_*P_*}{\theta_\infty}
	\left|\int Q(\nabla u)\tau\,dx\right|
	& \leq C_{L_*}\bar\rho\|\nabla\tau\|_{L^2}
	\|\nabla u\|_{L^2}^{3/2}\|\nabla u\|_{L^6}^{1/2}\notag\\
	& \leq\frac{L_*\kappa P_*}{8\theta_\infty}\|\nabla\tau\|_{L^2}^2
	+C_{L_*}\bar\rho\|\nabla u\|_{L^2}^3\|\nabla u\|_{L^6}\notag\\
	& \leq\frac14\|\sqrt\rho \dot u\|_{L^2}^2
	+\frac{L_*\kappa P_*}{4\theta_\infty}\|\nabla\tau\|_{L^2}^2
	+C_{L_*}\big(\varepsilon_*^{2/3}+\varepsilon_*^2\big)
	P_*\|\nabla u\|_{L^2}^2.\label{78}
\end{align}
Multiplying \eqref{38} by $L_*P_*$, adding the result to \eqref{76},
and applying \eqref{77} and \eqref{78}, we find
\begin{align*}
\frac{d}{dt}\left(\mathcal B+L_*P_*\mathcal H\right)
+\frac12\|\sqrt\rho \dot u\|_{L^2}^2+L_*\mu P_*\|\nabla u\|_{L^2}^2
+\left(\frac{L_*\kappa R}{2}-C_B\right)\bar\rho\|\nabla\tau\|_{L^2}^2 \leq C_{L_*}\big(\varepsilon_*^{2/3}+\varepsilon_*^2\big)P_*\|\nabla u\|_{L^2}^2.
\end{align*}
First choose $L_*$ large enough that
$L_*\kappa R/2-C_B\geq L_*\kappa R/4$.
With $L_*$ fixed, take $\varepsilon_*$ sufficiently small that
\begin{align*}
	C_{L_*}(\varepsilon_*^{2/3}+\varepsilon_*^2)\leq \frac{L_*\mu}{2}.
\end{align*}
It follows that
\begin{align}\label{79}
	\frac{d}{dt}\left(\mathcal B+L_*P_*\mathcal H\right)
	+c\|\sqrt\rho \dot u\|_{L^2}^2
	+cP_*\left(\|\nabla u\|_{L^2}^2
	+\theta_\infty^{-1}\|\nabla\tau\|_{L^2}^2\right)\leq0.
\end{align}
Since $P_\infty\leq P_*$ and $\nu\operatorname{div}u=F+p$,
\eqref{70} and  \eqref{eqh} give
\begin{align}\label{80}
	c\left(\|\nabla u\|_{L^2}^2+P_*\mathcal H\right)
	\leq\mathcal B+L_*P_*\mathcal H
	\leq C\left(\|\nabla u\|_{L^2}^2+P_*\mathcal H\right).
\end{align}
Integrating \eqref{79} over $(0,T)$, we obtain
\begin{align}\label{81}
	\sup_{0\leq t\leq T}\left( \|\nabla u\|_{L^2}^2+P_*\mathcal H \right)
	+\int_0^T\|\sqrt\rho \dot u\|_{L^2}^2\,dt+P_*\int_0^T\left(\|\nabla u\|_{L^2}^2
	+\theta_\infty^{-1}\|\nabla\tau\|_{L^2}^2\right)\,dt
	\leq C\frac{\sqrt{\theta_\infty}}{\bar\rho}\mathcal S_0^*.
\end{align}
Choose $\varepsilon_0^*$ so that $\varepsilon_0^*\leq\frac{\varepsilon_*}{2C}$.
Since $\mathcal S_0^*\leq\varepsilon_0^*$, we have
\begin{align*}
\sup_{0\leq t\leq T}\frac{\bar\rho}{\sqrt{\theta_\infty}}
\left(\|\nabla u(t)\|_{L^2}^2+P_*\mathcal H(t)\right)\leq\frac{\varepsilon_*}{2},
\end{align*}
which proves \eqref{ccp11}$_{2}$. \hfill$\square$

For the time-weighted estimates below, set
\begin{align*}
	\mathfrak A_*(T)
	\triangleq\frac1{\theta_\infty^{3/2}}
	\left(\sup_{0\leq t\leq T}\sigma_*\|\sqrt\rho \dot u\|_{L^2}^2
	+\int_0^T\sigma_*\|\nabla\dot u\|_{L^2}^2\,dt\right) +\frac{\bar\rho}{\theta_\infty^{3/2}}
	\left(\sup_{0\leq t\leq T}\sigma_*\|\nabla\tau\|_{L^2}^2
	+\int_0^T\sigma_*\|\sqrt\rho \dot\theta\|_{L^2}^2\,dt\right).
\end{align*}
Throughout this section, we write $\varepsilon\triangleq\mathcal S_0^*$. By \eqref{eq1} and \eqref{81},
\begin{align}\label{90}
\begin{cases}
\|\nabla u\|_{L^{2}}^2\leq \frac{C\varepsilon\sqrt{\theta_\infty}}{\bar\rho},\quad
\|r\|_{L^{2}}^2\leq\frac{C\varepsilon}{\bar\rho\theta_\infty^{3/2}},\quad
\|\sqrt\rho \tau\|_{L^{2}}^2\leq \frac{C\varepsilon\sqrt{\theta_\infty}}{\bar\rho^2},\\[2mm]
\int_0^T\|\sqrt\rho \dot u\|_{L^{2}}^2 dt
\leq \frac{C\varepsilon\sqrt{\theta_\infty}}{\bar\rho},\quad
\int_0^T\|\nabla u\|_{L^{2}}^2 dt\leq\frac{C\varepsilon}{\bar\rho^2\sqrt{\theta_\infty}},\quad
\int_0^T\|\nabla\tau\|_{L^{2}}^2dt\leq \frac{C\varepsilon\sqrt{\theta_\infty}}{\bar\rho^2}.
\end{cases}
\end{align}

\subsection{First-order time-weighted estimate}

We repeat the arguments leading to \eqref{m77} and \eqref{m12},
using $\rho\leq2\bar\rho$ and $P_\infty\leq P_*$.
For any $\eta>0$, we obtain
\begin{align}
\frac{d}{dt}\|\sqrt\rho \dot u\|_{L^2}^2+\mu\|\nabla\dot u\|_{L^2}^2 \leq C\big(\bar\rho\|\sqrt\rho \dot\theta\|_{L^2}^2+\|\nabla u\|_{L^4}^4+P_*^2\|\nabla u\|_{L^2}^2
+\bar\rho^2\|\nabla u\|_{L^2}\|\nabla u\|_{L^6}\|\nabla\tau\|_{L^2}^2\big)\label{91}
\end{align}
and
\begin{align}
	\frac{d}{dt}\mathcal K_\theta+\frac{C_v}{2}\|\sqrt\rho \dot\theta\|_{L^2}^2
	&\leq\frac{\eta}{\bar\rho}\|\nabla\dot u\|_{L^2}^2
	+C_\eta\big(\bar\rho\theta_\infty^2\|\nabla u\|_{L^2}^2+P_*\|\nabla\tau\|_{L^2}^2+\bar\rho^{-1}\|\nabla u\|_{L^4}^4+P_*\|\nabla u\|_{L^2}^3\|\nabla u\|_{L^6}\notag\\*
	&\quad+\bar\rho\|\nabla u\|_{L^2}\|\nabla u\|_{L^6}\|\nabla\tau\|_{L^2}^2
	+\|\nabla u\|_{L^2}\|\nabla\tau\|_{L^2}\|\nabla u\|_{L^6}^2\big).\label{92}
\end{align}
For $L_2\geq1$, set
\begin{align*}
	\mathcal J_*(t)\triangleq\|\sqrt\rho \dot u\|_{L^2}^2
	+L_2\bar\rho\mathcal K_\theta(t).
\end{align*}
We multiply \eqref{92} by $L_2\bar\rho$ and add the result to \eqref{91}.
First choose $L_2$ large enough to absorb
$C\bar\rho\|\sqrt\rho \dot\theta\|_{L^2}^2$.
With $L_2$ fixed, take $\eta>0$ sufficiently small to absorb
$L_2\eta\|\nabla\dot u\|_{L^2}^2$ and ensure that $L_2\eta\leq1/2$.
This gives
\begin{align}
	\frac{d}{dt}\mathcal J_*+c\|\nabla\dot u\|_{L^2}^2+c\bar\rho\|\sqrt\rho \dot\theta\|_{L^2}^2
	&\leq C\big(P_*^2\|\nabla u\|_{L^2}^2+\bar\rho P_*\|\nabla\tau\|_{L^2}^2
	+\|\nabla u\|_{L^4}^4+\bar\rho P_*\|\nabla u\|_{L^2}^3\|\nabla u\|_{L^6}\notag\\[1mm]
	&\quad+\bar\rho^2\|\nabla u\|_{L^2}\|\nabla u\|_{L^6}\|\nabla\tau\|_{L^2}^2+\bar\rho\|\nabla u\|_{L^2}\|\nabla\tau\|_{L^2}\|\nabla u\|_{L^6}^2\big).\label{93}
\end{align}
Arguing as in \eqref{m13}--\eqref{m16} and using \eqref{72} and
\eqref{90}, we find
\begin{align}
	c\left(\|\sqrt\rho \dot u\|_{L^2}^2+\bar\rho\|\nabla\tau\|_{L^2}^2\right)
	-C\varepsilon^{2/3}P_*\|\nabla u\|_{L^2}^2 \leq\mathcal J_*
	\leq C\big(\|\sqrt\rho \dot u\|_{L^2}^2+\bar\rho\|\nabla\tau\|_{L^2}^2+\varepsilon^{2/3}P_*\|\nabla u\|_{L^2}^2\big).\label{94}
\end{align}

Multiplying \eqref{93} by $\sigma_*/\theta_\infty^{3/2}$
and integrating over $(0,s)$ for $0<s\leq T$, we obtain
\begin{align}
	&\frac{\sigma_*(s)\mathcal J_*(s)}{\theta_\infty^{3/2}}
	+\frac{c}{\theta_\infty^{3/2}}\int_0^s\sigma_*
\big(\|\nabla\dot u\|_{L^2}^2+\bar\rho\|\sqrt\rho \dot\theta\|_{L^2}^2\big)dt\notag\\
	&\leq\frac{1}{\theta_\infty^{3/2}}\int_0^T\sigma_*'|\mathcal J_*|dt
	+\frac{C}{\theta_\infty^{3/2}}\int_0^T\sigma_*\big(
	P_*^2\|\nabla u\|_{L^2}^2+\bar\rho P_*\|\nabla\tau\|_{L^2}^2+\|\nabla u\|_{L^4}^4+\bar\rho P_*\|\nabla u\|_{L^2}^3\|\nabla u\|_{L^6}\notag\\*
	&\quad
	+\bar\rho^2\|\nabla u\|_{L^2}\|\nabla u\|_{L^6}\|\nabla\tau\|_{L^2}^2+\bar\rho\|\nabla u\|_{L^2}\|\nabla\tau\|_{L^2}\|\nabla u\|_{L^6}^2\big)dt.\label{98}
\end{align}
Since $0\leq\sigma_*'\leq P_*/\nu$, \eqref{90}
and \eqref{94} imply
\begin{align}
\frac{1}{\theta_\infty^{3/2}}\int_0^T\sigma_*'|\mathcal J_*|dt
&\leq\frac{CP_*}{\theta_\infty^{3/2}}\left[\int_0^T\|\sqrt\rho \dot u\|_{L^2}^2dt
+\bar\rho\int_0^T\|\nabla\tau\|_{L^2}^2dt+\varepsilon^{2/3}P_*\int_0^T\|\nabla u\|_{L^2}^2dt\right]\notag\\&\leq\frac{CP_*}{\theta_\infty^{3/2}}
\bigg(\frac{\varepsilon\sqrt{\theta_\infty}}{\bar\rho}
+\frac{\varepsilon^{5/3}\sqrt{\theta_\infty}}{\bar\rho}\bigg)\leq C\varepsilon.\label{99}
\end{align}
Moreover, the lower bound in \eqref{94} and \eqref{90} give
\begin{align}\label{100}
\frac{\sigma_*\mathcal J_*}{\theta_\infty^{3/2}}
\geq\frac{c\sigma_*}{\theta_\infty^{3/2}}
\left(\|\sqrt\rho \dot u\|_{L^2}^2+\bar\rho\|\nabla\tau\|_{L^2}^2\right)
-C\varepsilon^{5/3}.
\end{align}
Using \eqref{98}--\eqref{100} and taking the supremum over $0<s\leq T$, we conclude that
\begin{align}\label{z1}
\mathfrak A_*(T)\leq C\varepsilon+\frac{C}{\theta_\infty^{3/2}}\int_0^T\sigma_*\|\nabla u\|_{L^4}^4dt+C\varepsilon^{3/2}\mathfrak A_*(T)^{1/2}.
\end{align}

It remains to bound the integral in \eqref{z1} uniformly in $M_\rho$.
The damping coefficient $P_\infty/\nu$ in \eqref{m19} arises from
testing \eqref{mi} with $4r^3$. To avoid dividing by $P_\infty$,
we introduce
\begin{align}\label{z2}
	\Phi_{\infty,4}(\rho)\triangleq\rho\int_{\rho_\infty}^{\rho}
	\frac{(s-\rho_\infty)^3}{s^2}\,ds\quad(\rho>0),\qquad
	\Phi_{\infty,4}(0)\triangleq\rho_\infty^3.
\end{align}

\begin{lemma}\label{lemfour}
Under the assumption $0\leq\rho\leq2\bar\rho$, it holds that
\begin{gather}\label{z3}
		0\leq\Phi_{\infty,4}(\rho)\leq12\bar\rho^2\Phi_\infty(\rho).
\\ \label{z4}
		\frac{d}{dt}\int\Phi_{\infty,4}(\rho)\,dx
		+\frac{R\theta_\infty}{\nu}\|r\|_{L^4}^4
		=-\frac1\nu\int r^3F\,dx-\frac R\nu\int\rho r^3\tau\,dx.
	\end{gather}
\end{lemma}

\begin{proof}
	Differentiating \eqref{z2} for $\rho>0$ gives
	\begin{align*}
		\rho\Phi_{\infty,4}'(\rho)-\Phi_{\infty,4}(\rho)=r^3,\qquad
		\Phi_{\infty,4}''(\rho)=\frac{3r^2}{\rho}.
	\end{align*}
Since $\Phi_{\infty,4}(\rho_\infty)=\Phi_{\infty,4}'(\rho_\infty)=0$, we have
\begin{align*}
\Phi_{\infty,4}(\rho)=3\int_{\rho_\infty}^{\rho}\frac{(\rho-s)(s-\rho_\infty)^2}{s}ds,
\end{align*}
which implies
\begin{align*}
\lim_{\rho\to0^+}\Phi_{\infty,4}(\rho)=3\int_0^{\rho_\infty}(s-\rho_\infty)^2ds=\rho_\infty^3.
\end{align*}
For $0<\rho\leq2\bar\rho$, the identity $\Phi_\infty''(\rho)=1/\rho$ leads to
\begin{align*}
0\leq\Phi_{\infty,4}''(\rho)=\frac{3(\rho-\rho_\infty)^2}{\rho}\leq12\bar\rho^2\Phi_\infty''(\rho).
\end{align*}	
Taylor's formula with integral remainder yields
\begin{align*}
0\leq\Phi_{\infty,4}(\rho)&=(\rho-\rho_\infty)^2\int_0^1(1-s)
\Phi_{\infty,4}''\left(\rho_\infty+s(\rho-\rho_\infty)\right)\,ds\\
&\leq12\bar\rho^2(\rho-\rho_\infty)^2\int_0^1(1-s)
\Phi_\infty''\left(\rho_\infty+s(\rho-\rho_\infty)\right)\,ds
=12\bar\rho^2\Phi_\infty(\rho).
\end{align*}
By continuity, \eqref{z3} also holds at $\rho=0$.
	
To justify \eqref{z4} in the presence of vacuum, for $\delta>0$, define
\begin{align*}
\Phi_{\infty,4,\delta}(\rho)\triangleq3\int_{\rho_\infty}^{\rho}\frac{(\rho-s)(s-\rho_\infty)^2}{s+\delta}\,ds.
\end{align*}
A direct calculation yields
\begin{gather*}
\Phi_{\infty,4,\delta}(\rho_\infty)=\Phi_{\infty,4,\delta}'(\rho_\infty)=0,\quad
\Phi_{\infty,4,\delta}''(\rho)=\frac{3(\rho-\rho_\infty)^2}{\rho+\delta},\\
\rho\Phi_{\infty,4,\delta}'(\rho)-\Phi_{\infty,4,\delta}(\rho)	=3\int_{\rho_\infty}^{\rho}\frac{s(s-\rho_\infty)^2}{s+\delta}ds,\quad
\left|\rho\Phi_{\infty,4,\delta}'(\rho)-\Phi_{\infty,4,\delta}(\rho)\right|
\leq3\int_{\rho_\infty}^{\rho}(s-\rho_\infty)^2ds=r^3.
\end{gather*}
Moreover,
\begin{align*}
0\leq\Phi_{\infty,4,\delta}(\rho)\leq\Phi_{\infty,4}(\rho)
\leq12\bar\rho^2\Phi_\infty(\rho)\leq\frac{12\bar\rho^2}{\rho_\infty}r^2.
\end{align*}
The continuity equation gives
\begin{align*}
\partial_t\Phi_{\infty,4,\delta}(\rho)+\operatorname{div}\left(u\Phi_{\infty,4,\delta}(\rho)\right)
+\left( \rho\Phi_{\infty,4,\delta}'(\rho)-\Phi_{\infty,4,\delta}(\rho)\right)
\operatorname{div}u=0.
\end{align*}
Integrating over $\mathbb R^3$ and letting $\delta\to0^+$ by dominated convergence, we obtain, in the sense of distributions in time,
\begin{align*}
\frac{d}{dt}\int\Phi_{\infty,4}(\rho)dx=-\int r^3\operatorname{div}u\,dx.
\end{align*}
Substituting $\nu\operatorname{div}u=F+R\theta_\infty r+R\rho\tau$ into this identity proves \eqref{z4}.
\end{proof}

By Young's inequality,
\begin{align*}
\frac1\nu\left|\int r^3F\,dx\right|\leq\frac{R\theta_\infty}{4\nu}\|r\|_{L^4}^4
+\frac{C}{\nu\theta_\infty^3}\|F\|_{L^4}^4,\quad
\frac R\nu\left|\int\rho r^3\tau\,dx\right|
\leq\frac{R\theta_\infty}{4\nu}\|r\|_{L^4}^4
+\frac{C}{\nu\theta_\infty^3}\|\rho\tau\|_{L^4}^4.
\end{align*}
Inserting these bounds into \eqref{z4} yields
\begin{align}\label{z5}
\frac{d}{dt}\int\Phi_{\infty,4}(\rho)dx+\frac{R\theta_\infty}{2\nu}\|r\|_{L^4}^4
\leq\frac{C}{\theta_\infty^3}\left(\|F\|_{L^4}^4+\|\rho\tau\|_{L^4}^4\right).
\end{align}
Furthermore, \eqref{81} and \eqref{z3} imply
\begin{align*}
\sup_{0\leq t\leq T}\int\Phi_{\infty,4}(\rho)dx
\leq\frac{C\varepsilon}{\theta_\infty^{3/2}}.
\end{align*}
Multiplying \eqref{z5} by $2\nu\theta_\infty^{3/2}\sigma_*/R$
and integrating over $(0,T)$, we deduce that
\begin{align}\label{z6}
\theta_\infty^{5/2}\int_0^T\sigma_*\|r\|_{L^4}^4dt
\leq C\varepsilon+\frac{C}{\theta_\infty^{3/2}}\int_0^T\sigma_*
\left(\|F\|_{L^4}^4+\|\rho\tau\|_{L^4}^4\right)dt.
\end{align}

By \eqref{26} and \eqref{81},
\begin{align*}
\sup_{0\leq t\leq T}\left(\|F\|_{L^2}^2+\|\omega\|_{L^2}^2\right)
\leq\frac{C\varepsilon\sqrt{\theta_\infty}}{\bar\rho}.
\end{align*}
It follows from \eqref{eqF6}  and \eqref{90} that
\begin{align}
\int_0^T\sigma_*\left(\|F\|_{L^4}^4+\|\omega\|_{L^4}^4\right)\,dt
&\leq C\bar\rho^{3/2}\sup_{0\leq t\leq T}\left(\|F\|_{L^2}+\|\omega\|_{L^2}\right)
\sup_{0\leq t\leq T}\left(\sqrt{\sigma_*}\|\sqrt\rho \dot u\|_{L^2}\right)
\int_0^T\|\sqrt\rho \dot u\|_{L^2}^2dt\notag\\[1mm]
&\leq C\bar\rho^{3/2}\frac{\varepsilon^{1/2}\theta_\infty^{1/4}}{\bar\rho^{1/2}}
\theta_\infty^{3/4}\mathfrak A_*(T)^{1/2}
\frac{\varepsilon\sqrt{\theta_\infty}}{\bar\rho}
\leq C\theta_\infty^{3/2}\varepsilon^{3/2}\mathfrak A_*(T)^{1/2}.\label{z7}
\end{align}
For the thermal term, we estimate $\rho\tau$ directly to avoid the
dependence on $\rho_\infty^{-1}$ in \eqref{m24}. Indeed,
\begin{align*}
\|\rho\tau\|_{L^4}^4\leq\|\rho\tau\|_{L^2}\|\rho\tau\|_{L^6}^3
\leq C\bar\rho^{7/2}\|\sqrt\rho \tau\|_{L^2}\|\nabla\tau\|_{L^2}^3.
\end{align*}
It follows from \eqref{90} and the definition of $\mathfrak A_*(T)$ that
\begin{align}
\int_0^T\sigma_*\|\rho\tau\|_{L^4}^4dt&\leq C\bar\rho^{7/2}\sup_{0\leq t\leq T}\|\sqrt\rho \tau\|_{L^2}\sup_{0\leq t\leq T}\left(\sqrt{\sigma_*}\|\nabla\tau\|_{L^2}\right)
\int_0^T\|\nabla\tau\|_{L^2}^2dt\notag\\
&\leq C\bar\rho^{7/2}\frac{\varepsilon^{1/2}\theta_\infty^{1/4}}{\bar\rho}
\frac{\theta_\infty^{3/4}}{\bar\rho^{1/2}}\mathfrak A_*(T)^{1/2}
\frac{\varepsilon\sqrt{\theta_\infty}}{\bar\rho^2}
\leq C\theta_\infty^{3/2}\varepsilon^{3/2}\mathfrak A_*(T)^{1/2}.\label{z8}
\end{align}
Substituting \eqref{z7} and \eqref{z8} into \eqref{z6}, we obtain
\begin{align}\label{z9}
\theta_\infty^{5/2}\int_0^T\sigma_*\|r\|_{L^4}^4\,dt
\leq C\varepsilon+C\varepsilon^{3/2}\mathfrak A_*(T)^{1/2}.
\end{align}
Since $p=R\theta_\infty r+R\rho\tau$, the estimate \eqref{eqh} gives
\begin{align*}
\|\nabla u\|_{L^4}^4\leq C\left(\|F\|_{L^4}^4+\|\omega\|_{L^4}^4
+\theta_\infty^4\|r\|_{L^4}^4+\|\rho\tau\|_{L^4}^4\right).
\end{align*}
Hence, by \eqref{z7}--\eqref{z9},
\begin{align}\label{z10}
\frac{1}{\theta_\infty^{3/2}}\int_0^T\sigma_*\|\nabla u\|_{L^4}^4\,dt
\leq C\varepsilon+C\varepsilon^{3/2}\mathfrak A_*(T)^{1/2}.
\end{align}
Combining \eqref{z1} and \eqref{z10} and applying Young's inequality, we find
\begin{align*}
\mathfrak A_*(T)\leq C\varepsilon+C\varepsilon^{3/2}\mathfrak A_*(T)^{1/2}
\leq C\varepsilon+\frac12\mathfrak A_*(T)+C\varepsilon^3.
\end{align*}
Absorbing $\mathfrak A_*(T)/2$ into the left-hand side and using \eqref{z7}--\eqref{z10}, we conclude that
\begin{align}
\mathfrak A_*(T)+\theta_\infty^{5/2}\int_0^T\sigma_*\|r\|_{L^4}^4\,dt+\frac{1}{\theta_\infty^{3/2}}\int_0^T\sigma_*
\left(\|\nabla u\|_{L^4}^4+\|F\|_{L^4}^4+\|\omega\|_{L^4}^4
+\|\rho\tau\|_{L^4}^4\right)dt\leq C\varepsilon.\label{z11}
\end{align}

\subsection{Uniform upper bound on the density}\label{submi}

Repeating the estimates in \eqref{d1} and \eqref{m11} with
$\rho\leq2\bar\rho$,
we obtain
\begin{align}\label{s1}
\|\nabla^2\tau\|_{L^2}^2\leq C\big(\bar\rho\|\sqrt\rho \dot\theta\|_{L^2}^2
+P_*^2\|\nabla u\|_{L^2}^2+\|\nabla u\|_{L^4}^4
+\bar\rho^2\|\nabla u\|_{L^2}\|\nabla u\|_{L^6}\|\nabla\tau\|_{L^2}^2\big).
\end{align}
By \eqref{72}, \eqref{90}, and \eqref{z11},
\begin{align*}
\bar\rho^2\int_0^T\sigma_*\|\nabla u\|_{L^2}\|\nabla u\|_{L^6}\|\nabla\tau\|_{L^2}^2\,dt\leq C\theta_\infty^{3/2}
\big(\varepsilon^{5/3}+\varepsilon^{3/2}\mathfrak A_*(T)^{1/2}\big)
\leq C\theta_\infty^{3/2}\varepsilon^{5/3}.
\end{align*}
Combining this bound with \eqref{81}, \eqref{z11}, and \eqref{s1} gives
\begin{align}\label{yijie}
\int_0^T\sigma_*\|\nabla^2\tau\|_{L^2}^2dt\leq C\theta_\infty^{3/2}\varepsilon.
\end{align}

Set $T_0\triangleq\min\{t_{\bar\rho},T\}$.
As in \eqref{f12} and \eqref{f13}, we apply the Gagliardo--Nirenberg
and H\"older inequalities and use
\eqref{90}, \eqref{z11}, and \eqref{yijie} to find
\begin{align*}
	\int_0^{T_0}\|F\|_{L^\infty}\,dt
	&\leq C\bar\rho^{3/4}
	\left(\int_0^{T_0}\|\sqrt\rho \dot u\|_{L^2}^2\,dt\right)^{1/4}
	\left(\int_0^{T_0}\sigma_*\|\nabla\dot u\|_{L^2}^2\,dt\right)^{1/4}
	t_{\bar\rho}^{1/2}\\
	&\leq C\bar\rho^{3/4}
	\left(\frac{\varepsilon\sqrt{\theta_\infty}}{\bar\rho}\right)^{1/4}
\big(\theta_\infty^{3/2}\varepsilon\big)^{1/4}
	\left(\frac{\nu}{R\bar\rho\theta_\infty}\right)^{1/2}
	\leq C\varepsilon^{1/2},\\[2mm]
	\int_0^{T_0}\|\tau\|_{L^\infty}\,dt
	&\leq C\left(\int_0^{T_0}\|\nabla\tau\|_{L^2}^2\,dt\right)^{1/4}
	\left(\int_0^{T_0}\sigma_*\|\nabla^2\tau\|_{L^2}^2\,dt\right)^{1/4}
	t_{\bar\rho}^{1/2}\\
	&\leq C\left(\frac{\varepsilon\sqrt{\theta_\infty}}{\bar\rho^2}\right)^{1/4}
	\big(\theta_\infty^{3/2}\varepsilon\big)^{1/4}
	\left(\frac{\nu}{R\bar\rho\theta_\infty}\right)^{1/2}
	\leq\frac{C\varepsilon^{1/2}}{\bar\rho}.
\end{align*}
It follows that
\begin{align}\label{s2}
	\frac1\nu\int_0^{T_0}
	\left(\|F\|_{L^\infty}+2R\bar\rho\|\tau\|_{L^\infty}\right)dt
	\leq C\varepsilon^{1/2}.
\end{align}

The Cauchy--Schwarz inequality then yields
\begin{align*}
	&\int_{T_0}^T\|F\|_{L^\infty}^2\,dt
	\leq C\bar\rho^{3/2}
	\left(\int_{T_0}^T\|\sqrt\rho \dot u\|_{L^2}^2\,dt\right)^{1/2}
	\left(\int_{T_0}^T\|\nabla\dot u\|_{L^2}^2\,dt\right)^{1/2} \leq C\bar\rho\theta_\infty\varepsilon,\\
	&\int_{T_0}^T\|\tau\|_{L^\infty}^2\,dt
	\leq C\left(\int_{T_0}^T\|\nabla\tau\|_{L^2}^2\,dt\right)^{1/2}
	\left(\int_{T_0}^T\|\nabla^2\tau\|_{L^2}^2\,dt\right)^{1/2}\leq\frac{C\theta_\infty}{\bar\rho}\varepsilon.
\end{align*}
Consequently,
\begin{align}\label{s3}
	\frac{t_{\bar\rho}}{\nu^2}\int_{T_0}^T
	\left(\|F\|_{L^\infty}+2R\bar\rho\|\tau\|_{L^\infty}\right)^2dt
	\leq C\varepsilon.
\end{align}
For $0\leq t_1<t_2\leq T$, as that in \eqref{f16}, one has
\begin{align*}
\beta(t_2)-\beta(t_1)\leq\frac{2\bar\rho}{\nu}\int_{t_1}^{t_2}
\left(\|F\|_{L^\infty}+2R\bar\rho\|\tau\|_{L^\infty}\right)ds.
\end{align*}
Estimating the contributions from $[0,T_0]$ and $[T_0,T]$ by \eqref{s2} and \eqref{s3}, respectively, and applying Young's inequality, we obtain
\begin{align*}
\beta(t_2)-\beta(t_1)\leq C\bar\rho\varepsilon^{1/2}
+C\bar\rho\varepsilon^{1/2}\left(\frac{t_2-t_1}{t_{\bar\rho}}\right)^{1/2} \leq\bar\rho\big(C\varepsilon^{1/2}+C\varepsilon\big)+\frac{\bar\rho}{4t_{\bar\rho}}(t_2-t_1).
\end{align*}
Thus, in Lemma \ref{lemz} we may take
\begin{align*}
N_0=\bar\rho\big(C\varepsilon^{1/2}+C\varepsilon\big),\quad 
N_1=\frac{\bar\rho}{4t_{\bar\rho}}=\frac{R\theta_\infty\bar\rho^2}{4\nu}.
\end{align*}
Since $\rho_\infty\leq\bar\rho$, for every $y\geq\frac54\bar\rho$ we have
\begin{align*}
g(y)\leq-\frac{5R\theta_\infty\bar\rho^2}{16\nu}\leq-N_1.
\end{align*}
Choose $\varepsilon_0^*$ sufficiently small so that
\begin{align*}
C(\varepsilon_0^*)^{1/2}+C\varepsilon_0^*\leq\frac14.
\end{align*}
Since $y(0)\leq\bar\rho$ and $N_0\leq\bar\rho/4$, Zlotnik's inequality together with $\bar\zeta=\frac54\bar\rho$ implies
\begin{align*}
\rho(x,t)\leq\max\left\{\bar\rho,\frac54\bar\rho\right\}+N_0\leq\frac32\bar\rho.
\end{align*}
This proves \eqref{ccp11}$_{1}$ and completes the proof of Proposition \ref{boot1}.\qed

\subsection{Second-order time-weighted estimate}

We return to the identity \eqref{550}. Since
$P=R\rho(\theta_\infty+\tau)$ and $\rho\leq2\bar\rho$, we have
\begin{align*}
\|P\nabla u\|_{L^2}\leq C\big(P_*\|\nabla u\|_{L^2}
+\bar\rho\|\nabla\tau\|_{L^2}\|\nabla u\|_{L^2}^{1/2}\|\nabla u\|_{L^6}^{1/2}\big).
\end{align*}
Thus, for any $\delta>0$,
\begin{align}
|S_6|&\leq C\|P\nabla u\|_{L^2}\|\nabla u\|_{L^3}\|\nabla\dot\theta\|_{L^2}\notag\\
&\leq\delta\|\nabla\dot\theta\|_{L^2}^2
+C_\delta\left(P_*^2\|\nabla u\|_{L^2}^3\|\nabla u\|_{L^6}
+\bar\rho^2\|\nabla u\|_{L^2}^2\|\nabla u\|_{L^6}^2\|\nabla\tau\|_{L^2}^2\right).\label{s6}
\end{align}
We estimate $S_1,\ldots,S_5$ as in the proof of Lemma \ref{prop3}. Substituting these bounds and \eqref{s6} into \eqref{550} and choosing $\delta$ sufficiently small, we obtain
\begin{align}
\frac{d}{dt}\|\sqrt\rho \dot\theta\|_{L^2}^2
	+c\|\nabla\dot\theta\|_{L^2}^2
	&\leq C\left(\theta_\infty+\|\nabla u\|_{L^2}\|\nabla u\|_{L^6}
	+\|p\|_{L^3}^2\right)\|\nabla\dot u\|_{L^2}^2\notag\\
	&\quad+C\left(P_*+\bar\rho\|\nabla u\|_{L^2}\|\nabla u\|_{L^6}
	+\bar\rho^3\|\nabla u\|_{L^2}^4\right)\|\sqrt\rho \dot\theta\|_{L^2}^2\notag\\[1mm]
	&\quad+C\left(P_*^2\|\nabla u\|_{L^2}^3\|\nabla u\|_{L^6}
	+\bar\rho^2\|\nabla u\|_{L^2}^2\|\nabla u\|_{L^6}^2\|\nabla\tau\|_{L^2}^2\right)\notag\\[1mm]
	&\quad+C\left(\|\nabla u\|_{L^2}\|\nabla u\|_{L^6}\|\nabla u\|_{L^4}^4
	+\|\nabla u\|_{L^2}^2\|\nabla u\|_{L^6}^4\right).\label{s7}
\end{align}

By \eqref{71}, \eqref{72}, \eqref{90}, and \eqref{z11}, one finds
\begin{gather*}
\frac{P_*^2}{\theta_\infty^{5/2}}\int_0^T\sigma_*^2
\|\nabla u\|_{L^2}^3\|\nabla u\|_{L^6}dt\leq\frac{CP_*^2}{\theta_\infty^{5/2}}
\frac{\sqrt{\theta_\infty}}{\bar\rho^2}\varepsilon^{5/3}\leq C\varepsilon^{5/3},\\
\frac{2}{\theta_\infty^{5/2}}\int_0^T\sigma_*\sigma_*'
\|\sqrt\rho \dot\theta\|_{L^2}^2dt
\leq\frac{2P_*}{\nu\theta_\infty^{5/2}}
\int_0^T\sigma_*\|\sqrt\rho \dot\theta\|_{L^2}^2dt\leq C\varepsilon,\\
\frac{1}{\theta_\infty^{5/2}}\int_0^T\sigma_*^2
\left(\theta_\infty+\|\nabla u\|_{L^2}\|\nabla u\|_{L^6}
+\|p\|_{L^3}^2\right)\|\nabla\dot u\|_{L^2}^2dt\leq C\varepsilon,\\
\frac{1}{\theta_\infty^{5/2}}\int_0^T\sigma_*^2
\|\nabla u\|_{L^2}^2\|\nabla u\|_{L^6}^4dt
\leq\frac{C}{\theta_\infty^{5/2}}
\big(\bar\rho\theta_\infty^{3/2}\varepsilon^{1/3}\big)
\frac{\theta_\infty}{\bar\rho}\varepsilon^{4/3}
\leq C\varepsilon^{5/3},\\
\frac{1}{\theta_\infty^{5/2}}\int_0^T\sigma_*^2
\left(P_*+\bar\rho\|\nabla u\|_{L^2}\|\nabla u\|_{L^6}
+\bar\rho^3\|\nabla u\|_{L^2}^4\right)\|\sqrt\rho \dot\theta\|_{L^2}^2dt
\leq C\varepsilon,\\
\frac{\bar\rho^2}{\theta_\infty^{5/2}}\int_0^T\sigma_*^2
\|\nabla u\|_{L^2}^2\|\nabla u\|_{L^6}^2\|\nabla\tau\|_{L^2}^2dt
\leq\frac{C\bar\rho^2}{\theta_\infty^{5/2}}
\big(\theta_\infty^2\varepsilon^{4/3}\big)
\frac{\varepsilon\sqrt{\theta_\infty}}{\bar\rho^2}\leq C\varepsilon^{7/3},\\
\frac{1}{\theta_\infty^{5/2}}\int_0^T\sigma_*^2
\|\nabla u\|_{L^2}\|\nabla u\|_{L^6}\|\nabla u\|_{L^4}^4dt
\leq\frac{C}{\theta_\infty^{5/2}}
\big(\theta_\infty\varepsilon^{2/3}\big)\big(\theta_\infty^{3/2}\varepsilon\big)
\leq C\varepsilon^{5/3}.
\end{gather*}
Multiplying \eqref{s7} by $\sigma_*^2/\theta_\infty^{5/2}$, integrating over $(0,T)$, and using these seven bounds, we deduce that
\begin{align}\label{s8}
\frac{1}{\theta_\infty^{5/2}}\bigg(\sup_{0\leq t\leq T}\sigma_*^2\|\sqrt\rho \dot\theta\|_{L^2}^2
+\int_0^T\sigma_*^2\|\nabla\dot\theta\|_{L^2}^2dt\bigg)\leq C\varepsilon.
\end{align}
After multiplying \eqref{s1} by $\sigma_*^2$, we apply \eqref{72},
\eqref{90}, \eqref{z11}, and \eqref{s8} to obtain
\begin{gather*}
	\bar\rho\sup_{0\leq t\leq T}\sigma_*^2\|\sqrt\rho \dot\theta\|_{L^2}^2
	\leq C\bar\rho\theta_\infty^{5/2}\varepsilon,\quad
	P_*^2\sup_{0\leq t\leq T}\sigma_*^2\|\nabla u\|_{L^2}^2
	\leq CP_*^2\frac{\varepsilon\sqrt{\theta_\infty}}{\bar\rho}
	\leq C\bar\rho\theta_\infty^{5/2}\varepsilon,\\
	\sup_{0\leq t\leq T}\sigma_*^2\|\nabla u\|_{L^4}^4
	\leq C\bar\rho\theta_\infty^{5/2}\varepsilon,\quad
	\bar\rho^2\sup_{0\leq t\leq T}\left(
	\sigma_*^2\|\nabla u\|_{L^2}\|\nabla u\|_{L^6}\|\nabla\tau\|_{L^2}^2\right)
	\leq C\bar\rho\theta_\infty^{5/2}\varepsilon^{5/3}.
\end{gather*}
Consequently,
\begin{align}\label{s9}
	\sup_{0\leq t\leq T}\sigma_*^2\|\nabla^2\tau\|_{L^2}^2
	\leq C\bar\rho\theta_\infty^{5/2}\varepsilon.
\end{align}

The Gagliardo--Nirenberg inequality and the time-weighted estimates
\eqref{z11} and \eqref{s9} yield
\begin{align}\label{xu}
\sup_{0\leq t\leq T}\sigma_*^{3/4}\|\tau\|_{L^\infty}
&\leq C\bigg(\sup_{0\leq t\leq T}\sigma_*\|\nabla\tau\|_{L^2}^2\bigg)^{1/4}
\bigg(\sup_{0\leq t\leq T}\sigma_*^2\|\nabla^2\tau\|_{L^2}^2\bigg)^{1/4}\notag\\
&\leq C\bigg(\frac{\theta_\infty^{3/2}}{\bar\rho}\mathcal S_0^*\bigg)^{1/4}
\big(\bar\rho\theta_\infty^{5/2}\mathcal S_0^*\big)^{1/4}\notag\\
&=C\theta_\infty(\mathcal S_0^*)^{1/2}.
\end{align}
Thus, for $T\geq t_{\bar\rho}$,
\begin{align*}
	\sup_{t_{\bar\rho}\leq t\leq T}
	\frac{\|\theta(t)-\theta_\infty\|_{L^\infty}}{\theta_\infty}
	\leq C(\mathcal S_0^*)^{1/2}.
\end{align*}
In particular, the temperature remains uniformly close to its far-field
value after the characteristic time $t_{\bar\rho}=\nu/P_*$.
Taking $\varepsilon_0^*$ smaller if necessary so that
$C(\varepsilon_0^*)^{1/2}\leq1/2$, we have
\begin{align*}
	\frac{\theta_\infty}{2}\leq\theta(x,t)\leq\frac{3\theta_\infty}{2},
	\qquad (x,t)\in\mathbb R^3\times[t_{\bar\rho},T].
\end{align*}

\begin{remark}
	The upper bound on the density requires only the low-order estimate
	\eqref{81} and the first-order time-weighted estimate \eqref{z11}.
	We use the second-order estimates \eqref{s8} and \eqref{s9} to quantify
	the deviation of the temperature from its far-field value and to study
	the large-time behavior of the solution. The initial temperature may
	have arbitrarily large pointwise oscillations.
\end{remark}

\subsection{Large-time behavior}\label{secl}

We now study the large-time behavior of the global strong solution
whose existence is established in Subsection \ref{proof}.
In this subsection, $C$ may also depend on $\bar\rho$, $\rho_\infty$,
and $\theta_\infty$, but remains independent of time.
Since $\sigma_*(t)=1$ for $t\geq t_{\bar\rho}$, it follows from
\eqref{81}, \eqref{90}, \eqref{z11}, \eqref{s8}, and \eqref{s9} that
\begin{gather}
	\sup_{t\geq t_{\bar\rho}}\big(
	\|r\|_{L^2}^2+\|\nabla u\|_{L^2}^2+\|\sqrt\rho\,u\|_{L^2}^2
	+\|\sqrt\rho \tau\|_{L^2}^2+\|\sqrt\rho \dot u\|_{L^2}^2 +\|\nabla\tau\|_{L^2}^2+\|\sqrt\rho \dot\theta\|_{L^2}^2
	+\|\nabla^2\tau\|_{L^2}^2\big)\leq C,\label{l3}
\\
	\int_{t_{\bar\rho}}^\infty\big(
	\|\nabla u\|_{L^2}^2+\|\nabla\tau\|_{L^2}^2
	+\|\sqrt\rho \dot u\|_{L^2}^2+\|\nabla\dot u\|_{L^2}^2 +\|\sqrt\rho \dot\theta\|_{L^2}^2+\|\nabla\dot\theta\|_{L^2}^2
	+\|\nabla u\|_{L^4}^4+\|r\|_{L^4}^4\big)\,dt\leq C.\label{l4}
\end{gather}
Moreover, \eqref{71}, \eqref{72}, and \eqref{l3} yield
\begin{align}\label{l5}
	\sup_{t\geq t_{\bar\rho}}
	\left(\|\nabla u\|_{L^6}+\|p\|_{L^3}\right)\leq C.
\end{align}

Using $u_t=\dot u-u\cdot\nabla u$, integrating by parts, and
applying H\"older's and Young's inequalities, we obtain
\begin{align*}
\left|\frac{d}{dt}\|\nabla u\|_{L^2}^2\right|
&=\left|2\int\partial_i u^j\partial_i\dot u^j\,dx-2\int\partial_i u^j\partial_i u^k\partial_k u^j\,dx+\int(\operatorname{div}u)|\nabla u|^2\,dx\right|\notag\\
&\leq C\|\nabla u\|_{L^2}\|\nabla\dot u\|_{L^2}+C\|\nabla u\|_{L^3}^3\notag\\
&\leq C\left(\|\nabla u\|_{L^2}^2+\|\nabla\dot u\|_{L^2}^2+\|\nabla u\|_{L^4}^4\right).
\end{align*}
Combining this with \eqref{l4}, one has
\begin{align}\label{l7}
\lim_{t\to\infty}\|\nabla u(t)\|_{L^2}=0.
\end{align}

Next, multiplying the continuity equation $r_t+u\cdot\nabla r+\rho\operatorname{div}u=0$
by $4r^3$ and integrating over $\mathbb R^3$, we find
\begin{align*}
\frac{d}{dt}\|r\|_{L^4}^4=\int r^4\operatorname{div}u\,dx-4\int\rho r^3\operatorname{div}u\,dx =-\int(3r+4\rho_\infty)r^3\operatorname{div}u\,dx.
\end{align*}
By the density bound in \eqref{ccp11},
\begin{align*}
\left|\frac{d}{dt}\|r\|_{L^4}^4\right|
\leq C\bar\rho\|r\|_{L^6}^3\|\nabla u\|_{L^2}
\leq C\bar\rho^2\|r\|_{L^4}^2\|\nabla u\|_{L^2} \leq C\left(\|r\|_{L^4}^4+\|\nabla u\|_{L^2}^2\right),
\end{align*}
which together with \eqref{l4} gives
\begin{align*}
\lim_{t\to\infty}\|r(t)\|_{L^4}=0.
\end{align*}
This along with \eqref{ccp11}, \eqref{l3}, and interpolation yields
\begin{align}\label{l8}
\lim_{t\to\infty}\|r(t)\|_{L^{q_1}}=0,\qquad 2<q_1<\infty.
\end{align}

By \eqref{94} and \eqref{l4},
\begin{align*}
\int_{t_{\bar\rho}}^\infty|\mathcal J_*(t)|\,dt<\infty.
\end{align*}
Using \eqref{l3} and \eqref{l5} in \eqref{93}, we obtain
\begin{align*}
\frac{d}{dt}\mathcal J_*(t)\leq C\left(\|\nabla u\|_{L^2}^2+\|\nabla\tau\|_{L^2}^2
+\|\nabla u\|_{L^4}^4\right).
\end{align*}
Since the right-hand side is integrable by \eqref{l4},
$\mathcal J_*(t)\to0$ as $t\to\infty$.
The lower bound in \eqref{94} and \eqref{l7} therefore imply
\begin{align}\label{l9}
\lim_{t\to\infty}\left(\|\sqrt\rho \dot u(t)\|_{L^2}+\|\nabla\tau(t)\|_{L^2}\right)=0.
\end{align}
Similarly, \eqref{s7} and \eqref{l3}--\eqref{l5} give
\begin{align}\label{eq:large-dottheta-decay}
\lim_{t\to\infty}\|\sqrt\rho \dot\theta(t)\|_{L^2}=0.
\end{align}

The elliptic estimates \eqref{eqh} and \eqref{eqF6} together
with the pressure decomposition \eqref{depo} show that
\begin{align*}
\|\nabla u\|_{L^6}\leq C\left(\|\sqrt\rho \dot u\|_{L^2}+\|r\|_{L^6}+\|\nabla\tau\|_{L^2}\right).
\end{align*}
It follows from \eqref{l8} and \eqref{l9} that
\begin{align}\label{l10}
\lim_{t\to\infty}\|\nabla u(t)\|_{L^6}=0.
\end{align}
Interpolating between \eqref{l7} and \eqref{l10}, we also have
$\|\nabla u(t)\|_{L^4}^2\to0$ as $t\to\infty$.
By \eqref{s1},
\begin{align*}
\|\nabla^2\tau\|_{L^2}\leq C\big(\|\sqrt\rho \dot\theta\|_{L^2}
+\|\nabla u\|_{L^2}+\|\nabla u\|_{L^4}^2+\|\nabla\tau\|_{L^2}\|\nabla u\|_{L^2}^{1/2}
\|\nabla u\|_{L^6}^{1/2}\big).
\end{align*}
The right-hand side tends to zero by \eqref{l7} and
\eqref{l9}--\eqref{l10}. Hence,
\begin{align}\label{a1}
\lim_{t\to\infty}\|\nabla^2\tau(t)\|_{L^2}=0.
\end{align}

The Gagliardo--Nirenberg inequality, \eqref{l3}, \eqref{l10}, and \eqref{a1} imply
\begin{align}\label{inf}
\lim_{t\to\infty}\|u(t)\|_{L^\infty}=0,\quad\lim_{t\to\infty}\|\tau(t)\|_{L^\infty}=0.
\end{align}
Applying \eqref{21} to $u$ and $\tau$, we find
\begin{align*}
\|u\|_{L^2}\leq C\big(\|\sqrt\rho\,u\|_{L^2}+\|r\|_{L^2}^{2/3}\|\nabla u\|_{L^2}\big),\quad
\|\tau\|_{L^2}\leq C\big(\|\sqrt\rho \tau\|_{L^2}+\|r\|_{L^2}^{2/3}\|\nabla\tau\|_{L^2}\big).
\end{align*}
Combining these bounds with \eqref{l3}, we obtain
\begin{align}\label{333}
\sup_{t\geq t_{\bar\rho}}\big(\|u\|_{L^2}+\|\tau\|_{L^2}\big)\leq C.
\end{align}
For every $2<q_1<\infty$, interpolation between \eqref{inf} and
\eqref{333} gives
\begin{align*}
\lim_{t\to\infty}\left(\|u(t)\|_{L^{q_1}}+\|\tau(t)\|_{L^{q_1}}\right)=0.
\end{align*}
Since $p=R\theta_\infty r+R\rho\tau$, we deduce from
\eqref{ccp11}, \eqref{l8}, \eqref{inf}, and \eqref{333} that
\begin{align*}
\|p(t)\|_{L^{q_1}}\leq C\big(\|r(t)\|_{L^{q_1}}
+\|\tau(t)\|_{L^\infty}^{1-2/q_1}\big)\longrightarrow0\quad\text{as }\ t\to\infty.
\end{align*}
Finally, the Sobolev inequality and \eqref{a1} yield
\begin{align*}
\lim_{t\to\infty}\|\nabla\tau(t)\|_{L^6}=0.
\end{align*}
This proves the decay assertions in Theorem \ref{th2}.\qed

\subsection{Completion of the proof of Theorem \ref{th2}}\label{proof}

Let $[0,T^*)$ be the maximal interval of existence of the unique
local strong solution given by Lemma \ref{baopo}.
If $T^*<\infty$, the blow-up criterion \eqref{baopo1} asserts that
\begin{align}\label{eqF}
	\limsup_{t\rightarrow T^*}\left(
	\|\rho\|_{L^\infty(0,t;L^\infty)}
	+\|\theta-\theta_\infty\|_{L^2(0,t;L^6)}\right)=\infty.
\end{align}

Combining   \eqref{ccp1} with \eqref{81}
and the Sobolev inequality, we obtain
\begin{align*}
	\limsup_{t\rightarrow T^*}\left(
	\|\rho\|_{L^\infty(0,t;L^\infty)}
	+\|\theta-\theta_\infty\|_{L^2(0,t;L^6)}\right)
	\leq\frac32\bar\rho
	+C\frac{\theta_\infty^{1/4}}{\bar\rho}(\mathcal S_0^*)^{1/2}
	<\infty.
\end{align*}
This contradicts \eqref{eqF} if $T^*<\infty$.
Hence $T^*=\infty$. Uniqueness follows from Lemma \ref{baopo},
and the large-time behavior follows from Subsection \ref{secl}.
This completes the proof of Theorem \ref{th2}.\qed

\section*{Conflict of Interest}
The authors declare that they have no conflict of interest.
	
\section*{Data Availability}
No data was used for the research described in the article.

\section*{AI Declaration}
The authors used generative AI tools to assist in choosing appropriate parameter weights consistent with the two-parameter scaling of the system and in verifying the parameter-weighted {\it a priori} estimates. The authors have independently verified all AI-assisted mathematical derivations and calculations and take full responsibility for the content of the manuscript.

\renewcommand{\thesubsection}{Appendix \Alph{subsection}}
\renewcommand{\thelemma}{\Alph{subsection}.\arabic{lemma}}
\renewcommand{\theremark}{\Alph{subsection}.\arabic{remark}}

\section*{Appendix}\label{app}
\addcontentsline{toc}{section}{Appendix}

\setcounter{subsection}{0}

\refstepcounter{subsection}

\subsection*{Appendix A: The two-parameter scaling and the initial smallness conditions}\label{sec}

We first derive the scaling of \eqref{1} with the physical coefficients
held fixed. Throughout this appendix, the symbols
denote scaling parameters independently of any use of the same symbols in the above sections. For $\ell>0$, consider the transformation
\begin{align*}
	(\rho^\ell,u^\ell,\theta^\ell)(x,t)
	\triangleq
	\big(\ell^\alpha\rho,\ell^\beta u,\ell^\delta\theta\big)
	(\ell^s x,\ell^\eta t),
\end{align*}
where $\alpha,\beta,\delta,s,\eta\in\mathbb R$ are to be determined.

By the chain rule,
\begin{align*}
\partial_t\rho^\ell=\ell^{\alpha+\eta}\rho_t,
\quad
\operatorname{div}(\rho^\ell u^\ell)=\ell^{\alpha+\beta+s}\operatorname{div}(\rho u).
\end{align*}
Thus the continuity equation requires $\eta=s+\beta$.
With $P^\ell=R\rho^\ell\theta^\ell$, the scaling laws for
  terms in the momentum equation are
\begin{gather*}
	\rho^\ell\partial_t u^\ell
	 =\ell^{\alpha+\beta+\eta}\rho u_t,\quad \nabla P^\ell
	  =\ell^{\alpha+\delta+s}\nabla P,\quad \mu\Delta u^\ell
	   =\ell^{\beta+2s}\mu\Delta u,\\
	\rho^\ell(u^\ell\cdot\nabla)u^\ell
	 =\ell^{\alpha+2\beta+s}\rho(u\cdot\nabla)u,\quad	
	(\mu+\lambda)\nabla\operatorname{div}u^\ell
	 =\ell^{\beta+2s}(\mu+\lambda)\nabla\operatorname{div}u.
\end{gather*}
Equating the exponents of the inertial, pressure, and viscous terms
gives
\begin{align*}
	\alpha=s-\beta,\quad \delta=2\beta.
\end{align*}
For the temperature equation, we compute
\begin{gather*}
	\rho^\ell\partial_t\theta^\ell
	 =\ell^{\alpha+\delta+\eta}\rho\theta_t,\quad
	\rho^\ell(u^\ell\cdot\nabla)\theta^\ell
	 =\ell^{\alpha+\beta+\delta+s}\rho(u\cdot\nabla)\theta,\quad
	P^\ell\operatorname{div}u^\ell
	 =\ell^{\alpha+\beta+\delta+s}P\operatorname{div}u,\\
	\Delta\theta^\ell
	 =\ell^{\delta+2s}\Delta\theta,\quad
	|D(u^\ell)|^2
	 =\ell^{2(\beta+s)}|D(u)|^2,\quad
	(\operatorname{div}u^\ell)^2
 =\ell^{2(\beta+s)}(\operatorname{div}u)^2.
\end{gather*}
The temperature equation imposes no further restriction, since
\begin{align*}
	\alpha+\delta+\eta=\alpha+\beta+\delta+s
	=\delta+2s=2(\beta+s).
\end{align*}

Fix $\ell>0$ with $\ell\neq1$. For any $a,b>0$, we may choose
$s=\log a/\log\ell$ and $\beta=\log b/\log\ell$. Then
$\ell^s=a$, $\ell^\beta=b$, $\ell^\alpha=a/b$, $\ell^\delta=b^2$,
and $\ell^\eta=ab$. Hence system \eqref{1} is invariant under the
two-parameter scaling
\begin{align}\label{sss1}
	(\rho^{a,b},u^{a,b},\theta^{a,b})(x,t)
	=\left(\frac{a}{b}\rho(ax,abt),\,b\,u(ax,abt),\,
	b^2\theta(ax,abt)\right),\qquad a, b>0.
\end{align}

We next verify the invariance of the initial smallness conditions.
Under \eqref{sss1}, the far-field values and the initial density bound
transform according to
\begin{align*}
	\rho_\infty^{a,b} =\frac{a}{b}\rho_\infty,
	 \bar\rho^{a,b} =\|\rho_0^{a,b}\|_{L^\infty}
	=\frac{a}{b}\bar\rho,
	 \theta_\infty^{a,b} =b^2\theta_\infty,
	P_\infty^{a,b}=abP_\infty,
	P_*^{a,b}=abP_*,
	M_\rho^{a,b}=\frac{\bar\rho^{a,b}}{\rho_\infty^{a,b}}=M_\rho.
\end{align*}
Since $u_0^{a,b}(x)=b\,u_0(ax)$, the change of variables $y=ax$ gives
\begin{align*}
	\|\nabla u_0^{a,b}\|_{L^2}^2
	=a^2b^2\int|(\nabla u_0)(ax)|^2\,dx
	=\frac{b^2}{a}\|\nabla u_0\|_{L^2}^2.
\end{align*}

The rescaled density potential satisfies
\begin{align*}
\Phi_\infty^{a,b}\big(\rho_0^{a,b}(x)\big) =\frac{a}{b}\bigg(\rho_0(y)\log\frac{\rho_0(y)}{\rho_\infty}
-\rho_0(y)+\rho_\infty\bigg)=\frac{a}{b}\Phi_\infty\left(\rho_0(y)\right).
\end{align*}
The temperature perturbation satisfies
\begin{align*}
\frac{\rho_0^{a,b}(x)}{\theta_\infty^{a,b}}(\theta_0^{a,b}(x)-\theta_\infty^{a,b})^2
=ab\,\frac{\rho_0(y)}{\theta_\infty}(\theta_0(y)-\theta_\infty)^2.
\end{align*}
Thus every term in the integrand of $\mathcal H(0)$ acquires the
factor $ab$. Since $dx=a^{-3}\,dy$ in $\mathbb R^3$,
\begin{align*}
\mathcal H^{a,b}(0) =\frac{ab}{a^3}\int\bigg(\frac12\rho_0|u_0|^2+R\theta_\infty\Phi_\infty(\rho_0)
+\frac{C_v}{2\theta_\infty}\rho_0(\theta_0-\theta_\infty)^2\bigg)dy
=\frac{b}{a^2}\mathcal H(0).
\end{align*}
Both $P_\infty\mathcal H(0)$ and $P_*\mathcal H(0)$ scale in the
same way as $\|\nabla u_0\|_{L^2}^2$. More precisely,
\begin{gather*}
	 \mathcal S_0^{a,b}
	 =\frac{a}{b^2}\frac{\rho_\infty}{\sqrt{\theta_\infty}}\,
	\frac{b^2}{a}\left(
	\|\nabla u_0\|_{L^2}^2+P_\infty\mathcal H(0)\right)
	=\mathcal S_0,\\
 (\mathcal S_0^*)^{a,b}
	 =\frac{a}{b^2}\frac{\bar\rho}{\sqrt{\theta_\infty}}\,
	\frac{b^2}{a}\left(
	\|\nabla u_0\|_{L^2}^2+P_*\mathcal H(0)\right)
	=\mathcal S_0^*.
\end{gather*}
Since the physical coefficients and $M_\rho$ are unchanged,
the threshold $\varepsilon_0$ in \eqref{sca} is also invariant,
even when it depends on $M_\rho$.

Finally, if $0<\theta_0\leq\bar\theta$, then
$0<\theta_0^{a,b}\leq\bar\theta^{a,b}\triangleq b^2\bar\theta$.
The thermal potential relative to $\theta_\infty^{a,b}$ satisfies
\begin{align*}
	\Psi_\infty^{a,b}\left(\theta_0^{a,b}(x)\right)
	=b^2\left( \theta_0(y)-\theta_\infty
	-\theta_\infty\log\frac{\theta_0(y)}{\theta_\infty}\right) 	=b^2\Psi_\infty\left(\theta_0(y)\right).
\end{align*}
In particular,
\begin{align*}
	\frac{\bar\theta^{a,b}}{\theta_\infty^{a,b}}\,
	P_\infty^{a,b}\mathcal E^{a,b}(0)
	=\frac{b^2}{a}\frac{\bar\theta}{\theta_\infty}\,
	P_\infty\mathcal E(0),\quad \mathcal E^{a,b}(0) =\frac{b}{a^2}\mathcal E(0), \quad
	\frac{\bar\theta^{a,b}}{\theta_\infty^{a,b}}
	=\frac{\bar\theta}{\theta_\infty}.
\end{align*}
 This proves  $(\mathcal S_0^{**})^{a,b}=\mathcal S_0^{**}$.

\refstepcounter{subsection}
\subsection*{Appendix B: Derivation of the  identity \eqref{m6}}
\label{bb}

In Appendices B--D, we sum over repeated indices and use the convention
$(\nabla v)_{ij}=\partial_i v^j$, so that
$A:\nabla v=A_{ij}\partial_i v^j$. For a scalar or vector field $f$, set
\begin{align*}
	D_t f\triangleq\partial_t f+u^k\partial_k f,\qquad
	\mathscr D f\triangleq\partial_t f+\partial_k(u^k f)
	=D_t f+f\operatorname{div}u.
\end{align*}
The product rule gives the commutation formula
\begin{align*}
	\mathscr D(\partial_i f)
	=\partial_i(\mathscr D f)-\partial_k(f\partial_i u^k).
\end{align*}

We start from the $j$th component of the momentum equation,
\begin{align*}
	\rho\dot u^j
	=\mu\Delta u^j+(\mu+\lambda)\partial_j\operatorname{div}u
	-\partial_jP.
\end{align*}
Applying $\mathscr D$ to both sides yields
\begin{align}\label{b0}
	\mathscr D(\rho\dot u^j)
	=\mu\mathscr D(\Delta u^j)
	+(\mu+\lambda)\mathscr D(\partial_j\operatorname{div}u)
	-\mathscr D(\partial_jP).
\end{align}
By the continuity equation,
\begin{align}\label{b1}
	\mathscr D(\rho\dot u^j)
	=\rho D_t\dot u^j
	+\bigl[\rho_t+\partial_k(\rho u^k)\bigr]\dot u^j
	=\rho D_t\dot u^j.
\end{align}

To treat the viscous terms, we expand
\begin{align*}
	\mathscr D(\partial_i u^j)
	 =\partial_i\left(\dot u^j+u^j\operatorname{div}u\right)
	-\partial_k(u^j\partial_i u^k) =\partial_i\dot u^j+(\operatorname{div}u)\partial_i u^j
	-\partial_i u^k\partial_k u^j.
\end{align*}
A second application of the commutation formula gives
\begin{align}\label{b2}
		\mathscr D(\Delta u^j)
		=\partial_i\bigl[\mathscr D(\partial_i u^j)\bigr]
		-\partial_k(\partial_i u^j\partial_i u^k)
		=\Delta\dot u^j
		+\partial_i\bigl[(\operatorname{div}u)\partial_i u^j
		-\partial_i u^k\partial_k u^j\bigr]
		-\partial_k(\partial_i u^k\partial_i u^j).
\end{align}
Taking the trace in the formula for $\mathscr D(\partial_i u^j)$,
we find
\begin{align*}
	\mathscr D(\operatorname{div}u)
	=\operatorname{div}\dot u+(\operatorname{div}u)^2
	-\partial_i u^k\partial_k u^i.
\end{align*}
Consequently,
\begin{align}\label{b3}
\mathscr D(\partial_j\operatorname{div}u)
		&=\partial_j\bigl[\mathscr D(\operatorname{div}u)\bigr]
		-\partial_k\bigl[(\operatorname{div}u)\partial_j u^k\bigr]\notag\\
		&=\partial_j\operatorname{div}\dot u
		+\partial_j\bigl[(\operatorname{div}u)^2
		-\partial_i u^k\partial_k u^i\bigr] -\partial_k\bigl[(\operatorname{div}u)\partial_j u^k\bigr].
\end{align}

For the pressure term, the equation of state and the continuity
equation imply
\begin{align*}
\mathscr D P=R\rho D_t\theta+R\theta\bigl[\rho_t+\partial_k(\rho u^k)\bigr]
=R\rho\dot\theta,
\end{align*}
which yields
\begin{align}\label{b4}
	-\mathscr D(\partial_jP)
	=-\partial_j(\mathscr D P)+\partial_k(P\partial_j u^k)
	=-R\partial_j(\rho\dot\theta)+\partial_k(P\partial_j u^k).
\end{align}
Substituting \eqref{b1}--\eqref{b4} into \eqref{b0}, we arrive at
\begin{align}\label{b5}
	\rho D_t\dot u^j
	=\mu\Delta\dot u^j+(\mu+\lambda)\partial_j\operatorname{div}\dot u
	-R\partial_j(\rho\dot\theta)+\partial_i\mathcal R_{ij},
\end{align}
where
\begin{align*}
	\mathcal R_{ij}
	 \triangleq\mu\bigl[(\operatorname{div}u)\partial_i u^j
	-\partial_i u^k\partial_k u^j
	-\partial_k u^i\partial_k u^j\bigr] +(\mu+\lambda)\bigl[
	\big((\operatorname{div}u)^2-\partial_k u^\ell\partial_\ell u^k\big)
	\delta_{ij}-(\operatorname{div}u)\partial_j u^i\bigr]
	+P\partial_j u^i.
\end{align*}

Multiplying \eqref{b5} by $\dot u^j$, summing over $j$, and
integrating by parts over $\mathbb R^3$, one has
\begin{align*}
	\frac12\frac{d}{dt}\|\sqrt\rho \dot u\|_{L^2}^2
	 =-\mu\|\nabla\dot u\|_{L^2}^2
	-(\mu+\lambda)\|\operatorname{div}\dot u\|_{L^2}^2 +R\int\rho\dot\theta\operatorname{div}\dot u\,dx
	-\int\mathcal R_{ij}\partial_i\dot u^j\,dx,
\end{align*}
proving \eqref{m6}.

\refstepcounter{subsection}
\subsection*{Appendix C: Derivation of the  identity \eqref{m9}.}
\label{appw}

Recall that $\tau=\theta-\theta_\infty$ and write
$Q=Q(\nabla u)=2\mu|D(u)|^2+\lambda(\operatorname{div}u)^2$.
Since $\dot\theta=D_t\tau$, the temperature equation gives
\begin{align}\label{wen}
	C_v\rho\dot\theta=\kappa\Delta\tau+Q-P\operatorname{div}u.
\end{align}
Multiplying \eqref{wen} by $\dot\theta$ and integrating over
$\mathbb R^3$, we obtain
\begin{align}\label{cc1}
	C_v\|\sqrt\rho \dot\theta\|_{L^2}^2
	=\kappa\int\Delta\tau\,\dot\theta\,dx
	+\int Q\dot\theta\,dx
	-\int P\operatorname{div}u\,\dot\theta\,dx.
\end{align}
For the heat conduction term, integration by parts yields
\begin{align}\label{cc2}
		\kappa\int\Delta\tau\,\dot\theta\,dx
		&=-\kappa\int\partial_i\tau\,
		\partial_i(\tau_t+u^j\partial_j\tau)\,dx\notag\\
		&=-\frac{\kappa}{2}\frac{d}{dt}\|\nabla\tau\|_{L^2}^2
		-\kappa\int\partial_i\tau\,\partial_i u^j\,\partial_j\tau\,dx
		-\frac{\kappa}{2}\int u\cdot\nabla|\nabla\tau|^2\,dx\notag\\
		&=-\frac{\kappa}{2}\frac{d}{dt}\|\nabla\tau\|_{L^2}^2
		-\kappa\int\nabla\tau\cdot(\nabla u\,\nabla\tau)\,dx
		+\frac{\kappa}{2}\int\operatorname{div}u|\nabla\tau|^2\,dx.
\end{align}

To handle the viscous heating term, we transfer the material
derivative from $\tau$ to $Q$. Noting that
\begin{align}\label{cc3}
\int Q\dot\theta\,dx=\int Q\tau_t\,dx+\int Q u\cdot\nabla\tau\,dx
=\frac{d}{dt}\int Q\tau\,dx-\int\tau\big(Q_t+\operatorname{div}(Qu)\big)dx.
\end{align}
The material derivative of the velocity gradient satisfies
\begin{align}\label{cc4}
	D_t(\partial_i u^j)
	=\partial_i(u_t^j+u^k\partial_k u^j)-\partial_i u^k\partial_k u^j
	=\partial_i\dot u^j-\partial_i u^k\partial_k u^j.
\end{align}
Taking the trace gives
\begin{align}\label{cc5}
	D_t(\operatorname{div}u)
	=\operatorname{div}\dot u-\partial_i u^k\partial_k u^i
	=\operatorname{div}\dot u-\operatorname{tr}\left((\nabla u)^2\right).
\end{align}
Here $(\nabla u)^2$ denotes the matrix product, with
$((\nabla u)^2)_{ij}=\partial_i u^k\partial_k u^j$.
 \eqref{cc4} and \eqref{cc5} imply
\begin{align*}
	D_t Q
	&=2\mu(\partial_i u^j+\partial_j u^i)D_t(\partial_i u^j)
	+2\lambda(\operatorname{div}u)D_t(\operatorname{div}u)\\
	&=2\mu(\partial_i u^j+\partial_j u^i)
\big(\partial_i\dot u^j-\partial_i u^k\partial_k u^j\big)
	+2\lambda\operatorname{div}u
\big(\operatorname{div}\dot u-\partial_i u^k\partial_k u^i\big)\\
	&=2\mathbb S(u):\nabla\dot u-2\mathbb S(u):(\nabla u)^2.
\end{align*}
Thus
\begin{align}\label{cc6}
	Q_t+\operatorname{div}(Qu)
	=D_t Q+Q\operatorname{div}u
	=2\mathbb S(u):\nabla\dot u+\mathcal C(u),
\end{align}
where
\begin{align*}
	\mathcal C(u)
	 \triangleq Q\operatorname{div}u-2\mathbb S(u):(\nabla u)^2 =Q\operatorname{div}u
	-2\mu(\partial_i u^j+\partial_j u^i)\partial_i u^k\partial_k u^j
	-2\lambda(\operatorname{div}u)\partial_i u^k\partial_k u^i.
\end{align*}
In particular, $|\mathcal C(u)|\leq C|\nabla u|^3$.
With \eqref{cc6}, the identity \eqref{cc3} becomes
\begin{align}\label{cc7}
	\int Q\dot\theta\,dx
	=\frac{d}{dt}\int Q\tau\,dx
	-2\int\tau\mathbb S(u):\nabla\dot u\,dx
	-\int\tau\mathcal C(u)\,dx.
\end{align}
Substituting \eqref{cc2} and \eqref{cc7} into \eqref{cc1}, we   proves \eqref{m9}.

\refstepcounter{subsection}
\subsection*{Appendix D: Derivation of the  identity \eqref{550}.}
\label{appd}
We apply the operator $\mathscr D$ introduced in \ref{bb} to the
temperature equation \eqref{wen}. To put the heat conduction term
in divergence form, we use
\begin{align*}
	\mathscr D(\partial_i\tau)
	 =\partial_i\big(\dot\theta+\tau\operatorname{div}u\big)
	-\partial_j(\tau\partial_i u^j) =\partial_i\dot\theta+(\operatorname{div}u)\partial_i\tau
	-\partial_i u^j\partial_j\tau.
\end{align*}
Commuting $\mathscr D$ with the remaining spatial derivative and
interchanging the summation indices in the last term, we find
\begin{align*}
	\mathscr D(\Delta\tau)
	 =\partial_i\bigl[\mathscr D(\partial_i\tau)\bigr]
	-\partial_j(\partial_i\tau\,\partial_i u^j) =\Delta\dot\theta+\partial_i\bigl[
	(\operatorname{div}u)\partial_i\tau
	-(\partial_i u^j+\partial_j u^i)\partial_j\tau\bigr].
\end{align*}
Equivalently,
\begin{align}\label{zz0}
	\mathscr D(\Delta\tau)=\Delta\dot\theta+\operatorname{div}\mathcal G,
	\qquad
	\mathcal G\triangleq(\operatorname{div}u)\nabla\tau-2D(u)\nabla\tau.
\end{align}

For the pressure term, we combine $\mathscr D P=R\rho\dot\theta$
with \eqref{cc5} to obtain
\begin{align}\label{zz1}
		\mathscr D(P\operatorname{div}u)
		 =(\mathscr D P)\operatorname{div}u+P D_t(\operatorname{div}u)
		 =R\rho\dot\theta\operatorname{div}u
		+P\operatorname{div}\dot u-P\operatorname{tr}\left((\nabla u)^2\right).
\end{align}
For the other two terms, \eqref{cc6} and the continuity equation give
\begin{align}\label{zz3}
	\mathscr D Q=2\mathbb S(u):\nabla\dot u+\mathcal C(u),
	\qquad
	\mathscr D(\rho\dot\theta)=\rho D_t\dot\theta.
\end{align}
In view of \eqref{zz0}--\eqref{zz3}, the differentiated temperature
equation takes the form
\begin{align}\label{zz5}
		C_v\rho D_t\dot\theta-\kappa\Delta\dot\theta
		=\kappa\operatorname{div}\mathcal G
		+2\mathbb S(u):\nabla\dot u-P\operatorname{div}\dot u
	-R\rho\dot\theta\operatorname{div}u
		+\mathcal C(u)+P\operatorname{tr}\left((\nabla u)^2\right).
\end{align}
Finally, multiplying \eqref{zz5} by $\dot\theta$ and integrating the resultant over
$\mathbb R^3$, we arrive at
\begin{align*}
\frac{C_v}{2}\frac{d}{dt}\|\sqrt\rho \dot\theta\|_{L^2}^2
	+\kappa\|\nabla\dot\theta\|_{L^2}^2
	& =-\kappa\int\mathcal G\cdot\nabla\dot\theta\,dx
	+2\int\left(\mathbb S(u):\nabla\dot u\right)\dot\theta\,dx
	-\int P\operatorname{div}\dot u\,\dot\theta\,dx\\
	& \quad-R\int\rho\dot\theta^2\operatorname{div}u\,dx
	+\int\mathcal C(u)\dot\theta\,dx
	+\int P\operatorname{tr}\left((\nabla u)^2\right)\dot\theta\,dx,
\end{align*}
proving \eqref{550}.


\begin{thebibliography}{99}
	\bibitem{AokiIwabuchi2025}
	M. Aoki and T. Iwabuchi,
	On the ill-posedness for the full system of compressible Navier--Stokes
	equations,
	{\it Dyn. Partial Differ. Equ.}, {\bf 22} (2025), 319--336.
	
	\bibitem{ChenMiaoZhang2015}
	Q. Chen, C. Miao, and Z. Zhang,
	On the ill-posedness of the compressible Navier--Stokes equations
	in the critical Besov spaces,
	{\it Rev. Mat. Iberoam.}, {\bf 31} (2015), 1375--1402.
	
	\bibitem{ChikamiDanchin2015}
	N. Chikami and R. Danchin,
	On the well-posedness of the full compressible Navier--Stokes system in
	critical Besov spaces,
	{\it J. Differential Equations}, {\bf 258} (2015), 3435--3467.
	
	\bibitem{ChoKim2006}
	Y. Cho and H. Kim,
	Existence results for viscous polytropic fluids with vacuum,
	{\it J. Differential Equations}, {\bf 228} (2006), 377--411.
	
	\bibitem{Cramer2012}
	M. S. Cramer, Numerical estimates for the bulk viscosity of ideal gases,
	{\it Phys. Fluids}, {\bf 24} (2012), Paper No. 066102.
	
	\bibitem{Danchin2001}
	R. Danchin,
	Global existence in critical spaces for flows of compressible viscous
	and heat-conductive gases,
	{\it Arch. Ration. Mech. Anal.}, {\bf 160} (2001), 1--39.
	
	\bibitem{DanchinLocal2001}
	R. Danchin, Local theory in critical spaces for compressible viscous
	and heat-conductive gases,
	{\it Comm. Partial Differential Equations}, {\bf 26} (2001), 1183--1233.
	
	\bibitem{Danchin2005}
	R. Danchin,
	On the uniqueness in critical spaces for compressible Navier--Stokes equations,
	{\it 	NoDEA Nonlinear Differential Equations Appl.},
	 {\bf 12} (2005), 111--128.
	
	\bibitem{DanchinHe2016}
	R. Danchin and L. He, The incompressible limit in $L^p$ type critical
	spaces, {\it Math. Ann.}, {\bf 366} (2016), 1365--1402.
	
	
	\bibitem{DanchinXu2018}
	R. Danchin and J. Xu, Optimal decay estimates in the critical $L^p$
	framework for flows of compressible viscous and heat-conductive gases,
	{\it J. Math. Fluid Mech.}, {\bf 20} (2018), 1641--1665.
	
	\bibitem{FeireislWenZhu2024}
	E. Feireisl,  H. Wen, and C. Zhu,  On Nash’s conjecture for models of viscous, compressible, and heat conducting fluids, {\it Math. Ann.}, {\bf 390} (2024), 1201--1248.
	
	\bibitem{HL2018}
	X. Huang and J. Li,
	Global classical and weak solutions to the three-dimensional full
	compressible Navier--Stokes system with vacuum and large oscillations,
	{\it Arch. Ration. Mech. Anal.},  {\bf 227} (2018), 995--1059.
	
	\bibitem{LaiXuZhang2022}
	S. Lai, H. Xu, and J. Zhang,
	Well-posedness and exponential decay for the Navier--Stokes equations
	of viscous compressible heat-conductive fluids with vacuum,
	{\it Math. Models Methods Appl. Sci.}, {\bf 32} (2022), 1725--1784.
	
\bibitem{JinkaiLi2020}
J. Li, Global small solutions of heat conductive compressible Navier--Stokes
equations with vacuum: smallness on scaling invariant quantity, {\it Arch. Ration. Mech. Anal.}, {\bf 237} (2020), 899--919.
	
\bibitem{LZ2023}
J. Li and Y. Zheng, Local existence and uniqueness of heat conductive compressible
Navier--Stokes equations in the presence of vacuum without initial
compatibility conditions, {\it J. Math. Fluid Mech.}, {\bf 25} (2023), Paper No. 14.

\bibitem{L21}
Z. Liang, Global strong solutions of Navier--Stokes equations for heat-conducting compressible fluids with vacuum at infinity, {\it J. Math. Fluid Mech.}, {\bf 23} (2021), Paper No. 17.
	
	\bibitem{MatsumuraNishida1980}
	A. Matsumura and T. Nishida,
	The initial value problem for the equations of motion of viscous and
	heat-conductive gases,
	{\it J. Math. Kyoto Univ.}, {\bf 20} (1980), 67--104.
	
	\bibitem{Wen2025}
	H. Wen,
	Global wellposedness of compressible Navier--Stokes equations with
	vacuum and smallness on scaling invariant quantity in $\mathbb R^3$,
	{\it Adv. Math.}, {\bf 482} (2025), Paper No. 110628.
	
	\bibitem{WenZhu2017}
	H. Wen and C. Zhu,
	Global solutions to the three-dimensional full compressible
	Navier--Stokes equations with vacuum at infinity in some classes of
	large data, {\it SIAM J. Math. Anal.}, {\bf 49} (2017), 162--221.
	
\bibitem{HaoXuZhong2026}
H. Xu and X. Zhong, Global well-posedness for the compressible Navier--Stokes equations
with vacuum and smallness on coefficient-coupled scaling invariant quantity, {\it J. Dynam. Differential Equations}, doi: 10.1007/s10884-026-10548-5, 2026.
	
\bibitem{XuZhong}
L. Xu and X. Zhong, Scaling-invariant smallness and global strong solutions to the
three-dimensional isentropic compressible Navier--Stokes equations with a non-vacuum far-field density, arXiv:2611.22550 (2026).
	
\bibitem{ZhangWenLiang2025}
X. Zhang, R. Wen, and J. Liang,
Global well-posedness of strong solutions for the non-isentropic
compressible Navier--Stokes equations in the presence of vacuum and
without initial compatibility conditions,
{\it Appl. Anal.}, {\bf 105} (2026), 2124--2140.
	
\bibitem{Z2000}
A. A. Zlotnik, Uniform estimates and stabilization of symmetric solutions of a system of quasilinear equations, {\it Differ. Equ.}, {\bf 36} (2000),  701--716.

\end{thebibliography}
\end{document}